\documentclass[11pt]{amsart}

\usepackage{amsmath, amssymb, amsthm}  %
\usepackage{mathtools}                 %
\usepackage{mathrsfs}                  %
\usepackage{eucal}					   %
\usepackage{bm}                        %
\usepackage{mathdots}                  %
\usepackage{stmaryrd}                  %
\usepackage{cancel}                    %
\usepackage{tensor}                    %
\usepackage{geometry}

\usepackage{float}                     %
\usepackage{enumitem}                  %
\setlist[enumerate]{leftmargin=*,align=left}
\usepackage{graphicx}                  %
\usepackage{booktabs, multirow}        %
\usepackage{caption, subcaption}       %
\usepackage{microtype}                 %

\usepackage{ytableau}                  %
\usepackage{tikz-cd}                   %
\usepackage{tikz}                      %
\usetikzlibrary{arrows, positioning, calc, matrix, chains}
\usepackage[poly,all,color,matrix,arrow]{xy}
\usepackage{pgfplots}                  %
\pgfplotsset{compat=1.18}

\usepackage[colorinlistoftodos]{todonotes} %
\usepackage[colorlinks=true, allcolors=blue]{hyperref}
\usepackage{cleveref}                      %
\usepackage[nocompress]{cite}
\usepackage{mathabx}
\usepackage{subfiles}                      %
\usepackage{cite}                          %
\usepackage{kotex}
\usepackage{xcolor}
\usepackage{listings}                  %
\newcommand{\al}{\alpha}
\newcommand{\be}{\beta}
\newcommand{\ga}{\gamma}

\newcommand{\la}{\lambda}

\newcommand{\mf}{\mathfrak}
\newcommand{\mc}{\mathcal}

\newcommand{\C}{\mathbb{C}}
\newcommand{\Z}{\mathbb{Z}}
\newcommand{\Q}{\mathbb{Q}}

\DeclareMathOperator{\Hom}{Hom}

\newcommand{\fn}{\mathfrak{n}}   %

\newcommand{\wt}[1]{\widetilde{#1}}

\newcommand{\ol}[1]{\overline{#1}}
\newcommand{\ul}[1]{\underline{#1}}

\newtheorem{theorem}{Theorem}[section]
\newtheorem{lem}[theorem]{Lemma}
\newtheorem{prop}[theorem]{Proposition}
\newtheorem{cor}[theorem]{Corollary}

\theoremstyle{definition}

\theoremstyle{definition}
\newtheorem{rem}[theorem]{Remark}

\numberwithin{equation}{section}
\makeatletter
\AtBeginDocument{%
  \let\eqcentre@begin\equation \let\eqcentre@end\endequation
  \renewenvironment{equation}{\eqcentre@begin\vcenter\bgroup\hbox\bgroup$\displaystyle}{$\egroup\egroup\eqcentre@end}}
\makeatother

\newcommand{\Kq}{\mathfrak{K}_{q}}          %
\newcommand{\gfold}{\mathsf{g}}             %
\newcommand{\Cscr}{\mathscr{C}}

\newcommand*\dynkintip[1]{\makebox[0pt]{\smash{\tikz[baseline={(0,0)},line join=miter]\draw[line width=0.5pt,xscale=#1] (-0.08,0.11)--(0.08,0)--(-0.08,-0.11);}}}
\title[Kazhdan--Lusztig polynomials with a negative coefficient]{Kazhdan--Lusztig polynomials with a negative coefficient in quantum groups}
\author{Il-Seung Jang}
\address{Department of Mathematics, Incheon National University, Incheon 22012, Republic of Korea}
\email{ilseungjang@inu.ac.kr}

\keywords{quantum virtual Grothendieck ring, Kazhdan--Lusztig polynomial, canonical basis, unipotent quantum coordinate algebra, dual canonical basis, freezing operator, positivity}
\subjclass[2020]{17B37, 17B10, 17B67, 13F60, 20G42}

\begin{document}

\begin{abstract}
Let $\gfold$ be a complex finite-dimensional simple Lie algebra, and let $\Kq(\gfold)$ be the quantum virtual Grothendieck ring of $\gfold$ introduced by Kashiwara and Oh. The transition matrix between the standard basis and the canonical basis of $\Kq(\gfold)$ is given by Kazhdan--Lusztig polynomials $P_{m,m'}(q)$, whose coefficients are non-negative when $\gfold$ is of simply-laced type. We give an example of type $\mathsf{C}_4$ for which $P_{m,m'}(q)$ has a negative coefficient, and we present its computation in detail. Following Fujita and Qin, we show that the freezing operators are compatible with the standard basis and the canonical basis of $\Kq(\gfold)$, so that the polynomial of this example also occurs in type $\mathsf{C}_n$ for $n\ge4$. Together with examples of the same kind in types $\mathsf{B}_3$, $\mathsf{B}_4$, $\mathsf{C}_2$, $\mathsf{C}_3$, $\mathsf{F}_4$ and $\mathsf{G}_2$, this shows that the positivity of these polynomials does not hold for any non-simply-laced type. Through the isomorphism between a heart subring of $\Kq(\gfold)$ and the integral form $\mc{A}_{\Z[q^{\pm1/2}]}(\fn)$ of the unipotent quantum coordinate algebra of type $\gfold$, these examples also show that the coefficients of the dual canonical basis elements in the expansions of the dual PBW monomials of $\mc{A}_{\Z[q^{\pm1/2}]}(\fn)$ do not all belong to $\Z_{\ge0}[q]$ for $\gfold$ of type $\mathsf{B}_n$ $(n\ge5)$, $\mathsf{C}_n$ $(n\ge4)$ or $\mathsf{F}_4$. We also give such examples in heart subrings both when the corresponding element of the canonical basis is real and when it is not.
\end{abstract}

\maketitle
\tableofcontents

\section{Introduction}\label{sec:intro}

Let $\gfold$ be a complex finite-dimensional simple Lie algebra. The quantum virtual Grothendieck ring $\Kq(\gfold)$ was introduced by Kashiwara and Oh \cite{KO23} as a subring of a quantum torus based on the $(q,t)$-Cartan matrix specialized at $q=1$. Its evaluation at $q=1$ coincides with the folded $t$-character ring, which was introduced independently by Frenkel, Hernandez and Reshetikhin \cite{FHR22}. When $\gfold$ is of simply-laced type, $\Kq(\gfold)$ is the quantum Grothendieck ring of the skeleton subcategory $\Cscr^0_{\gfold}$ of the category of finite-dimensional modules over the quantum loop algebra of $\gfold$ \cite{Nak04,VV03,H04}. For $\gfold$ of non-simply-laced type, however, $\Kq(\gfold)$ has a structure different from that of the quantum Grothendieck ring of $\Cscr^0_{\gfold}$. For instance, the heart subrings of $\Kq(\gfold)$ are isomorphic to the unipotent quantum coordinate algebra of the same type as $\gfold$ \cite[Corollary~5.3]{JLO2}, while the corresponding subrings of the quantum Grothendieck ring are isomorphic to that of the simply-laced type related by unfolding \cite[Corollary 8.7]{FHOO}.

In \cite{JLO1}, Lee, Oh and the author constructed the standard basis $\{E_q(\ul{m})\}$ and the canonical basis $\{L_q(\ul{m})\}$ of $\Kq(\gfold)$, where $m$ runs over the dominant monomials in the variables $X_{i,p}$ (Section~\ref{ssec:qvgr}), and showed that
\begin{equation}\label{eq:KL}
\begin{gathered}
 E_q(\ul{m})=L_q(\ul{m})+\sum_{m'\prec_{\mathrm{N}}m}P_{m,m'}(q)\,L_q(\ul{m'}),
\end{gathered}
\end{equation}
where $P_{m,m'}(q)\in q\Z[q]$, and $m'\prec_{\mathrm{N}}m$ means that $m'\neq m$ and $m'^{-1}m$ is a product of monomials $B_{i,p}$ in \eqref{eq:B}. For $\gfold$ of non-simply-laced type, the polynomials $P_{m,m'}(q)$ are new Kazhdan--Lusztig type polynomials. If $\gfold$ is of simply-laced type, then $P_{m,m'}(q)\in q\Z_{\ge0}[q]$, since $P_{m,m'}(q)$ is given by the graded dimensions of the costalks of the intersection cohomology complexes on graded quiver varieties \cite[Section 8]{Nak04}. 
For the quantum Grothendieck rings of the quantum loop algebras of non-simply-laced types, the positivity of the corresponding Kazhdan--Lusztig polynomials is proved in \cite{FHOO} by an isomorphism with the quantum Grothendieck ring of the simply-laced type related by unfolding, which induces a bijection between the canonical bases, so that the structure constants with respect to the canonical bases are non-negative as in the simply-laced type. 

Based on several examples in \cite[Appendix A.3]{JLO1}\footnote{We remark that three polynomials in \cite[Example A.3]{JLO1} should be corrected to $P_{X_{2,0}^2X_{1,1}X_{1,3},\,X_{2,0}X_{1,1}^3}(q)=q^7$, $P_{X_{2,0}^2X_{2,4},\,X_{2,0}X_{2,2}}(q)=q^3+q^9$ and $P_{X_{2,0}^2X_{2,4},\,X_{1,1}^3}(q)=q^{12}$ for type $\mathsf{G}_2$.}, the coefficients of $P_{m,m'}(q)$ were initially expected to be non-negative for $\gfold$ of non-simply-laced type, and we were inspired to investigate their positivity by many other examples and also by the proof of the positivity of the Kazhdan--Lusztig polynomials for non-simply-laced types in \cite{FHOO}. However, in this note, we give an explicit example for which the Kazhdan--Lusztig polynomial has a negative coefficient. 

Let $\gfold$ be of type $\mathsf{C}_4$, and put $m=X_{3,0}^{2}X_{3,6}^{2}X_{4,3}$ and $m'=X_{3,0}X_{3,2}X_{3,4}X_{3,6}$. Then $m'\prec_{\mathrm{N}}m$ and
{\abovedisplayskip=1\abovedisplayskip \belowdisplayskip=1\belowdisplayskip \abovedisplayshortskip=1\abovedisplayshortskip \belowdisplayshortskip=1\belowdisplayshortskip
\begin{equation}\label{eq:main}
 P_{m,m'}(q)=-q+q^{3}+3q^{5}+q^{7}
\end{equation}}%
(Theorem~\ref{thm:C4}).
By \eqref{eq:main}, the structure constants of the canonical basis of $\Kq(\gfold)$ do not all belong to $\Z_{\ge0}[q^{\pm1/2}]$ for type $\mathsf{C}_4$ (Corollary~\ref{cor:str}). 
This phenomenon parallels the failure of positivity for structure constants of the Chevalley generators on the global crystal bases of irreducible modules, which was observed by Yamane for $U_q(\mathsf{G}_2)$ \cite{Ya94}.

The pair $(m,m')$ in \eqref{eq:main} lies in the heart subring $\mf{K}_{q,Q}$ of $\Kq(\gfold)$ for the Dynkin quiver $Q$ with the height function $\xi=(6,7,6,7)$. Through the isomorphism between the unipotent quantum coordinate algebra of type $\mathsf{C}_4$ and $\mf{K}_{q,Q}$ (Theorem~\ref{thm:JLO2}), it follows from \eqref{eq:main} that a dual canonical basis element has the coefficient $-q+q^{3}+3q^{5}+q^{7}$ in the expansion of a dual PBW monomial of weight $2\al_1+4\al_2+6\al_3+3\al_4$ (Corollary~\ref{cor:dual}), and the structure constants of the dual canonical basis do not all belong to $\Z_{\ge0}[q^{\pm1/2}]$ in general (Corollary~\ref{cor:str}).
Note that, for the examples of non-positive structure constants of the canonical bases of the negative halves of the quantized enveloping algebras of types $\mathsf{B}_4$, $\mathsf{C}_3$ and $\mathsf{G}_2$ given in \cite{Tsu10}, the corresponding polynomials $P_{m,m'}(q)$ belong to $q\Z_{\ge0}[q]$ (Remark~\ref{rem:imag}).

We then extend \eqref{eq:main} to higher rank by the freezing operators of \cite{FQ}. For simple Lie algebras $\gfold$ and $\tilde{\gfold}$ such that the Dynkin diagram of $\gfold$ is contained in that of $\tilde{\gfold}$ with the same symmetrizers, the freezing operator sends the $(q,t)$-characters of the simple modules over the quantum loop algebra of $\tilde{\gfold}$ to those of $\gfold$. 
We show that a similar freezing operator is also compatible with the quantum virtual Grothendieck rings, that is, it sends the elements $F_q(\ul{m})$, $E_q(\ul{m})$ and $L_q(\ul{m})$ of $\Kq(\tilde{\gfold})$ to those of $\Kq(\gfold)$ (Theorem~\ref{thm:freezing}), so that every polynomial $P_{m,m'}(q)$ of $\gfold$ is also such a polynomial of $\tilde{\gfold}$ (Corollary~\ref{cor:freezing}). As a consequence, the polynomial \eqref{eq:main} occurs in type $\mathsf{C}_n$ for every $n\ge4$ (Theorem~\ref{thm:Cn}). 

We use the freezing operators since they can be applied to all pairs of dominant monomials, whereas the inclusion of the unipotent quantum coordinate algebra of type $\mathsf{C}_4$ into that of type $\mathsf{C}_n$ applies only to pairs in heart subrings (Remark~\ref{rem:sub}). 
Moreover, from the pairs of types $\mathsf{B}_3$, $\mathsf{B}_4$, $\mathsf{C}_2$ and $\mathsf{C}_3$ in Section~\ref{sec:other}, which do not lie in heart subrings, we obtain pairs in heart subrings of larger types by the freezing operators (Table~\ref{tab:hearts}), for which the polynomials $P_{m,m'}(q)$ have also been computed in the negative halves of the quantized enveloping algebras by the GAP package QuaGroup (Appendix~\ref{app:gap}). 
By these results and the pairs of dominant monomials in Section~\ref{sec:other},
we conclude that, for every $\gfold$ of non-simply-laced type, there exist dominant monomials $m'\prec_{\mathrm{N}}m$ such that $P_{m,m'}(q)$ has a negative coefficient, and the structure constants of the canonical basis of $\Kq(\gfold)$ do not all belong to $\Z_{\ge0}[q^{\pm1/2}]$ (Theorem~\ref{thm:all}).
Since such pairs exist in heart subrings for types $\mathsf{B}_n$ $(n\ge5)$, $\mathsf{C}_n$ $(n\ge4)$ and $\mathsf{F}_4$, the same holds for the dual canonical bases of these types by Theorem~\ref{thm:JLO2} (Corollary~\ref{cor:dual} and Theorem~\ref{thm:all}). 
On the other hand, for $\gfold$ of type $\mathsf{B}_2 \cong \mathsf{C}_2$, the polynomials $P_{m,m'}(q)$ with $m,m'$ in a heart subring belong to $q\Z_{\ge0}[q]$ by \cite{Xi99} and Theorem~\ref{thm:JLO2}.
We remark that we have not found an example for which $P_{m,m'}(q)$ has a negative coefficient in heart subrings for types $\mathsf{B}_3$, $\mathsf{B}_4$, $\mathsf{C}_3$ and $\mathsf{G}_2$ (Section~\ref{sec:other}).

\looseness=-1 The element $L_q(\ul{m})$ for $m$ in \eqref{eq:main} is not real (Proposition~\ref{prop:nonreal}), 
so that it corresponds to an imaginary vector in the sense of Leclerc \cite{Le03} (Section~\ref{ssec:imagvec}). 
On the other hand, for a dominant monomial $m$ such that $L_q(\ul{m})$ is real, it is conjectured in \cite[Conjecture 3]{JLO1} that $L_q(\ul{m})$ has coefficients in $\Z_{\ge0}[q^{\pm1/2}]$. This was proved by Lee and Oh for the fundamental polynomials $L_q(\ul{X_{i,p}})$ and for the truncated Kirillov--Reshetikhin (KR) polynomials in heart subrings \cite[Theorem 7.1 and Corollary 7.2]{LO26}.
From this conjecture and many non-trivial examples, we expected that $P_{m,m'}(q)$ also has non-negative coefficients if $L_q(\ul{m})$ is real.
However, in the course of preparing this note, we have found several pairs of dominant monomials for which $L_q(\ul{m})$ is real and $P_{m,m'}(q)$ has a negative coefficient. Using the freezing operators, we obtain such a pair of type $\mathsf{F}_4$ in a heart subring from a pair of type $\mathsf{B}_3$ (see \eqref{eq:F4pair} and Proposition~\ref{prop:F4real}). Moreover, $P_{m,m'}(q)$ may have a negative coefficient even if $L_q(\ul{m})$ is a KR-polynomial (Remark~\ref{rem:KR}).
In contrast, the elements $L_q(\ul{m})$ corresponding to the imaginary vectors of types $\mathsf{B}_3$, $\mathsf{C}_3$ and $\mathsf{G}_2$ given by Leclerc are not real, but the associated polynomials $P_{m,m'}(q)$ all belong to $q\Z_{\ge0}[q]$ (Proposition~\ref{prop:imag}).
Hence, in general, the existence of a negative coefficient of $P_{m,m'}(q)$ is not determined by whether $L_q(\ul{m})$ is real or not.

This note is organized as follows.
In Section~\ref{sec:setting}, we recall the quantum virtual Grothendieck ring $\Kq(\gfold)$ with the elements $F_q(\ul{m})$, $E_q(\ul{m})$ and $L_q(\ul{m})$, the relation between its heart subrings and the dual canonical basis, and the truncation.
In Section~\ref{sec:freezing}, we define the freezing operators on $\Kq(\gfold)$, and we prove that they are compatible with the bases of $\Kq(\gfold)$ (Theorem~\ref{thm:freezing}).
In Section~\ref{sec:ex}, we prove \eqref{eq:main} (Theorem~\ref{thm:C4}) and present its computation in detail, extend it to type $\mathsf{C}_n$ with $n\ge4$ (Theorem~\ref{thm:Cn}), and interpret these results in terms of the dual canonical basis (Corollaries~\ref{cor:dual} and \ref{cor:str}). We also show that $L_q(\ul{m})$ for $m$ in \eqref{eq:main} is not real (Proposition~\ref{prop:nonreal}).
In Section~\ref{sec:other}, we give pairs for which $P_{m,m'}(q)$ has a negative coefficient in the other types, and we obtain Theorem~\ref{thm:all} as a consequence. We also give a pair of type $\mathsf{F}_4$ in a heart subring for which $P_{m,m'}(q)$ has a negative coefficient and $L_q(\ul{m})$ is real (see \eqref{eq:F4pair} and Proposition~\ref{prop:F4real}).
In Appendix~\ref{app:gap}, we give codes for the GAP package QuaGroup for the coefficient in Corollary~\ref{cor:dual} with $n=4$, for the polynomials computed in Section~\ref{ssec:C4}, for the polynomials of the pairs in Remark~\ref{rem:KR}, Table~\ref{tab:hearts} and \eqref{eq:F4pair}, and for the coefficient in Remark~\ref{rem:nonrealgap}.

\subsection*{Acknowledgement}
I.-S.~Jang is supported by the National Research Foundation of Korea (NRF) grant funded by the Korea government(MSIT) (No.~RS-2026-25483668).
The author is very grateful to Kyu-Hwan Lee and Se-jin Oh for helpful discussions and encouraging him in the preparation of this work.
He also would like to sincerely thank Hironori Oya for valuable comments and for letting him know the references \cite{Qin20c, Qin26}.
In particular, Remark~\ref{rem:KLR} was written following these comments.
The author used SageMath \cite{Sage} and GAP4 \cite{GAP4}, together with QuaGroup of de Graaf \cite{QuaGroup}, to check the computations. The computations in this note were also verified by the C program of Nakajima\footnote{\url{https://member.ipmu.jp/hiraku.nakajima/Qchar/Qchar.html}}, adapted to the setting of \cite{JLO1}. They were also checked in the quantum shuffle algebra \cite{Le04}, using the Python program of Clark${}$\footnote{\url{https://github.com/seanianclark/quantum-enveloping-superalgebras}} for quantum shuffle superalgebras \cite{CHW16} in the non-super setting. The mutations in Table~\ref{tab:mut} were verified by the Java program of Keller\footnote{\url{https://webusers.imj-prg.fr/~bernhard.keller/quivermutation/}}.

\subsection*{AI usage}
The author used Codex (OpenAI) and Claude (Anthropic) for assistance with literature searches, with adapting known programs to the setting of this note to check the computations (e.g.,~Appendix \ref{app:gap}), and with drafting the exposition from the author's computations and notes. The author takes full responsibility for the content of this note.

\section{Preliminaries}\label{sec:setting}

\subsection{Cartan data}\label{ssec:cartan}
Let $\gfold$ be a complex finite-dimensional simple Lie algebra with index set $I$, Dynkin diagram $\triangle$, Cartan matrix $\mathsf{C}=(\mathsf{c}_{i,j})_{i,j\in I}$ and $\mathsf{D}=\mathrm{diag}(d_i\mid i\in I)$ such that $d_i\mathsf{c}_{i,j}=d_j\mathsf{c}_{j,i}$ and $\min_{i\in I}d_i=1$. Let $\al_i$ and $\varpi_i$ be the $i$-th simple root and the $i$-th fundamental weight, let $(\,\cdot\,,\cdot\,)$ be the symmetric bilinear form with $(\al_i,\al_j)=d_i\mathsf{c}_{i,j}$, and let $\Phi_+$ be the set of positive roots. Let $W$ be the Weyl group generated by the simple reflections $s_i$ $(i\in I)$, let $w_\circ$ be its longest element, and let $\mathsf{h}$ be the Coxeter number. For $i,j\in I$, let $d(i,j)$ be the distance between $i$ and $j$ in $\triangle$. We put $q_i=q^{d_i}$.

We refer to the published version of \cite{JLO1} for the numbering of its statements, and we follow the conventions of \cite[Section 2.1]{JLO1}. In particular, the Dynkin diagrams of non-simply-laced types are numbered as follows,
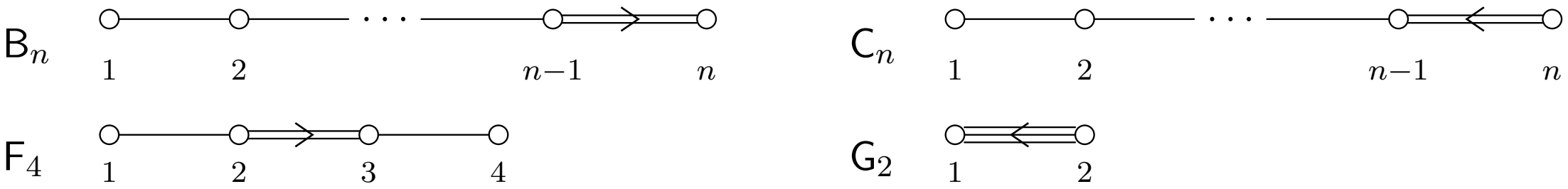
\[
\begin{array}{llll}
 \mathsf{B}_n & \vcenter{\xymatrix@R=0.3ex@C=5ex{ *=<5pt>[o][F]{} \ar@{-}[r] & *=<5pt>[o][F]{} \ar@{-}[r] & {\cdots} \ar@{-}[r] & *=<5pt>[o][F]{} \ar@{=}[r]|-{\dynkintip{1}} & *=<5pt>[o][F]{} \\ {\scriptstyle 1} & {\scriptstyle 2} & & {\scriptstyle n-1} & {\scriptstyle n} }} &
 \qquad\mathsf{C}_n & \vcenter{\xymatrix@R=0.3ex@C=5ex{ *=<5pt>[o][F]{} \ar@{-}[r] & *=<5pt>[o][F]{} \ar@{-}[r] & {\cdots} \ar@{-}[r] & *=<5pt>[o][F]{} \ar@{=}[r]|-{\dynkintip{-1}} & *=<5pt>[o][F]{} \\ {\scriptstyle 1} & {\scriptstyle 2} & & {\scriptstyle n-1} & {\scriptstyle n} }} \\[3ex]
 \mathsf{F}_4 & \vcenter{\xymatrix@R=0.3ex@C=5ex{ *=<5pt>[o][F]{} \ar@{-}[r] & *=<5pt>[o][F]{} \ar@{=}[r]|-{\dynkintip{1}} & *=<5pt>[o][F]{} \ar@{-}[r] & *=<5pt>[o][F]{} \\ {\scriptstyle 1} & {\scriptstyle 2} & {\scriptstyle 3} & {\scriptstyle 4} }} &
 \qquad\mathsf{G}_2 & \vcenter{\xymatrix@R=0.3ex@C=5ex{ *=<5pt>[o][F]{} \ar@3{-}[r]|-{\dynkintip{-1}} & *=<5pt>[o][F]{} \\ {\scriptstyle 1} & {\scriptstyle 2} }}
\end{array}
\]
so that $(d_i)_{i\in I}$ is $(2,\dots,2,1)$, $(1,\dots,1,2)$, $(2,2,1,1)$ and $(1,3)$, and $\mathsf{h}$ is $2n$, $2n$, $12$ and $6$ for types $\mathsf{B}_n$, $\mathsf{C}_n$, $\mathsf{F}_4$ and $\mathsf{G}_2$, respectively.

\subsection{Quantum loop algebras}\label{ssec:qla}
In this subsection and in Section~\ref{ssec:FQ}, we follow the notations of \cite[Sections 2 and 3]{FHOO}, except that, as in \cite{FQ}, $q$ is a non-zero complex number which is not a root of unity, and the variables $Y_{i,p}$ are taken for all $(i,p)\in I\times\Z$. Here $q$ should not be confused with the indeterminate $q$ in the other parts of this note, and $t$ is an indeterminate.

Let $U_q(L\gfold)$ be the quantum loop algebra of $\gfold$, and let $\Cscr$ be the category of finite-dimensional $U_q(L\gfold)$-modules of type $\mathbf{1}$. For $M\in\Cscr$, let $\chi_q(M)$ be the $q$-character of $M$, which is a Laurent polynomial in the variables $Y_{i,a}$ for $i\in I$ and $a\in\C^\times$. The map $M\mapsto\chi_q(M)$ induces an injective ring homomorphism from the Grothendieck ring of $\Cscr$ to $\Z[Y_{i,a}^{\pm1}\mid i\in I,\,a\in\C^\times]$ \cite[Theorem 3]{FR99}. Put $Y_{i,p}=Y_{i,q^{p}}$ for $(i,p)\in I\times\Z$, and let $\mc{Y}=\Z[Y_{i,p}^{\pm1}\mid(i,p)\in I\times\Z]$. A monomial in $\mc{Y}$ is called dominant if it is a product of the variables $Y_{i,p}$. For a dominant monomial $m$ in $\mc{Y}$, let $L(m)$ be the corresponding simple module in $\Cscr$, and let $\Cscr_{\Z}$ be the Serre subcategory of $\Cscr$ generated by the simple modules $L(m)$ for the dominant monomials $m$ in $\mc{Y}$. For $(i,p)\in I\times\Z$, put
\[
 A_{i,p}=Y_{i,p-d_i}Y_{i,p+d_i}\prod_{j\,;\,\mathsf{c}_{j,i}=-1}Y_{j,p}^{-1}\prod_{j\,;\,\mathsf{c}_{j,i}=-2}Y_{j,p-1}^{-1}Y_{j,p+1}^{-1}\prod_{j\,;\,\mathsf{c}_{j,i}=-3}Y_{j,p-2}^{-1}Y_{j,p}^{-1}Y_{j,p+2}^{-1},
\]
and, for monomials $m$ and $m'$ in $\mc{Y}$, we write $m'\le m$ if $m'^{-1}m$ is a product of monomials $A_{i,p}$ for $(i,p)\in I\times\Z$, and $m'<m$ if moreover $m'\neq m$. This order is called the Nakajima order.

The quantum torus $\mc{Y}_t$ is the $\Z[t^{\pm1/2}]$-algebra generated by $\wt{Y}_{i,p}^{\pm1}$ for $(i,p)\in I\times\Z$ with the relations $\wt{Y}_{i,p}\wt{Y}_{j,s}=t^{\mathscr{N}(i,p;j,s)}\,\wt{Y}_{j,s}\wt{Y}_{i,p}$, where the integers $\mathscr{N}(i,p;j,s)$ are given by the inverse of the quantum Cartan matrix of $\gfold$. Let $\mathrm{ev}_{t=1}\colon\mc{Y}_t\to\mc{Y}$ be the specialization at $t=1$, which sends $t^{1/2}$ to $1$ and $\wt{Y}_{i,p}$ to $Y_{i,p}$, and let $x\mapsto\overline{x}$ be the bar involution of $\mc{Y}_t$, which is the anti-involution sending $t^{1/2}$ to $t^{-1/2}$ and $\wt{Y}_{i,p}$ to $t\wt{Y}_{i,p}$. For a monomial $m$ in $\mc{Y}$, let $\ul{m}$ be the bar-invariant monomial in $\mc{Y}_t$ with $\mathrm{ev}_{t=1}(\ul{m})=m$, for instance, $\ul{Y_{i,p}}=t^{1/2}\wt{Y}_{i,p}$. For $i\in I$, let $\mc{K}_{i,t}$ be the $\Z[t^{\pm1/2}]$-subalgebra of $\mc{Y}_t$ generated by $\wt{Y}_{i,p}(1+t^{-1}\ul{A_{i,p+d_i}^{-1}})$ for $p\in\Z$ and by $\wt{Y}_{j,s}^{\pm1}$ for $j\neq i$ and $s\in\Z$. The quantum Grothendieck ring of $\Cscr_{\Z}$ is
\[
 \mc{K}_t(\Cscr_{\Z})=\bigcap_{i\in I}\mc{K}_{i,t}.
\]
For a dominant monomial $m$ in $\mc{Y}$, let $F_t(m)$ be the unique element of $\mc{K}_t(\Cscr_{\Z})$ in which $\ul{m}$ is the only dominant monomial, with the coefficient $1$ \cite[Theorem 5.11]{H04}, \cite[Theorem 7.2]{Her05}. For $m=Y_{i_1,p_1}\cdots Y_{i_l,p_l}$ with $p_1\le\dots\le p_l$, put
\[
 E_t(m)=t^{b}\,F_t(Y_{i_1,p_1})\cdots F_t(Y_{i_l,p_l}),\qquad b=-\frac12\sum_{1\le a<a'\le l}\mathscr{N}(i_a,p_a;i_{a'},p_{a'}),
\]
where $E_t(m)$ does not depend on the order of the factors with the same $p_a$ \cite[Lemma~5.12]{H04}. Then there exists a unique bar-invariant element $L_t(m)$ of $\mc{K}_t(\Cscr_{\Z})$, which is called the $(q,t)$-character of $L(m)$, such that
\[
 L_t(m)-E_t(m)\in\sum_{m'<m}t\Z[t]\,E_t(m'),
\]
where $m'$ runs over the dominant monomials \cite[Theorem 6.9]{H04}. If $\gfold$ is of simply-laced type, then
\begin{equation}\label{eq:evt}
 \mathrm{ev}_{t=1}\big(L_t(m)\big)=\chi_q(L(m))
\end{equation}
for every dominant monomial $m$ in $\mc{Y}$ \cite[Theorem 8.1]{Nak04}, and \eqref{eq:evt} is conjectured for every $\gfold$ in \cite[Conjecture 7.3]{H04}. The conjecture is proved for $\gfold$ of type $\mathsf{B}_n$ in \cite[Corollary 11.4 (ii)]{FHOO} and for $\gfold$ of type $\mathsf{C}_n$ in \cite[Theorem 2.13]{FQ}.

\subsection{Quantum virtual Grothendieck rings}\label{ssec:qvgr}
In the rest of this section, $q$ is an indeterminate. We recall the quantum virtual Grothendieck ring $\Kq(\gfold)$ and its bases from \cite{KO23,JLO1}.

\subsubsection{}\label{ssec:Ngen}
Let $\underline{\mathsf{C}}(t)$ be the $t$-quantized Cartan matrix, which is obtained from $\mathsf{C}$ by replacing every diagonal entry with $t+t^{-1}$, and let $\widetilde{\underline{\mathsf{R}}}(t)=(\widetilde{\underline{\mathsf{R}}}_{i,j}(t))_{i,j\in I}$ be the inverse of $\underline{\mathsf{R}}(t)=\underline{\mathsf{C}}(t)\mathsf{D}^{-1}$. Let $\widetilde{\underline{\mathsf{R}}}_{i,j}(t)=\sum_{u\in\Z}\widetilde{\mathsf{r}}_{i,j}(u)t^{u}$ be the Laurent expansion at $t=0$, and let $\widetilde{\triangle}_0=\{(i,p)\in I\times\Z \mid p-\xi_i\in2\Z\}$, where $\xi\colon I\to\Z$ is a height function, that is, $|\xi_i-\xi_j|=1$ for $d(i,j)=1$, with $\xi_1\equiv0\pmod 2$, so that $\widetilde{\triangle}_0=\{(i,p)\in I\times\Z \mid p\equiv d(1,i) \pmod 2\}$. For $(i,p),(j,s)\in I\times\Z$, put
\[
 \underline{\mathcal{N}}(i,p;j,s)=\widetilde{\mathsf{r}}_{i,j}(p-s-1)-\widetilde{\mathsf{r}}_{i,j}(s-p-1)-\widetilde{\mathsf{r}}_{i,j}(p-s+1)+\widetilde{\mathsf{r}}_{i,j}(s-p+1).
\]
Then $\underline{\mathcal{N}}(i,p;j,s)$ depends only on $i$, $j$ and $s-p$, and $\underline{\mathcal{N}}(j,s;i,p)=-\underline{\mathcal{N}}(i,p;j,s)=\underline{\mathcal{N}}(i,s;j,p)$. Writing $\underline{\mathcal{N}}(i,0;j,s)$ for $\underline{\mathcal{N}}(i,p;j,p+s)$, we have $\underline{\mathcal{N}}(i,0;j,s)=\widetilde{\mathsf{r}}_{i,j}(s+1)-\widetilde{\mathsf{r}}_{i,j}(s-1)$ for $s>0$.

\subsubsection{}\label{ssec:torus}
The quantum torus $(\mc{X}_q,*)$ is the $\Z[q^{\pm1/2}]$-algebra generated by $\wt{X}_{i,p}^{\pm1}$ for $(i,p)\in\widetilde{\triangle}_0$ with the relations $\wt{X}_{i,p}*\wt{X}_{j,s}=q^{\underline{\mathcal{N}}(i,p;j,s)}\,\wt{X}_{j,s}*\wt{X}_{i,p}$, and its bar involution $x\mapsto\overline{x}$ is the anti-involution sending $q^{1/2}$ to $q^{-1/2}$ and $\wt{X}_{i,p}$ to $q_i\wt{X}_{i,p}$. For a monomial $m$ in the commuting variables $X_{i,p}^{\pm1}$, let $u_{i,p}(m)$ be the exponent of $X_{i,p}$ in $m$, and let $\ul{m}\in\mc{X}_q$ be the corresponding bar-invariant monomial, for instance, $\ul{X_{i,p}}=q^{d_i/2}\wt{X}_{i,p}$. Let $\mc{M}$ be the set of these monomials $m$, and let $\mc{M}_+$ be the set of dominant monomials in $\mc{M}$, that is, the monomials $m$ with $u_{i,p}(m)\ge0$ for all $(i,p)\in\widetilde{\triangle}_0$. For $m,m'\in\mc{M}$, put $\underline{\mathcal{N}}(m,m')=\sum u_{i,p}(m)\,u_{j,s}(m')\,\underline{\mathcal{N}}(i,p;j,s)$, where the sum is over $(i,p),(j,s)\in\widetilde{\triangle}_0$. We regard $\mc{M}$ as an abelian group with respect to the multiplication of monomials.

\begin{prop}\label{prop:Nbil}\leavevmode
\begin{enumerate}[label=\textup{(\arabic*)}]
\item The map $\underline{\mathcal{N}}\colon\mc{M}\times\mc{M}\to\Z$ is $\Z$-bilinear, that is, for $m,m',m''\in\mc{M}$, we have
\[
 \underline{\mathcal{N}}(mm',m'')=\underline{\mathcal{N}}(m,m'')+\underline{\mathcal{N}}(m',m'')\qquad\text{and}\qquad\underline{\mathcal{N}}(m,m'm'')=\underline{\mathcal{N}}(m,m')+\underline{\mathcal{N}}(m,m'').
\]
\item For $m,m'\in\mc{M}$, we have
\begin{equation}\label{eq:mult}
 \ul{m}*\ul{m'}=q^{\,\underline{\mathcal{N}}(m,m')/2}\;\ul{mm'}.
\end{equation}
\end{enumerate}
\end{prop}
\begin{proof}
(1) Since $u_{i,p}(mm')=u_{i,p}(m)+u_{i,p}(m')$ for $(i,p)\in\widetilde{\triangle}_0$, we have
\[
 \underline{\mathcal{N}}(mm',m'')=\sum\big(u_{i,p}(m)+u_{i,p}(m')\big)\,u_{j,s}(m'')\,\underline{\mathcal{N}}(i,p;j,s)=\underline{\mathcal{N}}(m,m'')+\underline{\mathcal{N}}(m',m'').
\]
The second equality is shown in the same way.

(2) The elements $\ul{m}$, $\ul{m'}$ and $\ul{mm'}$ are products of the elements $\wt{X}_{i,p}^{\pm1}$ up to powers of $q^{1/2}$. Hence, by the relations of $\mc{X}_q$, we have
\[
 \ul{m}*\ul{m'}=q^{\,\underline{\mathcal{N}}(m,m')}\,\ul{m'}*\ul{m}\qquad\text{and}\qquad\ul{m}*\ul{m'}=q^{\,c}\,\ul{mm'}\quad\text{for some $c\in\tfrac12\Z$}.
\]
Since the bar involution is an anti-involution which fixes $\ul{m}$, $\ul{m'}$ and $\ul{mm'}$, the second equality implies $\ul{m'}*\ul{m}=q^{-c}\,\ul{mm'}$. Therefore, we have
\[
 q^{\,c}\,\ul{mm'}=\ul{m}*\ul{m'}=q^{\,\underline{\mathcal{N}}(m,m')}\,\ul{m'}*\ul{m}=q^{\,\underline{\mathcal{N}}(m,m')-c}\,\ul{mm'},
\]
so that $c=\underline{\mathcal{N}}(m,m')/2$.
\end{proof}

An element of $\mc{X}_q$ is bar-invariant if and only if its coefficients with respect to the monomials $\ul{m}$ are invariant under $q^{1/2}\mapsto q^{-1/2}$. For $x\in\mc{X}_q$ and $m\in\mc{M}$, we denote by $[x]_m$ the coefficient of $\ul{m}$ in $x$, and we say that $\ul{m}$ is a monomial of $x$ if $[x]_m\neq0$.

\subsubsection{}\label{ssec:K}
For $(i,p+1)\in\widetilde{\triangle}_0$, put
\begin{equation}\label{eq:B}
 \vcenter{\hbox{$\displaystyle B_{i,p}=X_{i,p-1}X_{i,p+1}\prod_{j\,;\,d(i,j)=1}X_{j,p}^{\mathsf{c}_{j,i}}.$}}
\end{equation}
As for the monomials $A_{i,p}$ \cite[Proposition 3.8]{H04}, the monomials $B_{i,p}$ are algebraically independent.

\begin{prop}\label{prop:indep}
The monomials $B_{i,p}$ are algebraically independent in $\Z[X_{j,s}^{\pm1}\mid(j,s)\in\widetilde{\triangle}_0]$.
\end{prop}
\begin{proof}
In a product $\prod B_{j,s}^{a_{j,s}}$ with $a_{j,s}\in\Z$, the exponent of $X_{i,p+1}$ is
\[
 a_{i,p}+a_{i,p+2}+\sum_{j\,;\,d(i,j)=1}\mathsf{c}_{i,j}\,a_{j,p+1},
\]
which is equal to $a_{i,p}$ when $p$ is the largest integer with $a_{j,p}\neq0$ for some $j$. Hence a non-trivial product is not equal to $1$, so that the monomials $\prod B_{j,s}^{a_{j,s}}$ with $a_{j,s}\in\Z_{\ge0}$ are pairwise distinct. Since $\mc{M}$ is a $\Z$-basis of this ring, they are linearly independent over $\Z$, which proves the assertion.
\end{proof}

For $m,m'\in\mc{M}$, we write $m'\preccurlyeq_{\mathrm{N}}m$ if $m'^{-1}m$ is a product of monomials $B_{i,p}$, and we write $m'\prec_{\mathrm{N}}m$ if moreover $m'\neq m$. This order on $\mc{M}$ is also called the Nakajima order. Moreover, we have
\begin{equation}\label{eq:NXB}
\begin{aligned}
 \underline{\mathcal{N}}(X_{i,p},B_{j,s})&=\delta_{i,j}\,(\delta_{p-s,1}-\delta_{p-s,-1})\,(\al_i,\al_i),\\
 \underline{\mathcal{N}}(B_{i,t},B_{j,u})&=\begin{cases} \pm(\al_i,\al_i) & \text{if $(i,t)=(j,u\pm2)$},\\ \pm2(\al_i,\al_j) & \text{if $d(i,j)=1$ and $t=u\pm1$},\\ 0 & \text{otherwise}\end{cases}
\end{aligned}
\end{equation}
for $(i,p),(j,s+1),(i,t+1),(j,u+1)\in\widetilde{\triangle}_0$.

 For $i\in I$, let $\mf{K}_{i,q}(\gfold)$ be the $\Z[q^{\pm1/2}]$-subalgebra of $\mc{X}_q$ generated by $\wt{X}_{j,s}^{\pm1}$ for $j\neq i$ and by $\wt{X}_{i,l}*(1+q_i^{-1}\ul{B_{i,l+1}^{-1}})=q^{-d_i/2}(\ul{X_{i,l}}+\ul{X_{i,l}B_{i,l+1}^{-1}})$ for $(j,s),(i,l)\in\widetilde{\triangle}_0$. We set
\[
 \Kq(\gfold)=\bigcap_{i\in I}\mf{K}_{i,q}(\gfold),
\]
which is called the quantum virtual Grothendieck ring associated with $\gfold$.

\subsubsection{}\label{ssec:qalgo}
For a dominant monomial $m$, let $F_q(\ul{m})$ be the unique element of $\Kq(\gfold)$ in which $\ul{m}$ is the only dominant monomial, with the coefficient $1$. We recall the $q$-algorithm computing $F_q(\ul{m})$ (see~\cite[Section 5.2]{JLO1} for more details), which is a $q$-analogue of the algorithm of Frenkel and Mukhin \cite[Section 5.5]{FM01} (cf.~\cite[Definition 5.19]{H04}).

A monomial $M$ is $j$-dominant if $u_{j,l}(M)\ge0$ for all $l$. For a $j$-dominant monomial $M$, let $F_{j,q}(\ul{M})$ be the unique element of $\mf{K}_{j,q}(\gfold)$ in which $\ul{M}$ is the unique $j$-dominant monomial, %
with the coefficient $1$ \cite[Proposition 5.35]{JLO1}. 

Let $m$ be a dominant monomial. We say that a monomial $m'$ is generated from $m$ if there is a sequence $m=m^{(0)},m^{(1)},\dots,m^{(r)}=m'$ such that, for each $1\le k\le r$, there is $j\in I$ for which $m^{(k-1)}$ is $j$-dominant and $m^{(k)}=m^{(k-1)}\prod_{l}B_{j,l+1}^{-a_l}$ with $0\le a_l\le u_{j,l}(m^{(k-1)})$. Let $m_0=m,m_1,m_2,\dots$ be the monomials generated from $m$, enumerated in an order compatible with $\preccurlyeq_{\mathrm{N}}$, that is, $m_v\prec_{\mathrm{N}}m_u$ implies $u<v$. 

The coefficients $s(m_v)(q)\in\Z[q^{\pm1/2}]$ and $s_j(m_v)(q)\in\Z[q^{\pm1/2}]$ are defined inductively by $s(m_0)(q)=1$, $s_j(m_0)(q)=0$,
\begin{equation} \label{eq:sj and s}
\begin{split}
 s_j(m_v)(q)=\sum_{u<v}\big(s(m_u)(q)-s_j(m_u)(q)\big)\,[F_{j,q}(\ul{m_u})]_{m_v},\\
 s(m_v)(q)=\begin{cases} s_j(m_v)(q) & \text{if $m_v$ is not $j$-dominant},\\ 0 & \text{if $m_v$ is dominant and $v>0$},\end{cases}
\end{split}
\end{equation}
where $F_{j,q}(\ul{m_u})$ is assumed to be $0$ if $m_u$ is not $j$-dominant. The coefficient $s_j(m_v)(q)$ is determined by the coefficients $s(m_u)(q)$ and $s_j(m_u)(q)$ for $u<v$. If $m_v$ is not dominant, then $s(m_v)(q)=s_i(m_v)(q)$ for any $i\in I$ such that $m_v$ is not $i$-dominant, which does not depend on the choice of $i$ (cf.~\cite[Lemma 5.22]{H04}). In particular, if $m_v$ is $j$-dominant but not dominant, then $s(m_v)(q)$ is determined by $s_i(m_v)(q)$ for such $i\neq j$, and it may be different from $s_j(m_v)(q)$.

Note that the $q$-algorithm is well-defined and never fails. Furthermore, it terminates after finitely many steps, that is, $s(m_v)(q)=0$ except for finitely many $v$.
By \cite[Proposition 5.26]{JLO1}, we have
\begin{equation}\label{eq:Fq}
	F_q(\ul{m})=\sum_{v}s(m_v)(q)\,\ul{m_v} \in \Kq(\gfold),
\end{equation}
where $m_v\prec_{\mathrm{N}}m$ for all $v>0$. Indeed, let $j\in I$. If $m_v$ is $j$-dominant, then the coefficient of $\ul{m_v}$ in $F_{j,q}(\ul{m_v})$ is $1$, and if $m_v$ is not $j$-dominant, then $s(m_v)(q)=s_j(m_v)(q)$. In both cases, we have (recall \eqref{eq:sj and s})
\[
 s(m_v)(q)=s_j(m_v)(q)+\big(s(m_v)(q)-s_j(m_v)(q)\big)=\sum_{u\le v}\big(s(m_u)(q)-s_j(m_u)(q)\big)\,[F_{j,q}(\ul{m_u})]_{m_v},
\]
where $F_{j,q}(\ul{m_u})$ is assumed to be $0$ if $m_u$ is not $j$-dominant. Hence we obtain
\[
 F_q(\ul{m})=\sum_{v}s(m_v)(q)\,\ul{m_v}=\sum_{u}\big(s(m_u)(q)-s_j(m_u)(q)\big)\,F_{j,q}(\ul{m_u})\in\mf{K}_{j,q}(\gfold)
\]
for all $j\in I$ (cf.~\cite[Lemma 5.23]{H04}).
This is the reason why the definition of $s_j(m_v)(q)$ is given as in \eqref{eq:sj and s}. 
Note that $\ul{m}$ is the unique dominant monomial of $F_q(\ul{m})$, since $s(m_v)(q)=0$ if $m_v$ is dominant and $v>0$.

\begin{rem}\label{rem:qalgo}
Roughly speaking, the $q$-algorithm starts from $\ul{m}$ and expands the monomials $\ul{m_v}$ successively into $F_{j,q}(\ul{m_v})$ for all $j\in I$ such that $m_v$ is $j$-dominant. More precisely, let $j\in I$, and suppose that the elements $F_{j,q}(\ul{m_u})$ for $u<v$ are already added with the coefficients $s(m_u)(q)-s_j(m_u)(q)$. By \eqref{eq:sj and s}, the coefficient of $\ul{m_v}$ in the resulting sum is $s_j(m_v)(q)$. If $m_v$ is not $j$-dominant, then we have $s_j(m_v)(q)=s(m_v)(q)$, which is the coefficient of $\ul{m_v}$ in $F_q(\ul{m})$ by \eqref{eq:Fq}. If $m_v$ is $j$-dominant, then $s_j(m_v)(q)$ may be different from $s(m_v)(q)$, and the element $F_{j,q}(\ul{m_v})$ is added with the coefficient $s(m_v)(q)-s_j(m_v)(q)$, so that the coefficient of $\ul{m_v}$ becomes $s(m_v)(q)$. In this way, the coefficients are determined so that the resulting element belongs to $\mf{K}_{j,q}(\gfold)$ for all $j\in I$. Note that in the Frenkel--Mukhin algorithm \cite[Section 5.5]{FM01}, the monomials are expanded with respect to the subalgebras $U_{q_j}(\widehat{\mf{sl}}_2)$ for $j\in I$, and $s(m_v)(q)$ and $s_j(m_v)(q)$ correspond to the coefficient $s$ of a monomial and its coloring $\{s_j\}_{j\in I}$, where $s_j$ is regarded as the number of copies of the monomial which come from the expansions with respect to $U_{q_j}(\widehat{\mf{sl}}_2)$.
\end{rem}

\subsubsection{}\label{ssec:bases}
For a dominant monomial $m$, put
\begin{equation}\label{eq:E}
 E_q(\ul{m})=q^{\,b}\,F_q(\ul{X_{i_1,k_1}})*\cdots*F_q(\ul{X_{i_r,k_r}}),\qquad b=-\frac12\sum_{1\le s<s'\le r}\underline{\mathcal{N}}(i_s,k_s;i_{s'},k_{s'}),
\end{equation}
where $X_{i_1,k_1},\dots,X_{i_r,k_r}$ are the factors of $m$, repeated according to their exponents, with $k_1\le\dots\le k_r$ and $i_s\le i_{s+1}$ if $k_s=k_{s+1}$. The following characterization of the canonical basis is used repeatedly in this note.

\begin{theorem}[\!\!{\cite[Theorem 5.31]{JLO1}}]\label{thm:canonical}
For a dominant monomial $m$, there exists a unique bar-invariant element $L_q(\ul{m})$ of $\Kq(\gfold)$ such that
\begin{equation}\label{eq:LE}
 L_q(\ul{m})-E_q(\ul{m})\in\sum_{m'\prec_{\mathrm{N}}m}q\Z[q]\,E_q(\ul{m'}).
\end{equation}
\end{theorem}

In \cite[Theorem 5.31]{JLO1}, the element $L_q(\ul{m})$ is characterized by its bar-invariance and \eqref{eq:KL}. The transition matrix between the standard basis and the canonical basis in \eqref{eq:KL} is unitriangular with the off-diagonal entries in $q\Z[q]$, and so is its inverse, so that \eqref{eq:KL} is equivalent to \eqref{eq:LE}. By \eqref{eq:Fq}, \eqref{eq:E} and \eqref{eq:LE}, every monomial of $F_q(\ul{m})$, $E_q(\ul{m})$ and $L_q(\ul{m})$ is of the form $\ul{y}$ with $y\preccurlyeq_{\mathrm{N}}m$.

Let $m'\prec_{\mathrm{N}}m$ be dominant monomials, and let
\[
 m=z_0>z_1>\cdots>z_N=m'
\]
be the dominant monomials $y$ with $m'\preccurlyeq_{\mathrm{N}}y\preccurlyeq_{\mathrm{N}}m$, where $>$ is a total order compatible with $\preccurlyeq_{\mathrm{N}}$, that is, $z_l\prec_{\mathrm{N}}z_k$ implies $k<l$. Note that the converse does not hold in general, since $\preccurlyeq_{\mathrm{N}}$ is only a partial order. For instance, $z_1$ and $z_2$ in Table~\ref{tab:interval} are incomparable. For $0\le k<l\le N$ with $z_l\prec_{\mathrm{N}}z_k$, let $e_{k,l}$ and $\la_{k,l}$ be the coefficients of $\ul{z_l}$ in $E_q(\ul{z_k})$ and in $L_q(\ul{z_k})$, respectively, and put $P_{k,l}=P_{z_k,z_l}(q)$.

\begin{prop}\label{prop:alg}
Let $0\le k<l\le N$ with $z_l\prec_{\mathrm{N}}z_k$.
\begin{enumerate}[label=\textup{(\arabic*)}]
\item Let $X_{i_1,k_1},\dots,X_{i_r,k_r}$ be the factors of $z_k$ and let $b$ be as in \eqref{eq:E}. Then
\begin{equation}\label{eq:tuples}
 e_{k,l}=\sum_{(\nu_1,\dots,\nu_r)}q^{\,n(\nu_1,\dots,\nu_r)}\prod_{s=1}^{r}[F_q(\ul{X_{i_s,k_s}})]_{\nu_s},\qquad n(\nu_1,\dots,\nu_r)=b+\frac12\sum_{1\le s<s'\le r}\underline{\mathcal{N}}(\nu_s,\nu_{s'}),
\end{equation}
where the sum is over the tuples $(\nu_1,\dots,\nu_r)$ such that $\ul{\nu_s}$ is a monomial of $F_q(\ul{X_{i_s,k_s}})$ for $1\le s\le r$ and $\nu_1\cdots\nu_r=z_l$.
\item Put
\begin{equation}\label{eq:c}
 c_{k,l}=e_{k,l}-\sum_{j\,;\,z_l\prec_{\mathrm{N}}z_j\prec_{\mathrm{N}}z_k}P_{k,j}\,\la_{j,l}.
\end{equation}
Then $c_{k,l}=\la_{k,l}+P_{k,l}$. Moreover, $P_{k,l}$ is the sum of the terms $(c_{k,l}^{(n)}-c_{k,l}^{(-n)})q^{n}$ for $n>0$, and $\la_{k,l}=c_{k,l}-P_{k,l}$, where $c^{(n)}_{k,l}$ is the coefficient of $q^{n}$ in $c_{k,l}$.
\end{enumerate}
\end{prop}
\begin{proof}
(1) By \eqref{eq:E}, we have
\[
 E_q(\ul{z_k})=q^{\,b}\sum_{(\nu_1,\dots,\nu_r)}\Big(\prod_{s=1}^{r}[F_q(\ul{X_{i_s,k_s}})]_{\nu_s}\Big)\,\ul{\nu_1}*\cdots*\ul{\nu_r},
\]
where $\ul{\nu_s}$ runs over the monomials of $F_q(\ul{X_{i_s,k_s}})$ for $1\le s\le r$. By Proposition~\ref{prop:Nbil} (1), we have $\underline{\mathcal{N}}(\nu_1\cdots\nu_{s'-1},\nu_{s'})=\sum_{s<s'}\underline{\mathcal{N}}(\nu_s,\nu_{s'})$ for $2\le s'\le r$, so that, by applying \eqref{eq:mult} repeatedly, we have
\[
 \ul{\nu_1}*\cdots*\ul{\nu_r}=q^{\frac12\sum_{1\le s<s'\le r}\underline{\mathcal{N}}(\nu_s,\nu_{s'})}\;\ul{\nu_1\cdots\nu_r}.
\]
Taking the coefficient of $\ul{z_l}$, we obtain \eqref{eq:tuples}.

(2) We take the coefficient of $\ul{z_l}$ on both sides of \eqref{eq:KL} for $E_q(\ul{z_k})$. If $y\prec_{\mathrm{N}}z_k$ is dominant and $\ul{z_l}$ is a monomial of $L_q(\ul{y})$, then $z_l\preccurlyeq_{\mathrm{N}}y$, so that $y=z_j$ for some $j$ with $z_l\preccurlyeq_{\mathrm{N}}z_j$. Since $\ul{z_l}$ has the coefficient $1$ in $E_q(\ul{z_l})$, and hence in $L_q(\ul{z_l})$ by \eqref{eq:LE}, we have
\[
 e_{k,l}=\la_{k,l}+P_{k,l}+\sum_{j\,;\,z_l\prec_{\mathrm{N}}z_j\prec_{\mathrm{N}}z_k}P_{k,j}\,\la_{j,l},
\]
that is, $c_{k,l}=\la_{k,l}+P_{k,l}$. Since $\la_{k,l}$ is bar-invariant, we have $\overline{c_{k,l}}=\la_{k,l}+\overline{P_{k,l}}$, and hence
\[
 P_{k,l}-\overline{P_{k,l}}=c_{k,l}-\overline{c_{k,l}}=\sum_{n\in\Z}\big(c_{k,l}^{(n)}-c_{k,l}^{(-n)}\big)q^{n}.
\]
Since $P_{k,l}\in q\Z[q]$ and $\overline{P_{k,l}}\in q^{-1}\Z[q^{-1}]$, the coefficient of $q^{n}$ in $P_{k,l}$ is $c_{k,l}^{(n)}-c_{k,l}^{(-n)}$ for $n>0$, which proves the remaining assertions.
\end{proof}

\begin{rem}\label{rem:alg}
Since every $j$ in the sum of \eqref{eq:c} satisfies $k<j<l$, we obtain $P_{k,l}$ and $\la_{k,l}$ by Proposition~\ref{prop:alg} and induction on $l-k$, and hence $P_{m,m'}(q)=P_{0,N}$. We emphasize that, in this computation, it is not necessary to expand the product \eqref{eq:E} for $E_q(\ul{z_k})$ and to simplify all its terms. Only the coefficients $e_{k,l}$ and $\la_{k,l}$ of the dominant monomials $\ul{z_l}$ in $E_q(\ul{z_k})$ and in $L_q(\ul{z_k})$ are used, and $e_{k,l}$ is given by the tuples $(\nu_1,\dots,\nu_r)$ with $\nu_1\cdots\nu_r=z_l$ in \eqref{eq:tuples}.
\end{rem}

For a dominant monomial $y$, the element $L_q(\ul{y})$ is called real if $L_q(\ul{y})^{k}\in q^{\Z}L_q(\ul{y^{k}})$ for all $k\in\Z_{\ge1}$, where the power is taken with respect to $*$.

\subsection{The heart subring and the dual canonical basis}\label{sec:heart}
We recall the heart subrings of $\Kq(\gfold)$ and the results which relate them to the unipotent quantum coordinate algebra from \cite{KO23,JLO1,JLO2}.

\subsubsection{}\label{ssec:heartdef}
Let $Q=(\triangle,\xi)$ be a Dynkin quiver of type $\gfold$, that is, $\xi\colon I\to\Z$ is a height function with $(i,\xi_i)\in\widetilde{\triangle}_0$ for all $i\in I$. We associate with $Q$ the oriented graph whose underlying graph is $\triangle$ and whose arrows are determined by $\xi$ as follows. For $i,j\in I$ with $d(i,j)=1$, we have $|\xi_i-\xi_j|=1$, and the arrow between $i$ and $j$ is $i\to j$ if $\xi_i=\xi_j+1$, and $j\to i$ if $\xi_j=\xi_i+1$. Let $\tau_Q=s_{i_1}\cdots s_{i_n}$ be the Coxeter element adapted to $Q$, where $I=\{i_1,\dots,i_n\}$ and $\xi_{i_1}\ge\dots\ge\xi_{i_n}$, and put $\ga^Q_i=(1-\tau_Q)\varpi_i$. There is a bijection $\phi_Q\colon\widetilde{\triangle}_0\to\Phi_+\times\Z$ such that $\phi_Q(i,\xi_i)=(\ga^Q_i,0)$ and, if $\phi_Q(i,p)=(\al,k)$, then $\phi_Q(i,p\pm2)=(\tau_Q^{\mp1}\al,k)$ if $\tau_Q^{\mp1}\al\in\Phi_+$ and $\phi_Q(i,p\pm2)=(-\tau_Q^{\mp1}\al,k\mp1)$ otherwise. Put $\Gamma^Q_0=\phi_Q^{-1}(\Phi_+\times\{0\})$. We denote by $\Gamma^Q$ the (combinatorial) Auslander--Reiten quiver of $Q$, whose set of vertices is $\Gamma^Q_0$ and which has $-\mathsf{c}_{i,j}$ arrows from $(i,p)$ to $(j,p+1)$ if $d(i,j)=1$. Then we have
\begin{equation}\label{eq:window}
 \Gamma^Q_0=\{(i,p)\in\widetilde{\triangle}_0\mid \xi_{i^*}-\mathsf{h}<p\le\xi_i\},
\end{equation}
where $i\mapsto i^*$ is the involution of $I$ given by $w_\circ(\al_i)=-\al_{i^*}$. In particular, $i^*=i$ if $\gfold$ is of non-simply-laced type. Let $\mc{M}^Q_+$ be the set of dominant monomials in the variables $X_{i,p}$ with $(i,p)\in\Gamma^Q_0$. The heart subring $\mf{K}_{q,Q}$ is the subring of $\Kq(\gfold)$ with the bases $\{F_q(\ul{m})\}$, $\{E_q(\ul{m})\}$ and $\{L_q(\ul{m})\}$, where $m$ runs over $\mc{M}^Q_+$. We say that dominant monomials lie in the heart subring $\mf{K}_{q,Q}$ if they belong to $\mc{M}^Q_+$. A subset $\mc{R}$ of $\widetilde{\triangle}_0$ is said to be convex if, for any oriented path $x_1\to x_2\to\cdots\to x_l$ consisting of arrows $(i,p)\to(j,p+1)$ with $d(i,j)=1$, we have $\{x_1,x_2,\dots,x_l\}\subset\mc{R}$ if and only if $\{x_1,x_l\}\subset\mc{R}$ \cite[Definition~2.7~(2)]{JLO1}. Since $\Gamma^Q_0$ is convex, the set $\mc{M}^Q_+$ is closed under taking smaller elements of $\mc{M}_+$ with respect to $\preccurlyeq_{\mathrm{N}}$ \cite[Lemma~6.1]{JLO1}.

\subsubsection{}\label{ssec:Aqn}
We briefly recall the unipotent quantum coordinate algebra of type $\gfold$ and its bases from \cite[Section 4]{JLO2}. Put $\mathbb{A}=\Z[q^{\pm1/2}]$. Let $U_q(\gfold)$ be the quantized enveloping algebra of $\gfold$ over $\Q(q^{1/2})$ with the Chevalley generators $e_i$ and $f_i$ $(i\in I)$, let $U_q^+(\gfold)$ be the subalgebra generated by $e_i$ for $i\in I$, and let $U_q^+(\gfold)_{\mathbb{A}}$ be the $\mathbb{A}$-subalgebra of $U_q^+(\gfold)$ generated by the divided powers $e_i^{(k)}$ for $i\in I$ and $k\in\Z_{\ge1}$. Let $\Delta_{\fn}\colon U_q^+(\gfold)\to U_q^+(\gfold)\otimes U_q^+(\gfold)$ be the algebra homomorphism given by $\Delta_{\fn}(e_i)=e_i\otimes1+1\otimes e_i$, where the multiplication on $U_q^+(\gfold)\otimes U_q^+(\gfold)$ is given by $(x_1\otimes x_2)(y_1\otimes y_2)=q^{-(\mathrm{wt}(x_2),\mathrm{wt}(y_1))}(x_1y_1\otimes x_2y_2)$ for homogeneous elements $x_2$ and $y_1$ of weight $\mathrm{wt}(x_2)$ and $\mathrm{wt}(y_1)$, respectively. The unipotent quantum coordinate algebra $\mc{A}_q(\fn)$ and its multiplication are defined by
\[
 \mc{A}_q(\fn)=\bigoplus_{\be}\Hom_{\Q(q^{1/2})}\big(U_q^+(\text{\normalfont\textsf{g}})_{\be},\Q(q^{1/2})\big),\qquad(\psi\cdot\theta)(x)=\theta(x_{(1)})\,\psi(x_{(2)}),
\]
where $\be$ runs over $\sum_{i\in I}\Z_{\ge0}\al_i$, $U_q^+(\gfold)_{\be}$ is the weight space of weight $\be$, and we write $\Delta_{\fn}(x)=x_{(1)}\otimes x_{(2)}$ in Sweedler's notation. Let $\mc{A}_{\mathbb{A}}(\fn)$ be the integral form of $\mc{A}_q(\fn)$, that is, the $\mathbb{A}$-subalgebra consisting of $\psi\in\mc{A}_q(\fn)$ such that $\psi(U_q^+(\gfold)_{\mathbb{A}})\subset\mathbb{A}$.

For a dominant integral weight $\la$, let $V(\la)$ be the irreducible highest weight $U_q(\gfold)$-module with highest weight vector $u_\la$ of weight $\la$, and let $(\,,\,)_\la$ be the non-degenerate symmetric bilinear form on $V(\la)$ such that $(u_\la,u_\la)_\la=1$ and $(e_iu,v)_\la=(u,f_iv)_\la$ for $i\in I$ and $u,v\in V(\la)$. For $\mu,\zeta\in W\la$, the unipotent quantum minor $D(\mu,\zeta)\in\mc{A}_{\mathbb{A}}(\fn)$ and its normalization $\wt{D}(\mu,\zeta)$ are given by
\[
 D(\mu,\zeta)(x)=(xu_\mu,u_\zeta)_\la\quad(x\in U_q^+(\gfold)),\qquad\wt{D}(\mu,\zeta)=q^{-(\mu-\zeta,\mu-\zeta)/4+(\mu-\zeta,\rho)/2}\,D(\mu,\zeta),
\]
where $u_\mu$ and $u_\zeta$ are the extremal weight vectors of $V(\la)$ of weight $\mu$ and $\zeta$, respectively, and $\rho=\sum_{i\in I}\varpi_i$.

We say that $i\in I$ is a source of $Q$ if $\xi_i>\xi_j$ for all $j\in I$ with $d(i,j)=1$. For a source $i$ of $Q$, let $s_iQ=(\triangle,s_i\xi)$ be the Dynkin quiver with $(s_i\xi)_j=\xi_j-2\delta_{i,j}$ for $j\in I$. A reduced expression $s_{j_1}\cdots s_{j_\ell}$ of $w_\circ$ is said to be adapted to $Q$ if $j_k$ is a source of $s_{j_{k-1}}\cdots s_{j_1}Q$ for $1\le k\le\ell$. The reduced expressions of $w_\circ$ adapted to $Q$ form a commutation class, which is denoted by $[Q]$ (see \cite[Section 3.1]{JLO2}). We fix a reduced expression $s_{j_1}\cdots s_{j_\ell}$ in $[Q]$, and put
\[
 \be_k=s_{j_1}\cdots s_{j_{k-1}}(\al_{j_k})\qquad(1\le k\le\ell).
\]
Then we have $\Phi_+=\{\be_1,\dots,\be_\ell\}$, and $\be_1<\be_2<\dots<\be_\ell$ is a convex order on $\Phi_+$. The normalized dual PBW vectors are defined by
\[
 \wt{F}^{\mathrm{up}}_{[Q]}(\be_k)=\wt{D}\big(s_{j_1}\cdots s_{j_k}\varpi_{j_k},\,s_{j_1}\cdots s_{j_{k-1}}\varpi_{j_k}\big)\qquad(1\le k\le\ell),
\]
and, for an exponent $\underline{\textbf{\textit{e}}}=(e_\be)_{\be\in\Phi_+}\in\Z_{\ge0}^{\Phi_+}$ of weight $\sum_{\be}e_\be\be$, the normalized dual PBW monomial is defined by
\[
 \wt{F}^{\mathrm{up}}_{[Q]}(\underline{\textbf{\textit{e}}})=q^{-\frac12\sum_{k<l}e_{\be_k}e_{\be_l}(\be_k,\be_l)}\,\wt{F}^{\mathrm{up}}_{[Q]}(\be_\ell)^{e_{\be_\ell}}\cdots\wt{F}^{\mathrm{up}}_{[Q]}(\be_2)^{e_{\be_2}}\,\wt{F}^{\mathrm{up}}_{[Q]}(\be_1)^{e_{\be_1}}.
\]
These monomials do not depend on the choice of the reduced expression in $[Q]$, and they form an $\mathbb{A}$-basis of $\mc{A}_{\mathbb{A}}(\fn)$ (see \cite[Proposition 4.7 and Remark 4.10]{JLO2}).

Let $x\mapsto\overline{x}$ be the anti-involution of the ring $\mc{A}_{\mathbb{A}}(\fn)$ which sends $q^{\pm1/2}$ to $q^{\mp1/2}$ and fixes $\wt{F}^{\mathrm{up}}_{[Q]}(\be)$ for all $\be\in\Phi_+$. Lusztig \cite{Lus90,Lus91,Lus93} and Kashiwara \cite{Kas91,Kas93} constructed the dual canonical basis of $\mc{A}_{\mathbb{A}}(\fn)$, which is also called the upper global basis. The normalized dual canonical basis consists of the elements $\wt{G}_{[Q]}(\underline{\textbf{\textit{e}}})$ for $\underline{\textbf{\textit{e}}}\in\Z_{\ge0}^{\Phi_+}$, which are equal to the elements of the dual canonical basis up to powers of $q^{1/2}$ and are characterized by
\[
 \overline{\wt{G}_{[Q]}(\underline{\textbf{\textit{e}}})}=\wt{G}_{[Q]}(\underline{\textbf{\textit{e}}})\qquad\text{and}\qquad\wt{G}_{[Q]}(\underline{\textbf{\textit{e}}})-\wt{F}^{\mathrm{up}}_{[Q]}(\underline{\textbf{\textit{e}}})\in\sum_{\underline{\textbf{\textit{e}}}'<\underline{\textbf{\textit{e}}}}q\Z[q]\,\wt{F}^{\mathrm{up}}_{[Q]}(\underline{\textbf{\textit{e}}}')
\]
(see \cite[Theorem 4.29]{Kim12}), where $<$ is the lexicographic order, that is, $\underline{\textbf{\textit{e}}}'<\underline{\textbf{\textit{e}}}$ if there is $1\le k\le\ell$ such that $e'_{\be_l}=e_{\be_l}$ for $l<k$ and $e'_{\be_k}<e_{\be_k}$. Let $m(\underline{\textbf{\textit{e}}})\in\mc{M}^Q_+$ be the monomial with $u_{i,p}(m(\underline{\textbf{\textit{e}}}))=e_\al$ when $\phi_Q(i,p)=(\al,0)$.

\begin{theorem}[\!\!\mbox{\cite[Theorem 5.2 and Corollary 5.3]{JLO2}}]\label{thm:JLO2}\tolerance=3000\emergencystretch=2em %
There is an algebra isomorphism $\Psi_Q\colon\mc{A}_{\mathbb{A}}(\fn)\to\mf{K}_{q,Q}$ such that
\[
 \Psi_Q\big(\wt{G}_{[Q]}(\underline{\textbf{\textit{e}}})\big)=L_q(\ul{m(\underline{\textbf{\textit{e}}})})\qquad\text{and}\qquad \Psi_Q\big(\wt{F}^{\mathrm{up}}_{[Q]}(\underline{\textbf{\textit{e}}})\big)=E_q(\ul{m(\underline{\textbf{\textit{e}}})})
\]
for every exponent $\underline{\textbf{\textit{e}}}$.
\end{theorem}

In \cite[Theorem 5.2]{JLO2}, the first equality is stated, and the second one is shown in its proof, for the composition of $\Psi_Q$ with the truncation (see Section~\ref{sec:trunc} below), which is injective on $\mf{K}_{q,Q}$. Comparing Theorem~\ref{thm:JLO2} with \eqref{eq:KL}, we obtain
\begin{equation}\label{eq:dualKL}
 \wt{F}^{\mathrm{up}}_{[Q]}(\underline{\textbf{\textit{e}}})=\wt{G}_{[Q]}(\underline{\textbf{\textit{e}}})+\sum_{\underline{\textbf{\textit{e}}}'}P_{m(\underline{\textbf{\textit{e}}}),m(\underline{\textbf{\textit{e}}}')}(q)\,\wt{G}_{[Q]}(\underline{\textbf{\textit{e}}}')
\end{equation}
for every exponent $\underline{\textbf{\textit{e}}}$, where $\underline{\textbf{\textit{e}}}'$ runs over the exponents with $m(\underline{\textbf{\textit{e}}}')\prec_{\mathrm{N}}m(\underline{\textbf{\textit{e}}})$.

Let $R$ be the quiver Hecke algebra of type $\gfold$, let $R$-gmod be the category of finite-dimensional graded $R$-modules with its Grothendieck ring $K(R\text{-gmod})$, and put $\mc{K}_{\mathbb{A}}(R\text{-gmod})=\mathbb{A}\otimes_{\Z[q^{\pm1}]}K(R\text{-gmod})$, where $q$ acts on $K(R\text{-gmod})$ by the grading shift, that is, $q[M]=[qM]$ with $(qM)_k=M_{k-1}$ for a graded $R$-module $M=\bigoplus_{k\in\Z}M_k$ (see \cite[Section 2.5]{KL09} and \cite[Section 6.1]{JLO2}). There is an $\mathbb{A}$-algebra isomorphism $\Omega\colon\mc{K}_{\mathbb{A}}(R\text{-gmod})\to\mc{A}_{\mathbb{A}}(\fn)$ \cite{KL09,KL11,Rou08}, and, by Theorem~\ref{thm:JLO2}, we have the following picture \cite[Theorem 6.3]{JLO2}
\begin{equation}\label{eq:picture}
\begin{gathered}
\xymatrix@C=4em@R=2.5em{
 & \mc{A}_{\mathbb{A}}(\fn) \ar[dl]_{\Psi_Q} \ar[dr]^{\Omega^{-1}} & \\
 \mf{K}_{q,Q} \ar[rr]_{\Xi_Q:=\Omega^{-1}\circ\Psi_Q^{-1}} & & \mc{K}_{\mathbb{A}}(R\text{-gmod})
}\\[1ex]
L_q(\ul{X_{i,p}}) \longmapsto q^{-(\be,\be)/4-(\be,\rho)/2}\,[S_Q(i;p)],
\end{gathered}
\end{equation}
where $(i,p)\in\Gamma^Q_0$ with $\phi_Q(i,p)=(\be,0)$, and $S_Q(i;p)$ is the cuspidal module associated with $[Q]$ and $\be$. Under $\Xi_Q$, the element $E_q(\ul{m})$ corresponds to a power of $q^{1/2}$ times the class of a convolution product of cuspidal modules, and its expansion in the images of the canonical basis is given by \eqref{eq:dualKL}.

\subsection{Truncation}\label{sec:trunc}
We recall the truncation on $\Kq(\gfold)$ (see~\cite[Section 6.2]{JLO1} and \cite[Section 3.6]{JLO2} for more details), which simplifies the computations in $\Kq(\gfold)$.

Let $\xi$ be a height function with $(i,\xi_i)\in\widetilde{\triangle}_0$ for all $i\in I$. We denote by $\mf{K}_{q,\xi}(\gfold)$ the subring of $\Kq(\gfold)$ with the bases $\{F_q(\ul{m})\}$, $\{E_q(\ul{m})\}$ and $\{L_q(\ul{m})\}$, where $m$ runs over the dominant monomials in the variables $X_{i,p}$ with $p\le\xi_i$ \cite[Proposition 6.2]{JLO1}. For a Dynkin quiver $Q=(\triangle,\xi)$, we have $\mf{K}_{q,Q}\subset\mf{K}_{q,\xi}(\gfold)$ by \eqref{eq:window}.

For $x\in\mc{X}_q$, let $x_{\le\xi}$ be the element obtained from $x$ by discarding every monomial containing $\ul{X_{i,p}^{\pm1}}$ with $p>\xi_i$. The $\Z[q^{\pm1/2}]$-linear map $(\cdot)_{\le\xi}$ is called the truncation. Note that it commutes with the bar involution, but it is not an algebra homomorphism on $\mc{X}_q$.

\begin{prop}[\!\!{\cite[Proposition 6.3]{JLO1}}]\label{prop:trunc}
The truncation $(\cdot)_{\le\xi}$ induces an injective algebra homomorphism on $\mf{K}_{q,\xi}(\gfold)$. In particular, it is an injective algebra homomorphism on $\mf{K}_{q,Q}$ for a Dynkin quiver $Q=(\triangle,\xi)$.
\end{prop}

Let $m$ be a dominant monomial in the variables $X_{i,p}$ with $p\le\xi_i$. By Proposition~\ref{prop:trunc} and \eqref{eq:E}, we have
\begin{equation}\label{eq:Etrunc}
 E_q(\ul{m})_{\le\xi}=q^{\,b}\,F_q(\ul{X_{i_1,k_1}})_{\le\xi}*\cdots*F_q(\ul{X_{i_r,k_r}})_{\le\xi},
\end{equation}
where $X_{i_1,k_1},\dots,X_{i_r,k_r}$ and $b$ are as in \eqref{eq:E}. Moreover, $L_q(\ul{m})_{\le\xi}$ is characterized as in Theorem~\ref{thm:canonical} with $L_q(\ul{m})_{\le\xi}$ and $E_q(\ul{m'})_{\le\xi}$ in place of $L_q(\ul{m})$ and $E_q(\ul{m'})$ (cf.~\cite[Remark 3.23]{JLO2}).

Let $x\in\mf{K}_{q,\xi}(\gfold)$. Then $x$ is a linear combination of the elements $F_q(\ul{m})$, where $m$ runs over the dominant monomials in the variables $X_{i,p}$ with $p\le\xi_i$. Since $\ul{m}$ is the unique dominant monomial of $F_q(\ul{m})$, every dominant monomial of $x$ is one of these monomials $\ul{m}$, so that it is also a monomial of $x_{\le\xi}$. Hence, for every dominant monomial $y$, the coefficients of $\ul{y}$ in $x$ and in $x_{\le\xi}$ are the same, that is,
\begin{equation}\label{eq:xtrunc}
 [x]_y=[x_{\le\xi}]_y.
\end{equation}

\begin{rem}\label{rem:trunc}
By Proposition~\ref{prop:trunc} and \eqref{eq:xtrunc}, the products of elements of $\mf{K}_{q,\xi}(\gfold)$ and the coefficients of their dominant monomials can be computed after applying the truncation. This reduces the computation, since $x_{\le\xi}$ has fewer monomials than $x$ in general. For instance, we have $F_q(\ul{X_{i,\xi_i}})_{\le\xi}=\ul{X_{i,\xi_i}}$ for $i\in I$ \cite[Proposition 5.29]{JLO1}.
\end{rem}

\section{Freezing operators}\label{sec:freezing}

\subsection{Review on freezing operators}\label{ssec:FQ}
We review the freezing operators of Fujita and Qin \cite[Section 3]{FQ}. We keep the notations in Section~\ref{ssec:qla}. Let $\tilde{\gfold}$ be another complex finite-dimensional simple Lie algebra with index set $\tilde{I}$, Cartan matrix $(\tilde{\mathsf{c}}_{i,j})_{i,j\in\tilde{I}}$ and $\mathrm{diag}(\tilde{d}_i\mid i\in\tilde{I})$ as in Section~\ref{ssec:cartan}. We assume that $I\subset\tilde{I}$ and
\begin{equation}\label{eq:incl}
 \tilde{\mathsf{c}}_{i,j}=\mathsf{c}_{i,j}\quad\text{and}\quad\tilde{d}_i=d_i\qquad\text{for all $i,j\in I$}.
\end{equation}
In this case, we say that the Dynkin diagram of $\gfold$ is contained in that of $\tilde{\gfold}$ with the same symmetrizers. The objects of Section~\ref{ssec:qla} for $\tilde{\gfold}$ are denoted with a tilde, for instance, $\tilde{A}_{i,p}$, $\tilde{\mc{Y}}$, $\tilde{\mc{Y}}_t$, $\tilde{L}(m)$, $\tilde{F}_t(m)$, $\tilde{E}_t(m)$ and $\tilde{L}_t(m)$, while the variables and the Nakajima order of $\tilde{\gfold}$ are also denoted by $Y_{i,p}$ and $\le$. For monomials $m$ and $m'$ in $\tilde{\mc{Y}}$, we write $m'\le_I m$ if $m'^{-1}m$ is a product of monomials $\tilde{A}_{i,p}$ for $(i,p)\in I\times\Z$, and $m'<_I m$ if moreover $m'\neq m$. Let $\mathrm{res}_I\colon\tilde{\mc{Y}}\to\mc{Y}$ be the ring homomorphism sending $Y_{i,p}$ to $Y_{i,p}$ for $i\in I$ and to $1$ for $i\in\tilde{I}\setminus I$, and let $\mathrm{res}_I\colon\tilde{\mc{Y}}_t\to\mc{Y}_t$ also denote the $\Z[t^{\pm1/2}]$-linear map sending $\ul{m}$ to $\ul{\mathrm{res}_I(m)}$ for monomials $m$ in $\tilde{\mc{Y}}$. An element $y$ of $\tilde{\mc{Y}}_t$ is called $m$-pointed if $y=\ul{m}+\sum_{m'<m}c_{m'}\ul{m'}$ with $c_{m'}\in\Z[t^{\pm1/2}]$. For instance, $\tilde{F}_t(m)$, $\tilde{E}_t(m)$ and $\tilde{L}_t(m)$ are $m$-pointed for every dominant monomial $m$ in $\tilde{\mc{Y}}$ (see \cite[Section 3.1]{FQ} and references therein). For an $m$-pointed element $y$, put
\[
 \mf{f}^{\tilde{\gfold}}_{\gfold}(y)=\mathrm{res}_I\Big(\ul{m}+\sum_{m'<_I m}c_{m'}\ul{m'}\Big),
\]
which is $\mathrm{res}_I(m)$-pointed. The map $\mf{f}^{\tilde{\gfold}}_{\gfold}$ is called the freezing operator, and it is defined in the same way on the pointed elements of $\tilde{\mc{Y}}$, for instance, on $\chi_q(\tilde{L}(m))$. It is an interpretation of the freezing operator introduced in \cite[Definition 3.5]{Qin24a} for cluster algebras (see \cite[Section 3.2 and Remark 3.7]{FQ}).

\begin{theorem}[\!\!{\cite[Propositions 3.8, 3.9, 3.12 and Theorem 3.13]{FQ}}]\label{thm:FQ}
For every dominant monomial $m$ in $\tilde{\mc{Y}}$, we have
\begin{gather*}
 \mf{f}^{\tilde{\gfold}}_{\gfold}\big(\chi_q(\tilde{L}(m))\big)=\chi_q\big(L(\mathrm{res}_I(m))\big),\qquad
 \mf{f}^{\tilde{\gfold}}_{\gfold}\big(\tilde{F}_t(m)\big)=F_t(\mathrm{res}_I(m)),\\
 \mf{f}^{\tilde{\gfold}}_{\gfold}\big(\tilde{E}_t(m)\big)=E_t(\mathrm{res}_I(m)),\qquad
 \mf{f}^{\tilde{\gfold}}_{\gfold}\big(\tilde{L}_t(m)\big)=L_t(\mathrm{res}_I(m)).
\end{gather*}
\end{theorem}

The first equality is a reformulation of \cite[Lemma 5.9]{Her08}, the second one is proved by the algorithm for $F_t(m)$ in \cite{H04}, the third one follows from the second one and \cite[Lemma 3.5]{FQ}, and the last one follows from the third one and the characterization of $\tilde{L}_t(m)$. In \cite{FQ}, the elements $F_t(Y_{i_a,p_a})$ are multiplied in decreasing order of $p_a$, and the resulting element is $\overline{E_t(m)}$, since the bar involution is an anti-involution fixing $F_t(Y_{i,p})$. Accordingly, the $(q,t)$-character of $L(m)$ is characterized there with $t^{-1}\Z[t^{-1}]$ in place of $t\Z[t]$, and it is equal to $L_t(m)$. Since $\mf{f}^{\tilde{\gfold}}_{\gfold}$ commutes with the bar involutions, the third equality also holds for $E_t(m)$ in our convention. Note that, as an application of Theorem~\ref{thm:FQ}, it is proved in \cite[Theorem 2.13]{FQ} that \eqref{eq:evt} holds for every $\gfold$ of classical type, where $\tilde{\gfold}$ is taken to be of the same type as $\gfold$ and of sufficiently large rank.

\subsection{Freezing operators on $\Kq(\gfold)$}\label{ssec:frzK}
In this subsection, $q$ is again an indeterminate, and we prove the analogue of Theorem~\ref{thm:FQ} for the quantum virtual Grothendieck rings by following the arguments of \cite[Section 3]{FQ}. Let $\gfold$ and $\tilde{\gfold}$ be as in Section~\ref{ssec:FQ} with \eqref{eq:incl}.

\subsubsection{}\label{ssec:frzdef}
Let $\tilde{\xi}$ be a height function of the Dynkin diagram of $\tilde{\gfold}$, by which the objects of Section~\ref{ssec:qvgr} for $\tilde{\gfold}$ are defined, and let $\xi$ be the restriction of $\tilde{\xi}$ to $I$, which is a height function of $\triangle$. In this subsection, we take $\widetilde{\triangle}_0=\{(i,p)\in I\times\Z\mid p-\xi_i\in2\Z\}$ for $\gfold$. Since $\underline{\mathcal{N}}(i,p;j,s)$ depends only on $i$, $j$ and $s-p$, the objects of Section~\ref{ssec:qvgr} for this $\widetilde{\triangle}_0$ are identified with those for a height function with $\xi_1\equiv0\pmod2$ by the shift $X_{i,p}\mapsto X_{i,p+1}$ if necessary.

The objects of Section~\ref{ssec:qvgr} for $\tilde{\gfold}$ are denoted with a tilde, for instance, $\tilde{\mc{M}}$, $\tilde{\mc{M}}_+$, $\tilde{\mc{X}}_q$, $\tilde{B}_{i,p}$, $\tilde{\underline{\mathcal{N}}}$, $\tilde{F}_q$, $\tilde{E}_q$ and $\tilde{L}_q$, while the variables and the Nakajima order of $\tilde{\gfold}$ are also denoted by $X_{i,p}$ and $\preccurlyeq_{\mathrm{N}}$. For $m,m'\in\tilde{\mc{M}}$, we write $m'\preccurlyeq_I m$ if $m'^{-1}m$ is a product of monomials $\tilde{B}_{i,p}$ with $i\in I$, and $m'\prec_I m$ if moreover $m'\neq m$. Let $\mathrm{res}_I\colon\tilde{\mc{M}}\to\mc{M}$ be the map sending $m$ to the monomial obtained from $m$ by replacing $X_{i,p}$ with $1$ for $i\in\tilde{I}\setminus I$, and let $\mathrm{res}_I\colon\tilde{\mc{X}}_q\to\mc{X}_q$ also denote the $\Z[q^{\pm1/2}]$-linear map sending $\ul{m}$ to $\ul{\mathrm{res}_I(m)}$ for $m\in\tilde{\mc{M}}$. By \eqref{eq:incl}, we have $\mathrm{res}_I(\tilde{B}_{i,p})=B_{i,p}$ for $i\in I$, and hence
\begin{equation}\label{eq:imply}
 m'\preccurlyeq_I m\quad\Longrightarrow\quad\mathrm{res}_I(m')\preccurlyeq_{\mathrm{N}}\mathrm{res}_I(m)
\end{equation}
for $m,m'\in\tilde{\mc{M}}$. By Proposition~\ref{prop:resinj} below, \eqref{eq:imply} also holds for $\prec_I$ and $\prec_{\mathrm{N}}$.

\begin{prop}\label{prop:resinj}
For each $m\in\tilde{\mc{M}}$, the map $\mathrm{res}_I$ is injective on $\{y\in\tilde{\mc{M}}\mid y\preccurlyeq_I m\}$.
\end{prop}
\begin{proof}
Let $y=m\prod_{i\in I}\tilde{B}_{i,p}^{-a_{i,p}}$ and $y'=m\prod_{i\in I}\tilde{B}_{i,p}^{-a_{i,p}'}$ with $a_{i,p},a_{i,p}'\in\Z_{\ge0}$, and suppose that $\mathrm{res}_I(y)=\mathrm{res}_I(y')$. Since $\mathrm{res}_I(\tilde{B}_{i,p})=B_{i,p}$ for $i\in I$, we have $\prod B_{i,p}^{-a_{i,p}}=\prod B_{i,p}^{-a_{i,p}'}$. By Proposition~\ref{prop:indep}, we have $a_{i,p}=a_{i,p}'$ for all $i$ and $p$, and hence $y=y'$.
\end{proof}

\begin{prop}\label{prop:heartlift}
Suppose that $\gfold$ and $\tilde{\gfold}$ are of non-simply-laced type. Let $\tilde{Q}$ be a Dynkin quiver of $\tilde{\gfold}$, and let $Q$ be the Dynkin quiver of $\gfold$ whose height function is the restriction of that of $\tilde{Q}$ to $I$. Then $\Gamma^{Q}_0\subset\Gamma^{\tilde{Q}}_0$. In particular, if $m\in\tilde{\mc{M}}_+$ is a monomial in the variables $X_{i,p}$ with $(i,p)\in\Gamma^{Q}_0$, then every $m'\in\tilde{\mc{M}}_+$ with $m'\preccurlyeq_{\mathrm{N}}m$ belongs to $\mc{M}^{\tilde{Q}}_+$.
\end{prop}
\begin{proof}
Let $\tilde{\mathsf{h}}$ be the Coxeter number of $\tilde{\gfold}$. We have $\mathsf{h}\le\tilde{\mathsf{h}}$, since $\mathsf{h}-1$ is the height of the highest root of $\gfold$, which is a positive root of $\tilde{\gfold}$ of the same height. Hence the first assertion follows from \eqref{eq:window} for $Q$ and $\tilde{Q}$, and the second one from the fact that $\mc{M}^{\tilde{Q}}_+$ is closed under taking smaller elements of $\tilde{\mc{M}}_+$ \cite[Lemma~6.1]{JLO1}.
\end{proof}

An element $x$ of $\mc{X}_q$ is called $m$-pointed for $m\in\mc{M}$ if $x=\ul{m}+\sum_{m'\prec_{\mathrm{N}}m}c_{m'}\ul{m'}$ with ${c_{m'}\in\Z[q^{\pm1/2}]}$.

\begin{prop}\label{prop:pointed}
For $m\in\mc{M}_+$, the elements $F_q(\ul{m})$, $E_q(\ul{m})$ and $L_q(\ul{m})$ of $\Kq(\gfold)$ are $m$-pointed.
\end{prop}
\begin{proof}
By \eqref{eq:Fq}, $F_q(\ul{m})$ is $m$-pointed, since $m_0=m$ and $s(m_0)(q)=1$. In particular, the elements $F_q(\ul{X_{i_s,k_s}})$ in the definition \eqref{eq:E} of $E_q(\ul{m})$ are $X_{i_s,k_s}$-pointed. Since $m=X_{i_1,k_1}\cdots X_{i_r,k_r}$, we have $q^{\,b}\,\ul{X_{i_1,k_1}}*\cdots*\ul{X_{i_r,k_r}}=\ul{m}$ by \eqref{eq:mult} and the definition of $b$, and the other terms in the expansion of the product \eqref{eq:E} are multiples of $\ul{m'}$ with $m'\prec_{\mathrm{N}}m$. Hence $E_q(\ul{m})$ is $m$-pointed. By Theorem~\ref{thm:canonical}, $L_q(\ul{m})-E_q(\ul{m})$ is a linear combination of the elements $E_q(\ul{m'})$ with $m'\prec_{\mathrm{N}}m$, which are $m'$-pointed. Hence $L_q(\ul{m})$ is $m$-pointed.
\end{proof}

Following \cite[Section 3.2]{FQ} and \cite[Definition 3.5]{Qin24a}, for $m\in\tilde{\mc{M}}$, let $\mf{f}_m\colon\tilde{\mc{X}}_q\to\mc{X}_q$ be the $\Z[q^{\pm1/2}]$-linear map given by
\[
 \mf{f}_m(\ul{y})=\begin{cases} \ul{\mathrm{res}_I(y)} & \text{if $y\preccurlyeq_I m$},\\ 0 & \text{otherwise}\end{cases}
\]
for $y\in\tilde{\mc{M}}$, which commutes with the bar involutions. We also call $\mf{f}_m$ the freezing operator on $\Kq(\gfold)$. If $x\in\tilde{\mc{X}}_q$ is $m$-pointed, then $\mf{f}_m(x)$ is $\mathrm{res}_I(m)$-pointed by \eqref{eq:imply}.

\subsubsection{}\label{ssec:frzlem}
Following \cite{FQ}, we first prove the following four lemmas.

\begin{lem}\label{lem:order}
Let $m_1,m_2,m_3,m_4\in\tilde{\mc{M}}$.
\begin{enumerate}[label=\textup{(\arabic*)}]
\item If $m_1\preccurlyeq_{\mathrm{N}}m_2\preccurlyeq_{\mathrm{N}}m_3$, then $m_1\preccurlyeq_I m_3$ if and only if $m_1\preccurlyeq_I m_2$ and $m_2\preccurlyeq_I m_3$.
\item If $m_1\preccurlyeq_{\mathrm{N}}m_2$ and $m_3\preccurlyeq_{\mathrm{N}}m_4$, then $m_1m_3\preccurlyeq_I m_2m_4$ if and only if $m_1\preccurlyeq_I m_2$ and $m_3\preccurlyeq_I m_4$.
\item Let $x\in\tilde{\mc{X}}_q$ be an $m_1$-pointed element with $m_1\preccurlyeq_{\mathrm{N}}m_2$. Then $\mf{f}_{m_2}(x)=\mf{f}_{m_1}(x)$ if $m_1\preccurlyeq_I m_2$, and $\mf{f}_{m_2}(x)=0$ otherwise.
\end{enumerate}
\end{lem}
\begin{proof}
By Proposition~\ref{prop:indep} for $\tilde{\gfold}$, a monomial $m'\preccurlyeq_{\mathrm{N}}m$ is written uniquely as $m'=m\prod\tilde{B}_{i,p}^{-a_{i,p}}$ with $a_{i,p}\in\Z_{\ge0}$, and we have $m'\preccurlyeq_I m$ if and only if $a_{i,p}=0$ for all $i\in\tilde{I}\setminus I$. This implies (1) and (2). Since every monomial $\ul{y}$ of $x$ satisfies $y\preccurlyeq_{\mathrm{N}}m_1\preccurlyeq_{\mathrm{N}}m_2$, (3) follows from (1).
\end{proof}

\begin{lem}\label{lem:Nres}
For $k=1,2$, let $m_k,m_k'\in\tilde{\mc{M}}$ with $m_k'\preccurlyeq_I m_k$. Then we have
\[
 \tilde{\underline{\mathcal{N}}}(m_1',m_2')-\tilde{\underline{\mathcal{N}}}(m_1,m_2)=\underline{\mathcal{N}}\big(\mathrm{res}_I(m_1'),\mathrm{res}_I(m_2')\big)-\underline{\mathcal{N}}\big(\mathrm{res}_I(m_1),\mathrm{res}_I(m_2)\big).
\]
\end{lem}
\begin{proof}
Write $m_k'=m_kb_k^{-1}$, where $b_k$ is a product of monomials $\tilde{B}_{i,p}$ with $i\in I$. Since $\tilde{\underline{\mathcal{N}}}$ is $\Z$-bilinear by Proposition~\ref{prop:Nbil}~(1), the left-hand side is equal to
\[
 -\tilde{\underline{\mathcal{N}}}(m_1,b_2)-\tilde{\underline{\mathcal{N}}}(b_1,m_2)+\tilde{\underline{\mathcal{N}}}(b_1,b_2),
\]
and the right-hand side is given by the same formula with $\underline{\mathcal{N}}$, $\mathrm{res}_I(m_k)$ and $\mathrm{res}_I(b_k)$. By \eqref{eq:NXB} for $\tilde{\gfold}$, we have $\tilde{\underline{\mathcal{N}}}(X_{i,p},\tilde{B}_{j,s})=0$ for $i\in\tilde{I}$ with $i\neq j$, and, for $i,j\in I$, the integers $\tilde{\underline{\mathcal{N}}}(X_{j,p},\tilde{B}_{j,s})$ and $\tilde{\underline{\mathcal{N}}}(\tilde{B}_{i,t},\tilde{B}_{j,u})$ are determined by $(\al_i,\al_i)=2d_i$, $(\al_i,\al_j)=d_i\mathsf{c}_{i,j}$ and the condition $d(i,j)=1$, which are the same for $\gfold$ and $\tilde{\gfold}$ by \eqref{eq:incl}. Hence
\[
 \tilde{\underline{\mathcal{N}}}(y,\tilde{B}_{j,s})=\underline{\mathcal{N}}(\mathrm{res}_I(y),B_{j,s})\qquad\text{and}\qquad\tilde{\underline{\mathcal{N}}}(\tilde{B}_{i,t},\tilde{B}_{j,u})=\underline{\mathcal{N}}(B_{i,t},B_{j,u})
\]
for $y\in\tilde{\mc{M}}$ and $i,j\in I$, which implies the assertion.
\end{proof}

\begin{lem}\label{lem:prod}
For $1\le k\le r$, let $x_k\in\tilde{\mc{X}}_q$ be an $m_k$-pointed element with $m_k\in\tilde{\mc{M}}$. Then the element
\[
 x=q^{-\frac12\sum_{k<k'}\tilde{\underline{\mathcal{N}}}(m_k,m_{k'})}\,x_1*\cdots*x_r
\]
is $m_1\cdots m_r$-pointed, and we have
\[
 \mf{f}_{m_1\cdots m_r}(x)=q^{-\frac12\sum_{k<k'}\underline{\mathcal{N}}(\mathrm{res}_I(m_k),\mathrm{res}_I(m_{k'}))}\,\mf{f}_{m_1}(x_1)*\cdots*\mf{f}_{m_r}(x_r).
\]
\end{lem}
\begin{proof}
By induction on $r$, it is enough to consider the case $r=2$. Since $x_k$ is $m_k$-pointed, we have
\[
 x_1=\ul{m_1}+\sum_{y_1\prec_{\mathrm{N}}m_1}[x_1]_{y_1}\,\ul{y_1}\qquad\text{and}\qquad x_2=\ul{m_2}+\sum_{y_2\prec_{\mathrm{N}}m_2}[x_2]_{y_2}\,\ul{y_2}.
\]
By multiplying them and applying \eqref{eq:mult} to the products $\ul{y_1}*\ul{y_2}$, we obtain
\[
 x=q^{-\frac12\tilde{\underline{\mathcal{N}}}(m_1,m_2)}\,x_1*x_2=\sum_{y_1,y_2}[x_1]_{y_1}[x_2]_{y_2}\,q^{\frac12(\tilde{\underline{\mathcal{N}}}(y_1,y_2)-\tilde{\underline{\mathcal{N}}}(m_1,m_2))}\,\ul{y_1y_2},
\]
where $y_k$ runs over the monomials with $y_k\preccurlyeq_{\mathrm{N}}m_k$. Since $[x_1]_{m_1}=[x_2]_{m_2}=1$, the term for $(y_1,y_2)=(m_1,m_2)$ is $\ul{m_1m_2}$, and $y_1y_2\prec_{\mathrm{N}}m_1m_2$ for the other pairs, so that $x$ is $m_1m_2$-pointed. By Lemma~\ref{lem:order}~(2), we have $y_1y_2\preccurlyeq_I m_1m_2$ if and only if $y_1\preccurlyeq_I m_1$ and $y_2\preccurlyeq_I m_2$. Hence the assertion follows from Lemma~\ref{lem:Nres} and \eqref{eq:mult} for $\gfold$.
\end{proof}

\begin{lem}\label{lem:Fj}
Let $j\in I$, and let $M\in\tilde{\mc{M}}$ be a $j$-dominant monomial. Then every monomial of $\tilde{F}_{j,q}(\ul{M})$ is of the form $\ul{y}$ with $y=M\prod_{l}\tilde{B}_{j,l}^{-a_l}$ $(a_l\in\Z_{\ge0})$, and we have
\[
 \mathrm{res}_I\big(\tilde{F}_{j,q}(\ul{M})\big)=F_{j,q}\big(\ul{\mathrm{res}_I(M)}\big).
\]
\end{lem}
\begin{proof}
Let $M'$ be the monomial obtained from $M$ by removing the factors $X_{j,l}$. The element $\ul{X_{j,l}}+\ul{X_{j,l}\tilde{B}_{j,l+1}^{-1}}$ is $q^{d_j/2}$ times the generator $\wt{X}_{j,l}*(1+q_j^{-1}\ul{\tilde{B}_{j,l+1}^{-1}})$ of $\mf{K}_{j,q}(\tilde{\gfold})$. Let
\[
 \tilde{T}(M)=q^{-c}\,\ul{M'}*\mathop{\overrightarrow{\ast}}_{l}\big(\ul{X_{j,l}}+\ul{X_{j,l}\tilde{B}_{j,l+1}^{-1}}\big)^{*u_{j,l}(M)},
\]
where the product is taken in increasing order of $l$, and $c\in\frac12\Z$ is such that $\ul{M}$ has the coefficient~$1$. Then $\tilde{T}(M)$ is an $M$-pointed element of $\mf{K}_{j,q}(\tilde{\gfold})$ \cite[Proposition 4.8 and (4.16)]{JLO1}, and its monomials are of the form $\ul{y}$ with $y=M\prod_{l}\tilde{B}_{j,l+1}^{-a_l}$ $(0\le a_l\le u_{j,l}(M))$, so that $y\preccurlyeq_I M$. Let $T(\mathrm{res}_I(M))$ be the element of $\mf{K}_{j,q}(\gfold)$ defined in the same way for the $j$-dominant monomial $\mathrm{res}_I(M)$, where $u_{j,l}(\mathrm{res}_I(M))=u_{j,l}(M)$. Then we have
\begin{equation}\label{eq:Tres}
 \mathrm{res}_I\big(\tilde{T}(M)\big)\overset{(\ast)}{=}\mf{f}_M\big(\tilde{T}(M)\big)\overset{(\dagger)}{=}T(\mathrm{res}_I(M)),
\end{equation}
where $(\ast)$ follows from the definition of $\mf{f}_M$, since $y\preccurlyeq_I M$ for every monomial $\ul{y}$ of $\tilde{T}(M)$, and $(\dagger)$ follows from Lemma~\ref{lem:prod}, since $\mf{f}_{M'}(\ul{M'})=\ul{\mathrm{res}_I(M')}$ and $\mf{f}_{X_{j,l}}\big(\ul{X_{j,l}}+\ul{X_{j,l}\tilde{B}_{j,l+1}^{-1}}\big)=\ul{X_{j,l}}+\ul{X_{j,l}B_{j,l+1}^{-1}}$. Let $M_1,\dots,M_r$ be the $j$-dominant monomials $y\neq M$ such that $\ul{y}$ is a monomial of $\tilde{T}(M)$. Then
\[
 \tilde{F}_{j,q}(\ul{M})=\tilde{T}(M)-\sum_{k=1}^{r}[\tilde{T}(M)]_{M_k}\,\tilde{F}_{j,q}(\ul{M_k}),
\]
since the right-hand side belongs to $\mf{K}_{j,q}(\tilde{\gfold})$ and $\ul{M}$ is its only monomial $\ul{y}$ such that $y$ is $j$-dominant. By \eqref{eq:Tres} and Proposition~\ref{prop:resinj}, the same formula holds for $F_{j,q}(\ul{\mathrm{res}_I(M)})$ with $T(\mathrm{res}_I(M))$, $\mathrm{res}_I(M_k)$ and the same coefficients, since a monomial $y\preccurlyeq_I M$ is $j$-dominant if and only if $\mathrm{res}_I(y)$ is $j$-dominant. Since $M_k\neq M$ is of the form $M\prod_{l}\tilde{B}_{j,l+1}^{-a_l}$ and the variables $X_{j,s}$ in $\tilde{B}_{j,l+1}$ are $X_{j,l}$ and $X_{j,l+2}$, we have $\sum_{l}u_{j,l}(M_k)=\sum_{l}u_{j,l}(M)-2\sum_{l}a_l<\sum_{l}u_{j,l}(M)$. Hence the assertions follow by induction on $\sum_{l}u_{j,l}(M)$.
\end{proof}

\subsubsection{}\label{ssec:frzthm}
The following is the analogue of Theorem~\ref{thm:FQ} for the quantum virtual Grothendieck rings.

\begin{theorem}\label{thm:freezing}
For every $m\in\tilde{\mc{M}}_+$, we have
\begin{enumerate}[label=\textup{(\arabic*)}]
\item $\mf{f}_m\big(\tilde{F}_q(\ul{m})\big)=F_q\big(\ul{\mathrm{res}_I(m)}\big)$,
\item $\mf{f}_m\big(\tilde{E}_q(\ul{m})\big)=E_q\big(\ul{\mathrm{res}_I(m)}\big)$,
\item $\mf{f}_m\big(\tilde{L}_q(\ul{m})\big)=L_q\big(\ul{\mathrm{res}_I(m)}\big)$.
\end{enumerate}
In particular, $\mf{f}_{X_{i,p}}\big(\tilde{F}_q(\ul{X_{i,p}})\big)$ is equal to $F_q(\ul{X_{i,p}})$ if $i\in I$, and to $1$ if $i\in\tilde{I}\setminus I$.
\end{theorem}
\begin{proof}
(1) We use the $q$-algorithm. Let $\tilde{m}_0=m,\tilde{m}_1,\tilde{m}_2,\dots$ be the monomials generated from $m$ for $\tilde{\gfold}$, enumerated in an order compatible with $\preccurlyeq_{\mathrm{N}}$, and let $\tilde{s}(\tilde{m}_v)(q)$ and $\tilde{s}_j(\tilde{m}_v)(q)$ $(j\in\tilde{I})$ be the coefficients defined by \eqref{eq:sj and s}, so that $\tilde{F}_q(\ul{m})=\sum_{v}\tilde{s}(\tilde{m}_v)(q)\,\ul{\tilde{m}_v}$ by \eqref{eq:Fq}. Let $\nu(0)=0<\nu(1)<\nu(2)<\cdots$ be the indices $v$ with $\tilde{m}_v\preccurlyeq_I m$, and put $m_k=\mathrm{res}_I(\tilde{m}_{\nu(k)})$. By the definition of $\mf{f}_m$, we have
\[
 \mf{f}_m\big(\tilde{F}_q(\ul{m})\big)=\sum_{k\ge0}\tilde{s}(\tilde{m}_{\nu(k)})(q)\,\ul{m_k}.
\]
We claim that $m_0,m_1,m_2,\dots$ are the monomials generated from $\mathrm{res}_I(m)$ for $\gfold$, without repetition, and that this enumeration is compatible with $\preccurlyeq_{\mathrm{N}}$. Let $m=m^{(0)},m^{(1)},\dots,m^{(r)}=\tilde{m}_{\nu(k)}$ be a sequence by which $\tilde{m}_{\nu(k)}$ is generated from $m$, where we may assume that $m^{(a)}\neq m^{(a-1)}$ for all $a$. For each $1\le a\le r$, there is $j\in\tilde{I}$ such that $m^{(a-1)}$ is $j$-dominant and $m^{(a)}=m^{(a-1)}\prod_{l}\tilde{B}_{j,l+1}^{-b_l}$ with $0\le b_l\le u_{j,l}(m^{(a-1)})$. Since $\tilde{m}_{\nu(k)}\preccurlyeq_I m$, we have $m^{(a)}\preccurlyeq_I m^{(a-1)}$ by Lemma~\ref{lem:order}~(1), so that $j\in I$. Since $u_{j,l}(\mathrm{res}_I(y))=u_{j,l}(y)$ and $\mathrm{res}_I(\tilde{B}_{j,l})=B_{j,l}$ for $j\in I$, the monomials $\mathrm{res}_I(m^{(a)})$ form such a sequence from $\mathrm{res}_I(m)$ to $m_k$. Conversely, a sequence from $\mathrm{res}_I(m)$ to a monomial $y$ for $\gfold$ is lifted to a sequence from $m$ for $\tilde{\gfold}$ by replacing $B_{j,l}$ with $\tilde{B}_{j,l}$, which ends at a monomial $\tilde{m}_{\nu(k)}$ with $m_k=y$. Since $\mathrm{res}_I$ is injective on $\{y\mid y\preccurlyeq_I m\}$ by Proposition~\ref{prop:resinj} and, for $y,y'\preccurlyeq_I m$, we have $y'\prec_{\mathrm{N}}y$ whenever $\mathrm{res}_I(y')\prec_{\mathrm{N}}\mathrm{res}_I(y)$ by Proposition~\ref{prop:indep}, the claim follows.

Let $s(m_k)(q)$ and $s_j(m_k)(q)$ $(j\in I)$ be the coefficients of the $q$-algorithm for $\mathrm{res}_I(m)$ with respect to this enumeration. It suffices to show that
\[
 \tilde{s}(\tilde{m}_{\nu(k)})(q)=s(m_k)(q)\qquad\text{and}\qquad\tilde{s}_j(\tilde{m}_{\nu(k)})(q)=s_j(m_k)(q)
\]
for all $k\ge0$ and $j\in I$. We use induction on $k$. The case $k=0$ is clear. Suppose that $k\ge1$ and that the equalities hold for the indices smaller than $k$. Let $j\in I$. If $u<\nu(k)$ and $[\tilde{F}_{j,q}(\ul{\tilde{m}_u})]_{\tilde{m}_{\nu(k)}}\neq0$, then $\tilde{m}_{\nu(k)}\preccurlyeq_{\mathrm{N}}\tilde{m}_u\preccurlyeq_{\mathrm{N}}m$ by Lemma~\ref{lem:Fj}, so that $\tilde{m}_u\preccurlyeq_I m$ by Lemma~\ref{lem:order}~(1), that is, $u=\nu(u')$ for some $u'<k$. Hence
\begin{equation}\label{eq:sjres}
\begin{split}
 \tilde{s}_j(\tilde{m}_{\nu(k)})(q)&=\sum_{u'<k}\big(\tilde{s}(\tilde{m}_{\nu(u')})(q)-\tilde{s}_j(\tilde{m}_{\nu(u')})(q)\big)\,[\tilde{F}_{j,q}(\ul{\tilde{m}_{\nu(u')}})]_{\tilde{m}_{\nu(k)}}\\
 &=\sum_{u'<k}\big(s(m_{u'})(q)-s_j(m_{u'})(q)\big)\,[F_{j,q}(\ul{m_{u'}})]_{m_k}=s_j(m_k)(q),
\end{split}
\end{equation}
where the first and the third equalities follow from \eqref{eq:sj and s}, and the second one follows from the induction hypothesis, Lemma~\ref{lem:Fj} and Proposition~\ref{prop:resinj}, since $\tilde{m}_{\nu(u')}$ is $j$-dominant if and only if $m_{u'}$ is $j$-dominant. Since $\tilde{m}_{\nu(k)}\preccurlyeq_I m$ and $m$ is dominant, we have $u_{i,l}(\tilde{m}_{\nu(k)})\ge0$ for $i\in\tilde{I}\setminus I$, because the exponents of the variables $X_{i,l}$ with $i\neq j$ in $\tilde{B}_{j,p}^{-1}$ are non-negative. Hence $\tilde{m}_{\nu(k)}$ is dominant if and only if it is $j$-dominant for all $j\in I$, which is equivalent to the condition that $m_k$ is dominant. Therefore, if $\tilde{m}_{\nu(k)}$ is not $j$-dominant for some $j\in I$, then $m_k$ is not $j$-dominant, and we have
\[
 \tilde{s}(\tilde{m}_{\nu(k)})(q)=\tilde{s}_j(\tilde{m}_{\nu(k)})(q)=s_j(m_k)(q)=s(m_k)(q),
\]
where the first and the third equalities follow from \eqref{eq:sj and s}, and the second one is \eqref{eq:sjres}. Otherwise, $\tilde{m}_{\nu(k)}$ and $m_k$ are dominant, and we have $\tilde{s}(\tilde{m}_{\nu(k)})(q)=0=s(m_k)(q)$ by \eqref{eq:sj and s}. This completes the induction.

(2) By \eqref{eq:E}, $\tilde{E}_q(\ul{m})$ is the element $x$ of Lemma~\ref{lem:prod} for $x_s=\tilde{F}_q(\ul{X_{i_s,k_s}})$, which is $X_{i_s,k_s}$-pointed by Proposition~\ref{prop:pointed} for $\tilde{\gfold}$, where $X_{i_1,k_1},\dots,X_{i_r,k_r}$ are the factors of $m$ in \eqref{eq:E}. By (1), $\mf{f}_{X_{i_s,k_s}}(x_s)$ is equal to $F_q(\ul{X_{i_s,k_s}})$ if $i_s\in I$, and to $1$ otherwise. Hence $\mf{f}_m\big(\tilde{E}_q(\ul{m})\big)=E_q\big(\ul{\mathrm{res}_I(m)}\big)$ by Lemma~\ref{lem:prod}. Note that the product in \eqref{eq:E} does not depend on the order of the factors with the same $k_s$ \cite[Proposition 5.23 (c)]{JLO1}.

(3) By \eqref{eq:LE} for $\tilde{\gfold}$, we have
\[
 \tilde{L}_q(\ul{m})=\tilde{E}_q(\ul{m})+\sum_{m'\prec_{\mathrm{N}}m}Q_{m,m'}(q)\,\tilde{E}_q(\ul{m'})
\]
with $Q_{m,m'}(q)\in q\Z[q]$. We apply $\mf{f}_m$ to both sides. The image of the first term $\tilde{E}_q(\ul{m})$ is $E_q\big(\ul{\mathrm{res}_I(m)}\big)$ by (2). For the second term, since $\tilde{E}_q(\ul{m'})$ is $m'$-pointed by Proposition~\ref{prop:pointed} for $\tilde{\gfold}$, it follows from Lemma~\ref{lem:order}~(3) that $\mf{f}_m\big(\tilde{E}_q(\ul{m'})\big)$ is equal to $\mf{f}_{m'}\big(\tilde{E}_q(\ul{m'})\big)$ if $m'\prec_I m$, and to $0$ otherwise, where $\mf{f}_{m'}\big(\tilde{E}_q(\ul{m'})\big)=E_q\big(\ul{\mathrm{res}_I(m')}\big)$ by (2) for $m'$. Hence we obtain
\[
 \mf{f}_m\big(\tilde{L}_q(\ul{m})\big)=E_q\big(\ul{\mathrm{res}_I(m)}\big)+\sum_{m'\prec_I m}Q_{m,m'}(q)\,E_q\big(\ul{\mathrm{res}_I(m')}\big),
\]
which belongs to $\Kq(\gfold)$. It is bar-invariant, since $\tilde{L}_q(\ul{m})$ is bar-invariant and $\mf{f}_m$ commutes with the bar involutions. Since $\mathrm{res}_I(m')\prec_{\mathrm{N}}\mathrm{res}_I(m)$ for $m'\prec_I m$ by \eqref{eq:imply}, we have $\mf{f}_m\big(\tilde{L}_q(\ul{m})\big)=L_q\big(\ul{\mathrm{res}_I(m)}\big)$ by Theorem~\ref{thm:canonical} for $\gfold$.
\end{proof}

For dominant monomials $m'\prec_{\mathrm{N}}m$ of $\gfold$ (resp.\ $\tilde{\gfold}$), we denote by $P^{\gfold}_{m,m'}(q)$ (resp.\ $P^{\tilde{\gfold}}_{m,m'}(q)$) the polynomial in \eqref{eq:KL} for $\gfold$ (resp.\ $\tilde{\gfold}$).

\begin{cor}\label{cor:freezing}
Let $m\in\tilde{\mc{M}}_+$. Then the map $\mathrm{res}_I$ gives a bijection from $\{m'\in\tilde{\mc{M}}_+\mid m'\preccurlyeq_I m\}$ onto $\{y\in\mc{M}_+\mid y\preccurlyeq_{\mathrm{N}}\mathrm{res}_I(m)\}$, and we have
\[
 P^{\tilde{\gfold}}_{m,m'}(q)=P^{\gfold}_{\mathrm{res}_I(m),\mathrm{res}_I(m')}(q)
\]
for every $m'\in\tilde{\mc{M}}_+$ with $m'\prec_I m$.
\end{cor}
\begin{proof}
The map $\mathrm{res}_I$ is injective on $\{m'\mid m'\preccurlyeq_I m\}$ by Proposition~\ref{prop:resinj}. For $y=\mathrm{res}_I(m)\prod B_{i,p}^{-a_{i,p}}$ with $a_{i,p}\in\Z_{\ge0}$, put $m'=m\prod\tilde{B}_{i,p}^{-a_{i,p}}$. As in the proof of Theorem~\ref{thm:freezing} (1), $m'$ is dominant if and only if $y$ is dominant, which proves the first assertion. Applying $\mf{f}_m$ to \eqref{eq:KL} for $\tilde{\gfold}$, we obtain by Theorem~\ref{thm:freezing}, Proposition~\ref{prop:pointed} and Lemma~\ref{lem:order} (3)
\[
 E_q\big(\ul{\mathrm{res}_I(m)}\big)=L_q\big(\ul{\mathrm{res}_I(m)}\big)+\sum_{m'\prec_I m}P^{\tilde{\gfold}}_{m,m'}(q)\,L_q\big(\ul{\mathrm{res}_I(m')}\big),
\]
where $m'$ runs over the dominant monomials. Comparing this with \eqref{eq:KL} for $\gfold$, we obtain the second assertion.
\end{proof}

\section{Kazhdan--Lusztig polynomials with a negative coefficient in type $\mathsf{C}_n$}\label{sec:ex}

\subsection{The fundamental polynomials of type $\mathsf{C}_4$}\label{ssec:fund}
Let $\gfold$ be of type $\mathsf{C}_4$, so that $I=\{1,2,3,4\}$, $\mathsf{D}=\mathrm{diag}(1,1,1,2)$, $\mathsf{c}_{1,2}=\mathsf{c}_{2,1}=\mathsf{c}_{2,3}=\mathsf{c}_{3,2}=\mathsf{c}_{4,3}=-1$ and $\mathsf{c}_{3,4}=-2$. Then we have
\[
 \widetilde{\underline{\mathsf{R}}}(t)=\frac{1}{1+t^{8}}
 \begin{pmatrix}
 t(1+t^{6}) & t^{2}(1+t^{4}) & t^{3}(1+t^{2}) & 2t^{4}\\
 t^{2}(1+t^{4}) & t(1+t^{2})(1+t^{4}) & t^{2}(1+t^{2})^{2} & 2t^{3}(1+t^{2})\\
 t^{3}(1+t^{2}) & t^{2}(1+t^{2})^{2} & t(1+t^{2})(1+t^{2}+t^{4}) & 2t^{2}(1+t^{2}+t^{4})\\
 2t^{4} & 2t^{3}(1+t^{2}) & 2t^{2}(1+t^{2}+t^{4}) & 2t(1+t^{2})(1+t^{4})
 \end{pmatrix},
\]
and, for $(i,p+1)\in\widetilde{\triangle}_0$, the monomials $B_{i,p}$ in \eqref{eq:B} are
\[
 B_{1,p}=\frac{X_{1,p-1}X_{1,p+1}}{X_{2,p}},\quad B_{2,p}=\frac{X_{2,p-1}X_{2,p+1}}{X_{1,p}X_{3,p}},\quad B_{3,p}=\frac{X_{3,p-1}X_{3,p+1}}{X_{2,p}X_{4,p}},\quad B_{4,p}=\frac{X_{4,p-1}X_{4,p+1}}{X_{3,p}^{2}}.
\]
The values of $\underline{\mathcal{N}}(i,0;j,s)$ used in this note for type $\mathsf{C}_4$ are given in Table~\ref{tab:N}.

\begin{table}[!htbp]
\centering\small\setlength{\tabcolsep}{4pt}
\begin{tabular*}{\textwidth}{@{\extracolsep{\fill}}c@{\quad}*{7}{r}@{}}
\toprule
$(i,j)$\,\textbackslash\,$s$ & $0$ & $1$ & $2$ & $3$ & $4$ & $5$ & $6$\\
\midrule
$(1,1)$ & $0$ &  & $-1$ &  & $0$ &  & $1$\\
$(1,2)$ &  & $1$ &  & $-1$ &  & $1$ & \\
$(1,3)$ & $0$ &  & $1$ &  & $0$ &  & $-1$\\
$(1,4)$ &  & $0$ &  & $2$ &  & $-2$ & \\
$(2,2)$ & $0$ &  & $0$ &  & $0$ &  & $0$\\
$(2,3)$ &  & $1$ &  & $1$ &  & $-1$ & \\
$(2,4)$ & $0$ &  & $2$ &  & $0$ &  & $-2$\\
$(3,3)$ & $0$ &  & $1$ &  & $0$ &  & $-1$\\
$(3,4)$ &  & $2$ &  & $0$ &  & $0$ & \\
$(4,4)$ & $0$ &  & $0$ &  & $0$ &  & $0$\\
\bottomrule
\end{tabular*}
\caption{The integers $\underline{\mathcal{N}}(i,0;j,s)$ for $i\le j$, $0\le s\le 6$ and $s\equiv j-i \pmod 2$.}\label{tab:N}
\end{table}

Put $(p_1,p_2,p_3,p_4)=(0,1,0,1)$, and write $F_q(\ul{X_{i,p_i}})=\sum_{v\ge0}s(m_{i,v})(q)\,\ul{m_{i,v}}$ with $m_{i,0}=X_{i,p_i}$ as in \eqref{eq:Fq}. For an even integer $s$, the element $F_q(\ul{X_{i,p_i+s}})$ is obtained by replacing every $\ul{m}$ with $\ul{m[s]}$, where $m[s]$ is obtained from $m$ by replacing $X_{j,r}$ with $X_{j,r+s}$. In this section, we write $i_p^{u}$ for $X_{i,p}^{u}$ and $i_p$ for $X_{i,p}$, and a product of such symbols for the corresponding monomial, so that, for instance, $2_1\,1_2^{-1}$ stands for $X_{2,1}X_{1,2}^{-1}$. The terms $s(m_{i,v})(q)\,\ul{m_{i,v}}$ of $F_q(\ul{X_{i,p_i}})$ are given in Tables~\ref{tab:F1}--\ref{tab:F4}, where an entry $c\,m$ stands for $c\,\ul{m}$, and the coefficient $c=1$ is omitted. The index $v$ numbers the terms, which are ordered by the number of factors $B_{j,r}^{-1}$ of $m_{i,v}X_{i,p_i}^{-1}$, so that $m_{i,0}=X_{i,p_i}$ and $s(m_{i,0})(q)=1$. They are computed by the $q$-algorithm of Section~\ref{ssec:qalgo}, and we refer to \cite[Example 5.16]{JLO1}\footnote{\label{fn:G2}We remark that the coefficient of $\wt{X}_{1,8}*\wt{X}_{1,10}^{-2}$ in Step~5 and (5.19) of \cite[Example 5.16]{JLO1} should be corrected to $q^{-3}+q^{-1}+q$, and that $X_{1,8}^{3}X_{2,7}^{-2}$ in Step~3, $q^{-3}\wt{B}_{1,9}^{-1}*\wt{B}_{1,7}^{-1}$ in Step~4 and $\wt{X}_{2,10}^{-2}$ in Step~5 should be corrected to $X_{1,8}^{3}X_{2,9}^{-2}$, $q^{-2}\wt{B}_{1,9}^{-1}*\wt{B}_{1,7}^{-1}$ and $\wt{X}_{1,10}^{-2}$, respectively.} for an example of the detailed steps of the $q$-algorithm. The graphs of $F_q(\ul{X_{i,p_i}})$ for $i=1,2,3,4$ are shown in Figures~\ref{fig:graph1}--\ref{fig:graph4} of Appendix~\ref{app:graphs}. From these graphs, one can see the steps of the $q$-algorithm and that $F_q(\ul{X_{i,p_i}})$ belongs to $\mf{K}_{j,q}(\gfold)$ for every $j\in I$, since the arrows with the label $j,p$ correspond to the elements $F_{j,q}(\ul{m_{i,v}})$.

\subsection{An example in type $\mathsf{C}_4$}\label{ssec:C4}
Let $\gfold$ be of type $\mathsf{C}_4$ as in Section~\ref{ssec:fund}.

\begin{theorem}\label{thm:C4}
Let $m=X_{3,0}^{2}X_{3,6}^{2}X_{4,3}$ and $m'=X_{3,0}X_{3,2}X_{3,4}X_{3,6}$. Then $m'\prec_{\mathrm{N}}m$ and
\[
 P_{m,m'}(q)=-q+q^{3}+3q^{5}+q^{7}.
\]
\end{theorem}

The rest of this subsection is devoted to the proof of Theorem~\ref{thm:C4}.

We have $m'm^{-1}=X_{3,0}^{-1}X_{3,2}X_{3,4}X_{3,6}^{-1}X_{4,3}^{-1}$. Let $\prod B_{i,p}^{-a_{i,p}}$ be a non-trivial product with $a_{i,p}\ge0$, and let $p$ be the largest integer with $a_{i,p}\neq0$ for some $i$. By \eqref{eq:B}, the variables $X_{k,r}$ with $r>p$ occurring in this product are the variables $X_{i,p+1}$ with $a_{i,p}\neq0$, whose exponents are $-a_{i,p}$. Hence the factors $B_{i,p}^{-1}$ of $m'm^{-1}$ are determined in decreasing order of $p$ by the variables with the largest spectral parameter in the remaining quotient. We start from $X_{3,6}^{-1}$ and obtain the factors $B_{3,5}^{-1}$, $B_{2,4}^{-1}B_{4,4}^{-1}$, $B_{1,3}^{-1}B_{3,3}^{-1}$, $B_{2,2}^{-1}B_{4,2}^{-1}$ and $B_{3,1}^{-1}$ in this order, after which the quotient is~$1$. Thus
\[
 m'=m\,B_{1,3}^{-1}B_{2,2}^{-1}B_{2,4}^{-1}B_{3,1}^{-1}B_{3,3}^{-1}B_{3,5}^{-1}B_{4,2}^{-1}B_{4,4}^{-1},
\]
so that $m'\prec_{\mathrm{N}}m$. If $m'\preccurlyeq_{\mathrm{N}}y\preccurlyeq_{\mathrm{N}}m$, then $ym^{-1}$ and $m'y^{-1}$ are products of monomials $B_{i,p}^{-1}$ whose product is $m'm^{-1}$. By Proposition~\ref{prop:indep}, the monomial $ym^{-1}$ is the product of $B_{i,p}^{-1}$ over some of the eight pairs $(i,p)$ above. Hence the monomials $y$ with $m'\preccurlyeq_{\mathrm{N}}y\preccurlyeq_{\mathrm{N}}m$ are the $2^{8}$ monomials $y_{\mathbf{s}}=m\prod_{(i,p)}B_{i,p}^{-s_{i,p}}$, where $(i,p)$ runs over the eight pairs above and $s_{i,p}\in\{0,1\}$.

\begin{lem}\label{lem:interval}
Exactly seven of the monomials $y_{\mathbf{s}}$ are dominant, namely the monomials $z_0,\dots,z_6$ of Table~\ref{tab:interval}, where $z_0=m$ and $z_6=m'$.
\end{lem}
\begin{proof}
The exponents of $X_{3,0}$ and $X_{3,6}$ in $y_{\mathbf{s}}$ are $2-s_{3,1}$ and $2-s_{3,5}$, respectively, which are positive since $s_{i,p}\in\{0,1\}$. By \eqref{eq:B}, the other exponents $u_{i,p}=u_{i,p}(y_{\mathbf{s}})$ are
\[
 \begin{aligned}
 u_{1,2}&=s_{2,2}-s_{1,3}, & u_{1,4}&=s_{2,4}-s_{1,3}, & u_{2,1}&=s_{3,1}-s_{2,2},\\
 u_{2,5}&=s_{3,5}-s_{2,4}, & u_{4,1}&=s_{3,1}-s_{4,2}, & u_{4,5}&=s_{3,5}-s_{4,4},\\
 u_{4,3}&=1+s_{3,3}-s_{4,2}-s_{4,4}, & u_{2,3}&=s_{1,3}+s_{3,3}-s_{2,2}-s_{2,4}, &&\\
 u_{3,2}&=s_{2,2}+2s_{4,2}-s_{3,1}-s_{3,3}, & u_{3,4}&=s_{2,4}+2s_{4,4}-s_{3,3}-s_{3,5}. &&
 \end{aligned}
\] Let $y_{\mathbf{s}}$ be dominant, that is, let these exponents be non-negative. Suppose that $s_{3,3}=0$. Since $s_{1,3}\le s_{2,2}$, $s_{1,3}\le s_{2,4}$ and $s_{2,2}+s_{2,4}\le s_{1,3}$, we have $2s_{1,3}\le s_{1,3}$, so that $s_{1,3}=s_{2,2}=s_{2,4}=0$, since $s_{i,p}\ge0$. Then $u_{3,2},u_{4,1}\ge0$ give $s_{4,2}\le s_{3,1}\le2s_{4,2}$, so that $s_{4,2}=s_{3,1}$, since $s_{i,p}\in\{0,1\}$. Similarly, $u_{3,4},u_{4,5}\ge0$ give $s_{4,4}=s_{3,5}$. Finally, $u_{4,3}\ge0$ gives $s_{3,1}+s_{3,5}\le1$, which has the solutions $(0,0)$, $(1,0)$ and $(0,1)$ for $(s_{3,1},s_{3,5})\in\{0,1\}^{2}$. This yields $z_0$, $z_1$ and $z_2$, respectively. Suppose that $s_{3,3}=1$. Since $u_{3,2}\ge0$ requires $s_{2,2}+2s_{4,2}\ge s_{3,1}+1$, and $s_{2,2},s_{4,2}\le s_{3,1}$, we have $s_{3,1}\ne0$, that is, $s_{3,1}=1$. Since $s_{2,2}\le1$, we have $2s_{4,2}\ge2-s_{2,2}\ge1$, that is, $s_{4,2}=1$. Similarly, $s_{3,5}=s_{4,4}=1$. The remaining conditions are $s_{1,3}\le s_{2,2}$, $s_{1,3}\le s_{2,4}$ and $s_{2,2}+s_{2,4}\le s_{1,3}+1$, which have the solutions $(0,0,0)$, $(0,1,0)$, $(0,0,1)$ and $(1,1,1)$ for $(s_{1,3},s_{2,2},s_{2,4})\in\{0,1\}^{3}$. This yields $z_3$, $z_4$, $z_5$ and $z_6$, respectively.
\end{proof}

\begin{table}[!htbp]
\centering\small
\begin{tabular*}{\textwidth}{@{\extracolsep{\fill}}rllr@{}}
\toprule
$k$ & $z_k$ & $S_k$ & $b$\\
\midrule
$0$ & $X_{3,0}^{2}X_{4,3}X_{3,6}^{2}$ & $\emptyset$ & $2$\\
$1$ & $X_{3,0}X_{2,1}X_{3,2}X_{3,6}^{2}$ & $3_{1}\,4_{2}$ & $1/2$\\
$2$ & $X_{3,0}^{2}X_{3,4}X_{2,5}X_{3,6}$ & $4_{4}\,3_{5}$ & $1/2$\\
$3$ & $X_{3,0}X_{2,1}X_{2,3}X_{2,5}X_{3,6}$ & $3_{1}\,4_{2}\,3_{3}\,4_{4}\,3_{5}$ & $-1/2$\\
$4$ & $X_{3,0}X_{1,2}X_{3,2}X_{2,5}X_{3,6}$ & $3_{1}\,2_{2}\,4_{2}\,3_{3}\,4_{4}\,3_{5}$ & $-1/2$\\
$5$ & $X_{3,0}X_{2,1}X_{1,4}X_{3,4}X_{3,6}$ & $3_{1}\,4_{2}\,3_{3}\,2_{4}\,4_{4}\,3_{5}$ & $-1/2$\\
$6$ & $X_{3,0}X_{3,2}X_{3,4}X_{3,6}$ & $3_{1}\,2_{2}\,4_{2}\,1_{3}\,3_{3}\,2_{4}\,4_{4}\,3_{5}$ & $-1$\\
\bottomrule
\end{tabular*}
\caption{The dominant monomials $z_k=m\prod_{(i,p)\in S_k}B_{i,p}^{-1}$ and the exponents $b$ in \eqref{eq:E}, where the pairs $(i,p)$ in $S_k$ are written $i_p$.}\label{tab:interval}
\end{table}

\begin{proof}[Proof of Theorem~\ref{thm:C4}]
By Lemma~\ref{lem:interval}, we have $P_{m,m'}(q)=P_{0,6}$ in the notation of Proposition~\ref{prop:alg}. We compute $P_{0,6}$ inductively by Proposition~\ref{prop:alg} as follows. First, we compute the coefficients $e_{k,l}$ for all $k<l$ with $z_l\prec_{\mathrm{N}}z_k$ by Proposition~\ref{prop:alg} (1). Then we compute the polynomials $P_{k,l}$ and the coefficients $\la_{k,l}$ by Proposition~\ref{prop:alg} (2) and induction on $l-k$, where $P_{k,j}$ and $\la_{j,l}$ in \eqref{eq:c} are already known, since $k<j<l$. Finally, we obtain $P_{0,6}$ from $e_{0,6}$, $P_{0,j}$ and $\la_{j,6}$ for $0<j<6$.

\medskip
\textit{Step 1.} We compute the coefficients $e_{k,l}$ by Proposition~\ref{prop:alg} (1). By Proposition~\ref{prop:indep} and Table~\ref{tab:interval}, we have $z_l\prec_{\mathrm{N}}z_k$ for all $0\le k<l\le6$ except for $(k,l)=(1,2),(4,5)$. Let $X_{i_1,k_1},\dots,X_{i_r,k_r}$ be the factors of $z_k$. By Tables~\ref{tab:F1}--\ref{tab:F4}, the monomials of $F_q(\ul{X_{i_s,k_s}})$ are $\ul{m_{i_s,v}[k_s-p_{i_s}]}$ for $v\ge0$ with the coefficients $s(m_{i_s,v})(q)$, where $(p_1,p_2,p_3,p_4)=(0,1,0,1)$, the monomial $m_{i,v}$ is the one with the index $v$ in the table of $F_q(\ul{X_{i,p_i}})$, and $y[a]$ is obtained from a monomial $y$ by replacing every $X_{j,p}$ with $X_{j,p+a}$. We denote a tuple $(\nu_1,\dots,\nu_r)$ in \eqref{eq:tuples} with $\nu_s=m_{i_s,v_s}[k_s-p_{i_s}]$ for $1\le s\le r$ by $\mathbf{v}=(v_1,\dots,v_r)$, and $n(\nu_1,\dots,\nu_r)$ by $n(\mathbf{v})$.

Suppose that $\nu_1\cdots\nu_r=z_l$. By Table~\ref{tab:interval}, we have
\[
 \prod_{s=1}^{r}\nu_sX_{i_s,k_s}^{-1}=z_l\,z_k^{-1}=\prod_{(i,p)\in S_l\setminus S_k}B_{i,p}^{-1},
\]
where $z_k=m\prod_{(i,p)\in S_k}B_{i,p}^{-1}$. Since $\nu_s\preccurlyeq_{\mathrm{N}}X_{i_s,k_s}$ by Proposition~\ref{prop:pointed}, each $\nu_sX_{i_s,k_s}^{-1}$ is also a product of monomials $B_{i,p}^{-1}$. Hence, by Proposition~\ref{prop:indep}, each $B_{i,p}^{-1}$ on the right-hand side occurs in exactly one of the monomials $\nu_sX_{i_s,k_s}^{-1}$, and no other $B_{i,p}^{-1}$ occurs in them. Since the right-hand side is a product of some of the eight factors $B_{i,p}^{-1}$ of $m'm^{-1}$, only a few monomials of $F_q(\ul{X_{i_s,k_s}})$ have to be considered, and the tuples $\mathbf{v}$ are obtained from the formulas in Tables~\ref{tab:F1}--\ref{tab:F4} and the graphs in Figures~\ref{fig:graph1}--\ref{fig:graph4}. The integers $\underline{\mathcal{N}}(\nu_s,\nu_{s'})$ in $n(\mathbf{v})$ are computed by Proposition~\ref{prop:Nbil} (1) and Table~\ref{tab:N}, where $\underline{\mathcal{N}}(i,0;j,s)=\underline{\mathcal{N}}(j,0;i,s)=-\underline{\mathcal{N}}(i,0;j,-s)$ by the definition of $\underline{\mathcal{N}}(i,p;j,s)$. These tuples, in the form $(v_1,\dots,v_r)_{n(\mathbf{v})}$, and the coefficients $e_{k,l}$ are given in Table~\ref{tab:tuples}.

\begin{table}[!htbp]
\centering\small\renewcommand{\arraystretch}{0.955}%
\begin{tabular*}{\textwidth}{@{\extracolsep{\fill}}rrlll@{}}
\toprule
$k$ & $l$ & tuples $(v_1,\dots,v_r)_{n(\mathbf{v})}$ & $\prod_{s=1}^{r}[F_q(\ul{X_{i_s,k_s}})]_{\nu_s}$ & $e_{k,l}$\\
\midrule
$0$ & $1$ & $(0,3,0,0,0)_{3}$, $(3,0,0,0,0)_{1}$ & $1$ & $q + q^{3}$\\
 & $2$ & $(0,0,2,0,0)_{2}$ & $q^{-1} + q$ & $q + q^{3}$\\
 & $3$ & $(0,6,2,0,0)_{4}$, $(6,0,2,0,0)_{2}$ & $q^{-1} + q$ & $q + 2q^{3} + q^{5}$\\
 & $4$ & $(0,7,2,0,0)_{4}$, $(7,0,2,0,0)_{2}$ & $(q^{-1} + q)^{2}$ & $1 + 3q^{2} + 3q^{4} + q^{6}$\\
 & $5$ & $(0,9,2,0,0)_{5}$, $(9,0,2,0,0)_{3}$ & $q^{-1} + q$ & $q^{2} + 2q^{4} + q^{6}$\\
 & $6$ & $(0,18,2,0,0)_{5}$, $(18,0,2,0,0)_{3}$ & $(q^{-1} + q)^{2}$ & $q + 3q^{3} + 3q^{5} + q^{7}$\\
\addlinespace[3pt]
$1$ & $3$ & $(0,0,6,0,0)_{2}$ & $1$ & $q^{2}$\\
 & $4$ & $(0,1,6,0,0)_{3}$, $(0,6,0,0,0)_{1}$ & $1$ & $q + q^{3}$\\
 & $5$ & $(0,0,7,0,0)_{2}$ & $q^{-1} + q$ & $q + q^{3}$\\
 & $6$ & $(0,3,7,0,0)_{3}$, $(0,14,0,0,0)_{1}$ & $q^{-1} + q$ & $1 + 2q^{2} + q^{4}$\\
\addlinespace[3pt]
$2$ & $3$ & $(0,6,0,0,0)_{2}$, $(6,0,0,0,0)_{0}$ & $1$ & $1 + q^{2}$\\
 & $4$ & $(0,7,0,0,0)_{2}$, $(7,0,0,0,0)_{0}$ & $q^{-1} + q$ & $q^{-1} + 2q + q^{3}$\\
 & $5$ & $(0,9,0,0,0)_{3}$, $(9,0,0,0,0)_{1}$ & $1$ & $q + q^{3}$\\
 & $6$ & $(0,18,0,0,0)_{3}$, $(18,0,0,0,0)_{1}$ & $q^{-1} + q$ & $1 + 2q^{2} + q^{4}$\\
\addlinespace[3pt]
$3$ & $4$ & $(0,1,0,0,0)_{1}$ & $1$ & $q$\\
 & $5$ & $(0,0,1,0,0)_{1}$ & $1$ & $q$\\
 & $6$ & $(0,3,1,0,0)_{2}$ & $1$ & $q^{2}$\\
\addlinespace[3pt]
$4$ & $6$ & $(0,2,0,0,0)_{1}$ & $1$ & $q$\\
\addlinespace[3pt]
$5$ & $6$ & $(0,3,0,0,0)_{1}$ & $1$ & $q$\\
\bottomrule
\end{tabular*}
\caption{The coefficients $e_{k,l}$ of $\ul{z_l}$ in $E_q(\ul{z_k})$. Recall that $(v_1,\dots,v_r)_{n(\mathbf{v})}$ denotes the tuple $(\nu_1,\dots,\nu_r)$ in \eqref{eq:tuples} with $\nu_s=m_{i_s,v_s}[k_s-p_{i_s}]$ for $1\le s\le r$, together with $n(\mathbf{v})=n(\nu_1,\dots,\nu_r)$. By \eqref{eq:tuples}, $e_{k,l}$ is the sum of $q^{\,n(\mathbf{v})}\prod_{s=1}^{r}[F_q(\ul{X_{i_s,k_s}})]_{\nu_s}$ over the tuples in its row, where the product is the same for all of them. For example, we have $e_{0,6}=(q^{5}+q^{3})(q^{-1}+q)^{2}=q+3q^{3}+3q^{5}+q^{7}$.}\label{tab:tuples}
\end{table}

\smallskip
\textit{Step 2.} We compute the polynomials $P_{k,l}$ and the coefficients $\la_{k,l}$ by Proposition~\ref{prop:alg} (2). They are given in Table~\ref{tab:rec} together with the indices $j$ with $P_{k,j}\la_{j,l}\neq0$, where the rows are arranged so that the polynomials $P_{k,j}$ and the coefficients $\la_{j,l}$ in \eqref{eq:c} for each row appear in the preceding rows. The coefficients $\la_{j,l}\neq0$ are $\la_{1,6}$, $\la_{2,3}$, $\la_{2,4}$ and $\la_{2,6}$, and, for $j=1,2$, we have $z_j\prec_{\mathrm{N}}z_k$ only if $k=0$. Hence the sum in \eqref{eq:c} is non-zero only for $k=0$ and $l=3,4,6$.

\begin{table}[!htbp]
\centering\small\renewcommand{\arraystretch}{0.955}%
\begin{tabular*}{\textwidth}{@{\extracolsep{\fill}}rrlllll@{}}
\toprule
$k$ & $l$ & $e_{k,l}$ & $j$ & $\sum_{j}P_{k,j}\la_{j,l}$ & $P_{k,l}$ & $\la_{k,l}$\\
\midrule
$4$ & $6$ & $q$ & -- & -- & $q$ & $0$\\
\addlinespace[3pt]
$5$ & $6$ & $q$ & -- & -- & $q$ & $0$\\
\addlinespace[3pt]
$3$ & $4$ & $q$ & -- & -- & $q$ & $0$\\
 & $5$ & $q$ & -- & -- & $q$ & $0$\\
 & $6$ & $q^{2}$ & -- & -- & $q^{2}$ & $0$\\
\addlinespace[3pt]
$1$ & $3$ & $q^{2}$ & -- & -- & $q^{2}$ & $0$\\
 & $4$ & $q + q^{3}$ & -- & -- & $q + q^{3}$ & $0$\\
 & $5$ & $q + q^{3}$ & -- & -- & $q + q^{3}$ & $0$\\
 & $6$ & $1 + 2q^{2} + q^{4}$ & -- & -- & $2q^{2} + q^{4}$ & $1$\\
\addlinespace[3pt]
$2$ & $3$ & $1 + q^{2}$ & -- & -- & $q^{2}$ & $1$\\
 & $4$ & $q^{-1} + 2q + q^{3}$ & -- & -- & $q + q^{3}$ & $q^{-1} + q$\\
 & $5$ & $q + q^{3}$ & -- & -- & $q + q^{3}$ & $0$\\
 & $6$ & $1 + 2q^{2} + q^{4}$ & -- & -- & $2q^{2} + q^{4}$ & $1$\\
\addlinespace[3pt]
$0$ & $1$ & $q + q^{3}$ & -- & -- & $q + q^{3}$ & $0$\\
 & $2$ & $q + q^{3}$ & -- & -- & $q + q^{3}$ & $0$\\
 & $3$ & $q + 2q^{3} + q^{5}$ & 2 & $q + q^{3}$ & $q^{3} + q^{5}$ & $0$\\
 & $4$ & $1 + 3q^{2} + 3q^{4} + q^{6}$ & 2 & $1 + 2q^{2} + q^{4}$ & $q^{2} + 2q^{4} + q^{6}$ & $0$\\
 & $5$ & $q^{2} + 2q^{4} + q^{6}$ & -- & -- & $q^{2} + 2q^{4} + q^{6}$ & $0$\\
 & $6$ & $q + 3q^{3} + 3q^{5} + q^{7}$ & 1, 2 & $2q + 2q^{3}$ & $-q + q^{3} + 3q^{5} + q^{7}$ & $0$\\
\bottomrule
\end{tabular*}
\caption{The polynomials $P_{k,l}$ and the coefficients $\la_{k,l}$.}\label{tab:rec}
\end{table}

\smallskip
\textit{Step 3.} For $(k,l)=(0,6)$, the sum in \eqref{eq:c} is $P_{0,1}\la_{1,6}+P_{0,2}\la_{2,6}=2(q+q^{3})$ by Table~\ref{tab:rec}. Hence, by Table~\ref{tab:tuples}, we have
\[
 c_{0,6}=(q+3q^{3}+3q^{5}+q^{7})-2(q+q^{3})=-q+q^{3}+3q^{5}+q^{7},
\]
which has no term $q^{n}$ with $n\le0$. Therefore $P_{m,m'}(q)=P_{0,6}=c_{0,6}$.
\end{proof}

\subsection{Extension to higher rank}\label{ssec:Cn}
Let $\gfold$ be of type $\mathsf{C}_n$ with $n\ge4$. Let $\epsilon\in\{0,1\}$ be such that $\epsilon\equiv n\pmod2$, and put
\[
 m_n=X_{n-1,\epsilon}^{2}X_{n-1,6+\epsilon}^{2}X_{n,3+\epsilon},\qquad m_n'=X_{n-4,3+\epsilon}X_{n-1,\epsilon}X_{n-1,2+\epsilon}X_{n-1,4+\epsilon}X_{n-1,6+\epsilon},
\]
where we understand $X_{0,p}=1$, so that $m_4$ and $m_4'$ are the monomials $m$ and $m'$ of Theorem~\ref{thm:C4}.

\begin{theorem}\label{thm:Cn}
Let $\gfold$ be of type $\mathsf{C}_n$ with $n\ge4$. Then $m_n'\prec_{\mathrm{N}}m_n$ and
\[
 P_{m_n,m_n'}(q)=-q+q^{3}+3q^{5}+q^{7}.
\]
Moreover, $m_n$ and $m_n'$ belong to $\mc{M}^Q_+$ for every Dynkin quiver $Q=(\triangle,\xi)$ with
\[
 (\xi_{n-3},\xi_{n-2},\xi_{n-1},\xi_n)=(6+\epsilon,7+\epsilon,6+\epsilon,7+\epsilon).
\]
\end{theorem}
\begin{proof}
The Dynkin diagram of type $\mathsf{C}_4$ is that of type $\mathsf{C}_n$ on the nodes $n-3,\dots,n$ with the same symmetrizers, where the node $i$ of type $\mathsf{C}_4$ corresponds to the node $i+n-4$. Hence we may apply Corollary~\ref{cor:freezing}, where $\tilde{\gfold}$ is of type $\mathsf{C}_n$, the Lie algebra of type $\mathsf{C}_4$ is the one associated with $I=\{n-3,\dots,n\}$, and the variable $X_{i,p}$ of type $\mathsf{C}_4$ is identified with $X_{i+n-4,p+\epsilon}$. Under this identification, we have $\mathrm{res}_I(m_n)=m$. By Table~\ref{tab:interval}, we have $m'=m\prod_{(i,p)\in S}B_{i,p}^{-1}$ with $S=\{(1,3),(2,2),(2,4),(3,1),(3,3),(3,5),(4,2),(4,4)\}$. Similarly, we have $m_n'=m_n\prod_{(i,p)\in S}\tilde{B}_{i+n-4,p+\epsilon}^{-1}$, where the variable $X_{n-4,3+\epsilon}$ comes from $\tilde{B}_{n-3,3+\epsilon}^{-1}$ when $n\ge5$. Hence $m_n'\prec_I m_n$ and $\mathrm{res}_I(m_n')=m'$, so that the first assertion follows from Corollary~\ref{cor:freezing} and Theorem~\ref{thm:C4}. Since $\mathsf{h}=2n$, we have $(i,p)\in\Gamma^Q_0$ for the variables $X_{i,p}$ of $m_n$ by \eqref{eq:window}, and hence $m_n\in\mc{M}^Q_+$. Since $m_n'\prec_{\mathrm{N}}m_n$, we also have $m_n'\in\mc{M}^Q_+$ by \cite[Lemma~6.1]{JLO1}.
\end{proof}

\subsection{Structure constants of the dual canonical basis}\label{ssec:heartex}
We interpret Theorems~\ref{thm:C4} and \ref{thm:Cn} in terms of the dual canonical basis by Theorem~\ref{thm:JLO2}. Let $\gfold$ be of type $\mathsf{C}_4$, and let $m$ and $m'$ be as in Theorem~\ref{thm:C4}. By \eqref{eq:window}, the monomials $z_0=m,z_1,\dots,z_6=m'$ of Table~\ref{tab:interval} belong to $\mc{M}^Q_+$ exactly for the eight height functions $\xi$ with $\xi_3=6$. Among them, we take $\xi=(6,7,6,7)$ as in Theorem~\ref{thm:Cn}, so that the Dynkin quiver $Q$ is the following.
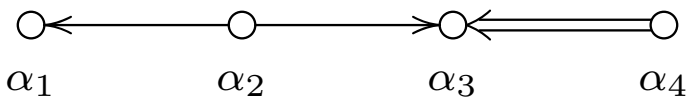
\[
 \xymatrix@R=0.3ex@C=5ex{ *=<5pt>[o][F]{} \ar@{<-}[r] & *=<5pt>[o][F]{} \ar@{->}[r] & *=<5pt>[o][F]{} \ar@{<=}[r] & *=<5pt>[o][F]{} \\ {\scriptstyle\alpha_1} & {\scriptstyle\alpha_2} & {\scriptstyle\alpha_3} & {\scriptstyle\alpha_4} }
\]
Then $\Gamma^Q$ can be depicted as follows, where the vertex $(i,p)\in\Gamma^Q_0$ is labeled by the root $\al$ with $\phi_Q(i,p)=(\al,0)$, a positive root $\sum_{i\in I}a_i\al_i$ is written $[a_1a_2a_3a_4]$, and the roots attached to the variables of $m$ (resp.\ $m'$) are in boldface (resp.\ underlined)
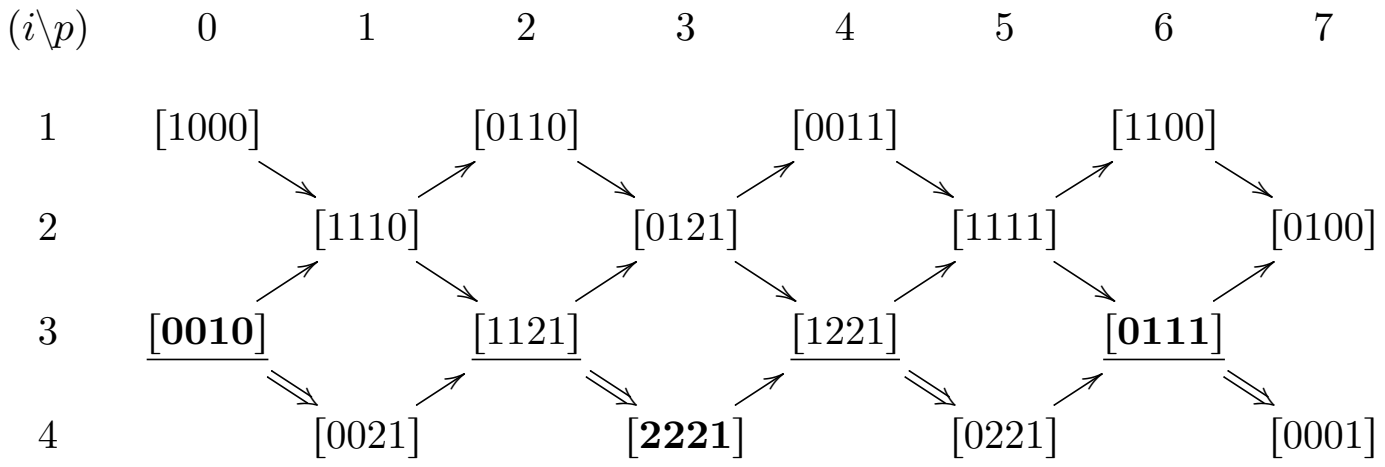
\begin{align} \label{eq:AR-quiver-C4}
 \raisebox{50pt}{ \scalebox{0.7}{\xymatrix@!C=4ex@R=2ex{
(i\setminus p) & 0 & 1 & 2 & 3 & 4 & 5 & 6 & 7\\
1 & [1000] \ar@{->}[dr] &  & [0110] \ar@{->}[dr] &  & [0011] \ar@{->}[dr] &  & [1100] \ar@{->}[dr] & \\
2 &  & [1110] \ar@{->}[ur] \ar@{->}[dr] &  & [0121] \ar@{->}[ur] \ar@{->}[dr] &  & [1111] \ar@{->}[ur] \ar@{->}[dr] &  & [0100] \\
3 & \underline{\boldsymbol{[0010]}} \ar@{->}[ur] \ar@{=>}[dr] &  & \underline{[1121]} \ar@{->}[ur] \ar@{=>}[dr] &  & \underline{[1221]} \ar@{->}[ur] \ar@{=>}[dr] &  & \underline{\boldsymbol{[0111]}} \ar@{->}[ur] \ar@{=>}[dr] & \\
4 &  & [0021] \ar@{->}[ur] &  & \boldsymbol{[2221]} \ar@{->}[ur] &  & [0221] \ar@{->}[ur] &  & [0001]  }}}\,.
\end{align}
Reading the vertices of $\Gamma^Q$ in decreasing order of $p$, and in increasing order of $i$ for the same $p$, we obtain the reduced expression $\boldsymbol{i}_\circ=$ $(2,4,1,3,2,4,1,3,2,4,1,3,2,4,1,3)$ of the longest element in $[Q]$ \cite[Proposition 3.12]{KO23}. By \eqref{eq:AR-quiver-C4}, the exponents $\underline{\textbf{\textit{e}}}$ and $\underline{\textbf{\textit{e}}}'$ with $m(\underline{\textbf{\textit{e}}})=m$ and $m(\underline{\textbf{\textit{e}}}')=m'$ are given by
\[
 e_{[0010]}=e_{[0111]}=2,\quad e_{[2221]}=1,\qquad e'_{[0010]}=e'_{[1121]}=e'_{[1221]}=e'_{[0111]}=1
\]
with all the other entries zero, and the weight of $\underline{\textbf{\textit{e}}}$ and $\underline{\textbf{\textit{e}}}'$ is $2\al_1+4\al_2+6\al_3+3\al_4$.

\begin{cor}\label{cor:dual}
Let $\gfold$ be of type $\mathsf{C}_n$ with $n\ge4$, let $Q$ be a Dynkin quiver as in Theorem~\ref{thm:Cn}, and let $\underline{\textbf{\textit{e}}}$ and $\underline{\textbf{\textit{e}}}'$ be the exponents with $m(\underline{\textbf{\textit{e}}})=m_n$ and $m(\underline{\textbf{\textit{e}}}')=m_n'$. Then the weight of $\underline{\textbf{\textit{e}}}$ and $\underline{\textbf{\textit{e}}}'$ is $\sum_{k=0}^{4}\tau_Q^{k}(\al_n)$, and the coefficient of $\wt{G}_{[Q]}(\underline{\textbf{\textit{e}}}')$ in the expansion of $\wt{F}^{\mathrm{up}}_{[Q]}(\underline{\textbf{\textit{e}}})$ is $-q+q^{3}+3q^{5}+q^{7}$.
\end{cor}
\begin{proof}
The assertion on the coefficient follows from \eqref{eq:dualKL} and Theorem~\ref{thm:Cn}. Since $\wt{F}^{\mathrm{up}}_{[Q]}(\underline{\textbf{\textit{e}}})$ is homogeneous and this coefficient is non-zero, $\underline{\textbf{\textit{e}}}$ and $\underline{\textbf{\textit{e}}}'$ have the same weight. Since $\xi_{n-1}=6+\epsilon$ and $\xi_n=7+\epsilon$, we have $\phi_Q(n-1,6+\epsilon)=(\ga^Q_{n-1},0)$, $\phi_Q(n-1,\epsilon)=(\tau_Q^{3}(\ga^Q_{n-1}),0)$ and $\phi_Q(n,3+\epsilon)=(\tau_Q^{2}(\ga^Q_n),0)$, so that the weight of $\underline{\textbf{\textit{e}}}$ is $2\ga^Q_{n-1}+\tau_Q^{2}(\ga^Q_n)+2\tau_Q^{3}(\ga^Q_{n-1})$. Since $n$ is a source of $Q$, we have $\ga^Q_n=\al_n$. Since $\al_n=2\varpi_n-2\varpi_{n-1}$, we have
\[
 2\ga^Q_{n-1}=(1-\tau_Q)(2\varpi_n-\al_n)=2\ga^Q_n-\al_n+\tau_Q(\al_n)=\al_n+\tau_Q(\al_n).
\]
Hence the weight of $\underline{\textbf{\textit{e}}}$ is $\sum_{k=0}^{4}\tau_Q^{k}(\al_n)$.
\end{proof}

\begin{rem}\label{rem:gapdual}
The coefficient in Corollary~\ref{cor:dual} for $n=4$ can also be computed in the negative half $U_q^-(\gfold)$ of the quantized enveloping algebra from the images of the dual PBW monomials under the dual bar involution. Codes for the GAP package QuaGroup for this computation and for the polynomials $P_{k,l}$ of Table~\ref{tab:rec} are given in Appendix~\ref{app:gap}.
\end{rem}

\begin{cor}\label{cor:str}
Let $\gfold$ be of type $\mathsf{C}_n$ with $n\ge4$. Then the structure constants of the canonical basis of $\Kq(\gfold)$ do not all belong to $\Z_{\ge0}[q^{\pm1/2}]$, and neither do those of the dual canonical basis of the unipotent quantum coordinate algebra of type $\mathsf{C}_n$.
\end{cor}
\begin{proof}
The element $F_q(\ul{X_{i,p}})$ is bar-invariant and $\ul{X_{i,p}}$ is its only dominant monomial, so that $L_q(\ul{X_{i,p}})=F_q(\ul{X_{i,p}})=E_q(\ul{X_{i,p}})$ by \eqref{eq:E} and Theorem~\ref{thm:canonical}. Hence, by \eqref{eq:E}, we have
\[
 E_q(\ul{m_n})=q^{b}\,L_q(\ul{X_{n-1,\epsilon}})*L_q(\ul{X_{n-1,\epsilon}})*L_q(\ul{X_{n,3+\epsilon}})*L_q(\ul{X_{n-1,6+\epsilon}})*L_q(\ul{X_{n-1,6+\epsilon}})
\]
for some $b\in\frac12\Z$, where $b=2$ for $n=4$.
If $L_q(\ul{m_1})*L_q(\ul{m_2})\in\sum_{y}\Z_{\ge0}[q^{\pm1/2}]\,L_q(\ul{y})$ for all dominant monomials $m_1$ and $m_2$, then, by induction on the number of factors, $E_q(\ul{m_n})\in\sum_{y}\Z_{\ge0}[q^{\pm1/2}]\,L_q(\ul{y})$, so that $P_{m_n,m_n'}(q)\in\Z_{\ge0}[q^{\pm1/2}]$ by \eqref{eq:KL}, which contradicts Theorem~\ref{thm:Cn}. The same argument applies to the dual canonical basis of the unipotent quantum coordinate algebra of type $\mathsf{C}_n$ through Theorem~\ref{thm:JLO2} for a Dynkin quiver $Q$ as in Theorem~\ref{thm:Cn}, since a dual PBW monomial is a power of $q^{1/2}$ times a product of dual PBW vectors, and the dual PBW vectors belong to the dual canonical basis \cite[Section 2.1, Proposition]{Cal03b}.
\end{proof}

\begin{rem}\label{rem:strknown}
It is known that the structure constants of the dual canonical basis of the unipotent quantum coordinate algebra do not all belong to $\Z_{\ge0}[q^{\pm1/2}]$ in general (see \cite{Tsu12} for an example of type $\mathsf{G}_2$). By Corollary~\ref{cor:str}, we obtain new examples of type $\mathsf{C}_n$ with $n\ge4$.
\end{rem}

For simply-laced types, the polynomials $P_{m(\underline{\textbf{\textit{e}}}),m(\underline{\textbf{\textit{e}}}')}(q)$ in \eqref{eq:dualKL} belong to $\Z_{\ge0}[q]$, which follows by duality from the positivity of the canonical basis of $U_q^-(\gfold)$ with respect to the PBW basis \cite[Corollary 10.7]{Lus90} (see \cite[Theorem 4.17]{Kat14} for arbitrary reduced expressions). By Corollary~\ref{cor:dual}, this positivity fails for type $\mathsf{C}_n$ with $n\ge4$.

\begin{rem}\label{rem:sub}
Let $n\ge5$. The weight spaces of $\mc{A}_{\mathbb{A}}(\fn)$ of type $\mathsf{C}_n$ for the weights in $\sum_{i=n-3}^{n}\Z_{\ge0}\al_i$ form a subalgebra isomorphic to $\mc{A}_{\mathbb{A}}(\fn)$ of type $\mathsf{C}_4$. Under this isomorphism, the dual canonical basis of type $\mathsf{C}_4$ is the set of elements of the dual canonical basis of type $\mathsf{C}_n$ of these weights by \cite[14.2.3 and 14.4.2]{Lus93}, since the weight spaces of the negative halves of the two types for these weights coincide together with their integral forms, bar involutions and bilinear forms. Hence Corollary~\ref{cor:str} for the dual canonical basis also follows from the case $n=4$. However, this does not give Corollary~\ref{cor:dual}, since the weight of $\underline{\textbf{\textit{e}}}$ and $\underline{\textbf{\textit{e}}}'$ there is not one of these weights. Indeed, since $\mathsf{h}=2n\ge10$, the roots $\tau_Q^{k}(\al_n)$ for $0\le k\le4$ are five distinct long positive roots by \eqref{eq:window} and the definition of $\phi_Q$, while only four long positive roots belong to $\sum_{i=n-3}^{n}\Z_{\ge0}\al_i$.
\end{rem}

\subsection{Non-real elements and imaginary vectors}\label{ssec:imagvec}
\begin{prop}\label{prop:nonreal}
Let $\gfold$ be of type $\mathsf{C}_n$ with $n\ge4$, and let $m_n$ be as in Theorem~\ref{thm:Cn}. The element $L_q(\ul{m_n})$ is not real. More precisely, $L_q(\ul{m_n})^2\notin q^{\Z}L_q(\ul{m_n^{2}})$.
\end{prop}
\begin{proof}
Since the bar involution of $\mc{X}_q$ is an anti-involution, $L_q(\ul{m_n})^2$ is bar-invariant. Since $L_q(\ul{m_n})$ is $m_n$-pointed by Proposition~\ref{prop:pointed} and $\ul{m_n}*\ul{m_n}=\ul{m_n^2}$ by \eqref{eq:mult}, the coefficient of $\ul{m_n^2}$ in $L_q(\ul{m_n})^2$ is $1$, and hence it suffices to show that $L_q(\ul{m_n})^2\neq L_q(\ul{m_n^2})$.

We first let $n=4$, so that $m_4$ is the monomial $m$ of Theorem~\ref{thm:C4}, and let $m'$ be as in Theorem~\ref{thm:C4}. By \eqref{eq:LE}, we have $L_q(\ul{m^2})=E_q(\ul{m^2})+\sum_{y\prec_{\mathrm{N}}m^2}b_y(q)\,E_q(\ul{y})$ with $b_y(q)\in q\Z[q]$. Since $[E_q(\ul{y})]_{m'^2}=0$ unless $m'^2\preccurlyeq_{\mathrm{N}}y$ by Proposition~\ref{prop:pointed}, taking the coefficient of $\ul{m'^2}$, we have
\begin{equation}\label{eq:Lm2}
 [L_q(\ul{m^2})]_{m'^2}=[E_q(\ul{m^2})]_{m'^2}+\sum_{y\,;\,m'^2\preccurlyeq_{\mathrm{N}}y\prec_{\mathrm{N}}m^2}b_y(q)\,[E_q(\ul{y})]_{m'^2},
\end{equation}
where $[E_q(\ul{y})]_{m'^2}$ is given by \eqref{eq:tuples}. There are $61$ dominant monomials $y$ with $m'^2\preccurlyeq_{\mathrm{N}}y\preccurlyeq_{\mathrm{N}}m^2$. With the help of a computer, we have $[E_q(\ul{y})]_{m'^2}\in\Z[q]$ for all of them, and the constant term of $[E_q(\ul{m^2})]_{m'^2}$ is $1$. Hence $[L_q(\ul{m^2})]_{m'^2}\in1+q\Z[q]$ by \eqref{eq:Lm2}.

Let $\xi=(6,7,6,7)$. Since $L_q(\ul{m})\in\mf{K}_{q,\xi}(\gfold)$, we have $[L_q(\ul{m})^2]_{m'^2}=[(L_q(\ul{m})_{\le\xi})^2]_{m'^2}$ by Proposition~\ref{prop:trunc} and \eqref{eq:xtrunc}, where $L_q(\ul{m})_{\le\xi}$ is computed by Proposition~\ref{prop:alg} and \eqref{eq:Etrunc}, and has only $106$ monomials. The only pairs of monomials of $L_q(\ul{m})_{\le\xi}$ whose product is a scalar multiple of $\ul{m'^2}$ are $(\ul{m},\ul{\nu})$ and $(\ul{\nu},\ul{m})$ for $\nu=m'^2m^{-1}=X_{3,2}^{2}X_{3,4}^{2}X_{4,3}^{-1}$, where $\ul{m}$ and $\ul{\nu}$ have the coefficient $1$ and $\underline{\mathcal{N}}(m,\nu)=0$, so that $[L_q(\ul{m})^2]_{m'^2}=2$. Hence $L_q(\ul{m})^2\neq L_q(\ul{m^2})$.

Let $n\ge5$, where $\mathrm{res}_I(m_n)=m$ for $I=\{n-3,\dots,n\}$ as in the proof of Theorem~\ref{thm:Cn}. If $L_q(\ul{m_n})^2=L_q(\ul{m_n^{2}})$, then, applying the freezing operator $\mf{f}_{m_n^2}$, we obtain $L_q(\ul{m})^2=L_q(\ul{m^{2}})$ by Lemma~\ref{lem:prod} and Theorem~\ref{thm:freezing} (3), which contradicts the case $n=4$.
\end{proof}

\begin{rem}\label{rem:nonrealgap}
Let $\gfold$ be of type $\mathsf{C}_4$, let $m$ and $m'$ be as in Theorem~\ref{thm:C4}, and let $L_q(\ul{m})^2=\sum_{y}a_y(q)\,E_q(\ul{y})$ be the expansion with respect to the standard basis. With the help of a computer, we have
\[
 a_{m'^2}(q)=1+q^{2}+q^{4}+q^{6}+q^{8}+q^{10}-q^{12}-q^{18}.
\]
By Theorem~\ref{thm:JLO2}, this is the coefficient of $\wt{F}^{\mathrm{up}}_{[Q]}(2\underline{\textbf{\textit{e}}}')$ in the expansion of $\wt{G}_{[Q]}(\underline{\textbf{\textit{e}}})^2$ for $\underline{\textbf{\textit{e}}}$ and $\underline{\textbf{\textit{e}}}'$ as in Corollary~\ref{cor:dual} with $n=4$, and it is verified independently in $U_q^-(\gfold)$ by Code~\ref{lst:gapR} in Appendix~\ref{app:gap}.
\end{rem}

\begin{table}[!b]
\footnotesize\setlength{\tabcolsep}{3pt}\binoppenalty=10000 \relpenalty=10000
\begin{tabular*}{\textwidth}{@{\extracolsep{\fill}}lllp{0.19\textwidth}p{0.37\textwidth}@{}}
\toprule
type & $\underline{\textbf{\textit{e}}}$ & $m$ & $y$ & $(m',\,P_{m,m'}(q))$\\
\midrule
$\mathsf{G}_2$ & $(1,0,0,0,1,0)$ & $1_{0}\,1_{4}$ & \raggedright $1_{0}\,1_{2}\,1_{4}$ & \raggedright $(1_{2},\ q^{2})$\tabularnewline
 & $(1,0,0,0,1,1)$ & $2_{-1}\,1_{0}\,1_{4}$ & \raggedright $2_{-1}^{2}\,1_{0}\,1_{2}\,1_{4}$ & \raggedright $(2_{-1}\,1_{2},\ q^{2})$,\ \ $(1_{0}^{2},\ q^{5})$\tabularnewline
 & $(1,0,0,0,1,2)$ & $2_{-1}^{2}\,1_{0}\,1_{4}$ & \raggedright $2_{-1}^{4}\,1_{0}\,1_{2}\,1_{4}$ & \raggedright $(2_{-1}^{2}\,1_{2},\ q^{2})$,\ \ $(2_{-1}\,1_{0}^{2},\ q^{8})$\tabularnewline
 & $(1,0,0,0,1,3)$ & $2_{-1}^{3}\,1_{0}\,1_{4}$ & \raggedright $2_{-1}^{6}\,1_{0}\,1_{2}\,1_{4}$ & \raggedright $(2_{-1}^{3}\,1_{2},\ q^{2})$,\ \ $(2_{-1}^{2}\,1_{0}^{2},\ q^{11})$\tabularnewline
 & $(1,0,0,0,1,4)$ & $2_{-1}^{4}\,1_{0}\,1_{4}$ & \raggedright $2_{-1}^{8}\,1_{0}\,1_{2}\,1_{4}$ & \raggedright $(2_{-1}^{4}\,1_{2},\ q^{2})$,\ \ $(2_{-1}^{3}\,1_{0}^{2},\ q^{14})$\tabularnewline
 & $(2,0,0,0,2,0)$ & $1_{0}^{2}\,1_{4}^{2}$ & \raggedright $1_{0}^{2}\,1_{2}^{2}\,1_{4}^{2}$,\ \ $1_{0}^{3}\,1_{2}\,1_{4}^{3}$ & \raggedright $(1_{0}\,1_{2}\,1_{4},\ 2q^{2}+q^{4})$,\ \ $(1_{0}\,2_{3},\ q^{3}+q^{5})$,\ \ $(2_{1}\,1_{4},\ q^{3}+q^{5})$,\ \ $(1_{2}^{2},\ q^{8})$\tabularnewline
 & $(2,0,0,0,2,1)$ & $2_{-1}\,1_{0}^{2}\,1_{4}^{2}$ & \raggedright $2_{-1}^{2}\,1_{0}^{2}\,1_{2}^{2}\,1_{4}^{2}$,\ \ $2_{-1}^{2}\,1_{0}^{3}\,1_{2}\,1_{4}^{3}$ & \raggedright $(2_{-1}\,1_{0}\,1_{2}\,1_{4},\ 2q^{2}+q^{4})$,\ \ $(2_{-1}\,1_{0}\,2_{3},\ q^{3}+q^{5})$,\ \ $(2_{-1}\,2_{1}\,1_{4},\ q^{3}+q^{5})$,\ \ $(1_{0}^{3}\,1_{4},\ q^{6}+q^{8})$,\ \ $(2_{-1}\,1_{2}^{2},\ q^{8})$,\ \ $(1_{0}^{2}\,1_{2},\ q^{6}+q^{8}+q^{10}+q^{12})$,\ \ $(1_{0}\,2_{1},\ q^{14})$\tabularnewline
 & $(0,1,0,0,0,1)$ & $2_{-1}\,2_{3}$ & \raggedright $2_{-1}\,2_{1}\,2_{3}$ & \raggedright $(1_{0}\,1_{2},\ q+q^{3}+q^{5})$,\ \ $(2_{1},\ q^{6})$\tabularnewline
 & $(1,1,0,0,0,1)$ & $2_{-1}\,2_{3}\,1_{4}$ & \raggedright $2_{-1}\,2_{1}\,2_{3}\,1_{4}^{2}$ & \raggedright $(1_{0}\,1_{2}\,1_{4},\ q+q^{3}+q^{5})$,\ \ $(1_{0}\,2_{3},\ q^{2}+q^{4}+q^{6})$,\ \ $(2_{1}\,1_{4},\ q^{6})$,\ \ $(1_{2}^{2},\ q^{9})$\tabularnewline
 & $(2,1,0,0,0,1)$ & $2_{-1}\,2_{3}\,1_{4}^{2}$ & \raggedright $2_{-1}\,2_{1}\,2_{3}\,1_{4}^{4}$ & \raggedright $(1_{0}\,1_{2}\,1_{4}^{2},\ q+q^{3}+q^{5})$,\ \ $(1_{0}\,2_{3}\,1_{4},\ q^{3}+q^{5}+q^{7})$,\ \ $(2_{1}\,1_{4}^{2},\ q^{6})$,\ \ $(1_{2}^{2}\,1_{4},\ q^{8}+q^{10})$,\ \ $(1_{2}\,2_{3},\ q^{12})$\tabularnewline
\midrule
$\mathsf{B}_3$ & $(0,1,0,0,0,0,0,1,0)$ & $2_{3}\,2_{7}$ & \raggedright $2_{3}\,2_{5}\,2_{7}$ & \raggedright $(1_{4}\,1_{6},\ q^{2})$,\ \ $(3_{4}\,3_{6},\ q+q^{3})$,\ \ $(2_{5},\ q^{4})$\tabularnewline
\midrule
$\mathsf{C}_3$ & $(0,1,0,0,0,0,0,1,0)$ & $2_{3}\,2_{7}$ & \raggedright $2_{3}\,2_{5}\,2_{7}$ & \raggedright $(1_{4}\,1_{6},\ q)$,\ \ $(2_{5},\ q^{2})$\tabularnewline
\bottomrule
\end{tabular*}
\caption{The imaginary vectors of types $\mathsf{G}_2$, $\mathsf{B}_3$ and $\mathsf{C}_3$ in \cite{Le03}, with the monomials $y$ and the pairs $(m',P_{m,m'}(q))$ of Proposition~\ref{prop:imag}.}\label{tab:imag}
\end{table}

By Proposition~\ref{prop:nonreal}, we obtain an imaginary vector in the dual canonical basis. Let $\gfold$, $Q$ and $\underline{\textbf{\textit{e}}}$ be as in Corollary~\ref{cor:dual}. By Theorem~\ref{thm:JLO2}, the isomorphism $\Psi_Q$ sends $\wt{G}_{[Q]}(\underline{\textbf{\textit{e}}})$ and $\wt{G}_{[Q]}(2\underline{\textbf{\textit{e}}})$ to $L_q(\ul{m_n})$ and $L_q(\ul{m_n^2})$, respectively. Since the coefficient of $\ul{m_n^2}$ is $1$ in both $L_q(\ul{m_n})^2$ and $L_q(\ul{m_n^2})$, it follows from the proof of Proposition~\ref{prop:nonreal} that $L_q(\ul{m_n})^2\notin q^{\frac12\Z}L_q(\ul{m_n^2})$. Hence the element of the dual canonical basis which differs from $\wt{G}_{[Q]}(\underline{\textbf{\textit{e}}})$ by a power of $q^{1/2}$ is an imaginary vector in the sense of Leclerc \cite{Le03}, that is, its square does not belong to the dual canonical basis up to a power of $q$. In \cite{Le03}, he obtained imaginary vectors of type $\mathsf{C}_n$ for $n\ge3$.

Imaginary vectors also exist in smaller ranks. Let $\gfold$ be of type $\mathsf{G}_2$, $\mathsf{B}_3$ or $\mathsf{C}_3$. In \cite[Sections~\mbox{2.3--2.5} and~3.3]{Le03}, imaginary vectors of the dual canonical basis are given by their exponents $\underline{\textbf{\textit{e}}}$ along the convex order of a fixed reduced expression of the longest element of the Weyl group. The numbering of the nodes there is the same as ours for $\mathsf{G}_2$ and the reverse of ours for $\mathsf{B}_3$ and $\mathsf{C}_3$. After this renumbering, these reduced expressions belong to $[Q]$ for $\xi=(4,3)$ in type $\mathsf{G}_2$ and for $\xi=(6,7,8)$ in types $\mathsf{B}_3$ and $\mathsf{C}_3$. Hence, by Theorem~\ref{thm:JLO2}, the imaginary vector with the exponent $\underline{\textbf{\textit{e}}}$ corresponds to $L_q(\ul{m(\underline{\textbf{\textit{e}}})})$ up to a power of $q^{1/2}$. The exponents $\underline{\textbf{\textit{e}}}$ of these imaginary vectors and the monomials $m=m(\underline{\textbf{\textit{e}}})$ are given in Table~\ref{tab:imag}, where the monomials are written in the notation of Section~\ref{ssec:fund}.

\begin{prop}\label{prop:imag}
Let $\gfold$, $\underline{\textbf{\textit{e}}}$ and $m=m(\underline{\textbf{\textit{e}}})$ be as in a row of Table~\ref{tab:imag}.
\begin{enumerate}[label=\textup{(\arabic*)}]
\item We have
\[
 L_q(\ul{m})^2=L_q(\ul{m^2})+\sum_{y}L_q(\ul{y}),
\]
where $y$ runs over the monomials in the fourth column of the row. In particular, $L_q(\ul{m})$ is not real.
\item For a dominant monomial $m'\prec_{\mathrm{N}}m$, we have $P_{m,m'}(q)\neq0$ if and only if $m'$ occurs in the last column of the row, where the pairs $(m',P_{m,m'}(q))$ are given. In particular, $P_{m,m'}(q)\in q\Z_{\ge0}[q]$ for every dominant monomial $m'\prec_{\mathrm{N}}m$.
\end{enumerate}
\end{prop}
\begin{proof}
Let $Q=(\triangle,\xi)$ with $\xi$ as above. Since $m$ and $m^2$ belong to $\mc{M}^Q_+$, every dominant monomial $y$ with $y\preccurlyeq_{\mathrm{N}}m$ or $y\preccurlyeq_{\mathrm{N}}m^2$ belongs to $\mc{M}^Q_+$ by \cite[Lemma~6.1]{JLO1}. Let $y\in\mc{M}^Q_+$, let $X_{i_1,k_1},\dots,X_{i_r,k_r}$ be the factors of $y$, and let $b$ be as in \eqref{eq:E}. By \eqref{eq:Etrunc} and \eqref{eq:xtrunc}, as in the proof of Proposition~\ref{prop:alg} (1), the coefficient of $\ul{y'}$ in $E_q(\ul{y})$ for $y'\in\mc{M}^Q_+$ is
\begin{equation}\label{eq:tuplesxi}
 \sum_{(\nu_1,\dots,\nu_r)}q^{\,b+\frac12\sum_{1\le s<s'\le r}\underline{\mathcal{N}}(\nu_s,\nu_{s'})}\,c_1\cdots c_r,
\end{equation}
where the sum is over the tuples of terms $c_s\,\ul{\nu_s}$ of $F_q(\ul{X_{i_s,k_s}})_{\le\xi}$ for $1\le s\le r$ with $\nu_1\cdots\nu_r=y'$. The elements $F_q(\ul{X_{i,p}})$ for $(i,p)\in\Gamma^Q_0$ are computed by the $q$-algorithm (see \eqref{eq:sj and s}), and their formulas for types $\mathsf{G}_2$, $\mathsf{B}_3$ and $\mathsf{C}_3$ are all given in \cite[Examples 5.16, 5.24 and 5.25, and Appendix A.1]{JLO1}\footnote{We remark that the coefficient of $\wt{X}_{1,2}*\wt{X}_{2,3}*\wt{X}_{1,4}^{-1}*\wt{X}_{3,4}^{-1}$ in \cite[(A.1)]{JLO1} should be corrected to $1+q^{2}$. For \cite[Example 5.16]{JLO1}, see footnote~\ref{fn:G2}.} up to shift of spectral parameters.
\medskip

We first compute the polynomials $P_{m,m'}(q)$ in (2), since they are used to compute the expansion in (1). We remark that both the truncation and the characterization of $L_q(\ul{m})$ in Theorem~\ref{thm:canonical} are crucial in the computation below. By the truncation, only a few monomials of $F_q(\ul{X_{i,p}})$ are necessary to compute $P_{m,m'}(q)$, and, by Theorem~\ref{thm:canonical}, the expansion in (1) is obtained from the coefficients of $L_q(\ul{m})^2$ with respect to the standard basis.
\medskip

(2) By Proposition~\ref{prop:alg} (2), the polynomials $P_{m,m'}(q)$ are obtained from the coefficients \eqref{eq:tuplesxi}. For instance, let $\gfold$ be of type $\mathsf{G}_2$ and let $m=X_{1,0}X_{1,4}$, where $B_{1,p}=X_{1,p-1}X_{1,p+1}X_{2,p}^{-1}$ and $B_{2,p}=X_{2,p-1}X_{2,p+1}X_{1,p}^{-3}$ by \eqref{eq:B}. Let $y'=m\prod B_{i,p}^{-a_{i,p}}$ be a dominant monomial with $y'\prec_{\mathrm{N}}m$. Since $y'$ is dominant, the variables with the largest and with the smallest spectral parameters in the product $\prod B_{i,p}^{-a_{i,p}}$, whose exponents are negative by \eqref{eq:B}, are $X_{1,4}^{-1}$ and $X_{1,0}^{-1}$, respectively. Hence $y'=m\,B_{1,1}^{-1}B_{2,2}^{-a}B_{1,3}^{-1}=X_{2,1}^{1-a}X_{1,2}^{3a-2}X_{2,3}^{1-a}$ for some $a\ge0$, so that $a=1$ and $y'=X_{1,2}$. Since $\widetilde{\underline{\mathsf{R}}}_{1,1}(t)=(t+2t^{3}+t^{5})/(1+t^{6})$, we have $\underline{\mathcal{N}}(1,0;1,2)=\widetilde{\mathsf{r}}_{1,1}(3)-\widetilde{\mathsf{r}}_{1,1}(1)=1$ and $\underline{\mathcal{N}}(1,0;1,4)=\widetilde{\mathsf{r}}_{1,1}(5)-\widetilde{\mathsf{r}}_{1,1}(3)=-1$, so that $b=\frac12$. In this case, we have
\[
\begin{gathered}
 F_q(\ul{X_{1,0}})_{\le\xi}=\ul{X_{1,0}}+\ul{X_{2,1}X_{1,2}^{-1}}+\ul{X_{1,2}^{2}X_{2,3}^{-1}}+(q^{-1}+q)\,\ul{X_{1,2}X_{1,4}^{-1}}+\ul{X_{2,3}X_{1,4}^{-2}},\\
 F_q(\ul{X_{1,2}})_{\le\xi}=\ul{X_{1,2}}+\ul{X_{2,3}X_{1,4}^{-1}},\qquad F_q(\ul{X_{1,4}})_{\le\xi}=\ul{X_{1,4}},
\end{gathered}
\]
so that the only tuple $(\nu_1,\nu_2)$ with $\nu_1\nu_2=X_{1,2}$ is given by the terms $(q^{-1}+q)\,\ul{X_{1,2}X_{1,4}^{-1}}$ of $F_q(\ul{X_{1,0}})_{\le\xi}$ and $\ul{X_{1,4}}$ of $F_q(\ul{X_{1,4}})_{\le\xi}$, where $\underline{\mathcal{N}}(\nu_1,\nu_2)=\underline{\mathcal{N}}(1,2;1,4)=1$. Hence the coefficient of $\ul{X_{1,2}}$ in $E_q(\ul{m})$ is $q\,(q^{-1}+q)=1+q^{2}$, so that $P_{m,X_{1,2}}(q)=q^{2}$ and
\begin{equation}\label{eq:LG2}
 L_q(\ul{m})_{\le\xi}=E_q(\ul{m})_{\le\xi}-q^{2}F_q(\ul{X_{1,2}})_{\le\xi}=\ul{X_{1,0}X_{1,4}}+\ul{X_{1,2}}+\ul{X_{2,1}X_{1,2}^{-1}X_{1,4}}+\ul{X_{1,2}^{2}X_{2,3}^{-1}X_{1,4}}.
\end{equation}
The pairs $(m',P_{m,m'}(q))$ of the other rows of Table~\ref{tab:imag} are obtained in the same way.
\medskip

(1) As in the proof of Proposition~\ref{prop:nonreal}, $L_q(\ul{m})^2$ is a bar-invariant element of $\mf{K}_{q,Q}$ in which the coefficient of $\ul{m^2}$ is $1$. Hence $L_q(\ul{m})^2-\sum_{y}L_q(\ul{y})$ is also bar-invariant, where $y$ runs over the monomials in the fourth column of the row. By Theorem~\ref{thm:canonical}, it suffices to show that
\begin{equation}\label{eq:sqE}
 L_q(\ul{m})^2-\sum_{y}L_q(\ul{y})-E_q(\ul{m^2})\in\sum_{y'\prec_{\mathrm{N}}m^2}q\Z[q]\,E_q(\ul{y'}).
\end{equation}
For instance, let $m=X_{1,0}X_{1,4}$ in type $\mathsf{G}_2$, where $y=X_{1,0}X_{1,2}X_{1,4}$.

\smallskip
\textit{Step 1.} We first compute the relations among the elements $F_q(\ul{X_{1,0}})$, $F_q(\ul{X_{1,2}})$ and $F_q(\ul{X_{1,4}})$. By \eqref{eq:LG2} and Proposition~\ref{prop:trunc}, we have
\[
 L_q(\ul{m})=E_q(\ul{m})-q^{2}F_q(\ul{X_{1,2}}).
\]
Since $L_q(\ul{m})$ and $F_q(\ul{X_{1,2}})$ are bar-invariant, we have $\ol{E_q(\ul{m})}=E_q(\ul{m})+(q^{-2}-q^{2})F_q(\ul{X_{1,2}})$. On the other hand, we have $E_q(\ul{m})=q^{\frac12}F_q(\ul{X_{1,0}})*F_q(\ul{X_{1,4}})$ by \eqref{eq:E}, so that $\ol{E_q(\ul{m})}=q^{-\frac12}F_q(\ul{X_{1,4}})*F_q(\ul{X_{1,0}})$, since the bar involution is an anti-involution. Hence we obtain
\begin{equation}\label{eq:relG2}
 F_q(\ul{X_{1,4}})*F_q(\ul{X_{1,0}})=q\,F_q(\ul{X_{1,0}})*F_q(\ul{X_{1,4}})+(q^{-\frac32}-q^{\frac52})\,F_q(\ul{X_{1,2}}).
\end{equation}
In a similar manner, we have $L_q(\ul{X_{1,2}X_{1,4}})=E_q(\ul{X_{1,2}X_{1,4}})-q\,F_q(\ul{X_{2,3}})$ and $L_q(\ul{X_{1,0}X_{1,2}})=E_q(\ul{X_{1,0}X_{1,2}})-q\,F_q(\ul{X_{2,1}})$ as in (2), and hence
\[
\begin{aligned}
 F_q(\ul{X_{1,4}})*F_q(\ul{X_{1,2}})&=q^{-1}F_q(\ul{X_{1,2}})*F_q(\ul{X_{1,4}})+(q^{-\frac32}-q^{\frac12})\,F_q(\ul{X_{2,3}}),\\
 F_q(\ul{X_{1,2}})*F_q(\ul{X_{1,0}})&=q^{-1}F_q(\ul{X_{1,0}})*F_q(\ul{X_{1,2}})+(q^{-\frac32}-q^{\frac12})\,F_q(\ul{X_{2,1}}).
\end{aligned}
\]

\smallskip
\textit{Step 2.} We compute the coefficients of $L_q(\ul{m})^2$ with respect to the standard basis. By \eqref{eq:E}, we have
\[
 E_q(\ul{m^2})=q^{2}F_q(\ul{X_{1,0}})^2*F_q(\ul{X_{1,4}})^2,\qquad
 E_q(\ul{y})=q^{-\frac12}F_q(\ul{X_{1,0}})*F_q(\ul{X_{1,2}})*F_q(\ul{X_{1,4}}).
\]
By \eqref{eq:relG2}, we have
\[
\begin{aligned}
 E_q(\ul{m})^2&=q\,F_q(\ul{X_{1,0}})*\big(F_q(\ul{X_{1,4}})*F_q(\ul{X_{1,0}})\big)*F_q(\ul{X_{1,4}})\\
 &=q^{2}F_q(\ul{X_{1,0}})^2*F_q(\ul{X_{1,4}})^2+(q^{-\frac12}-q^{\frac72})\,F_q(\ul{X_{1,0}})*F_q(\ul{X_{1,2}})*F_q(\ul{X_{1,4}})\\
 &=E_q(\ul{m^2})+(1-q^{4})\,E_q(\ul{y}).
\end{aligned}
\]
In a similar manner, by the other relations in Step 1, we have
\[
\begin{aligned}
 E_q(\ul{m})*F_q(\ul{X_{1,2}})&=E_q(\ul{y})+(q^{-1}-q)\,E_q(\ul{X_{1,0}X_{2,3}}),\\
 F_q(\ul{X_{1,2}})*E_q(\ul{m})&=E_q(\ul{y})+(q^{-1}-q)\,E_q(\ul{X_{2,1}X_{1,4}}),
\end{aligned}
\]
where $E_q(\ul{X_{1,0}X_{2,3}})=F_q(\ul{X_{1,0}})*F_q(\ul{X_{2,3}})$ and $E_q(\ul{X_{2,1}X_{1,4}})=F_q(\ul{X_{2,1}})*F_q(\ul{X_{1,4}})$, since $\underline{\mathcal{N}}(1,0;2,3)=\underline{\mathcal{N}}(2,1;1,4)=0$. Since $F_q(\ul{X_{1,2}})^2=E_q(\ul{X_{1,2}^{2}})$, we obtain
\[
\begin{aligned}
 L_q(\ul{m})^2&=E_q(\ul{m})^2-q^{2}\big(E_q(\ul{m})*F_q(\ul{X_{1,2}})+F_q(\ul{X_{1,2}})*E_q(\ul{m})\big)+q^{4}F_q(\ul{X_{1,2}})^2\\
 &=E_q(\ul{m^2})+(1-2q^{2}-q^{4})\,E_q(\ul{y})\\
 &\qquad-(q-q^{3})\big(E_q(\ul{X_{1,0}X_{2,3}})+E_q(\ul{X_{2,1}X_{1,4}})\big)+q^{4}E_q(\ul{X_{1,2}^{2}}).
\end{aligned}
\]

\smallskip
\textit{Step 3.} In the above expansion, the coefficient of $E_q(\ul{y})$ has constant term $1$, and the coefficients of the other elements different from $E_q(\ul{m^2})$ belong to $q\Z[q]$. Since $L_q(\ul{y})-E_q(\ul{y})\in\sum_{y'\prec_{\mathrm{N}}y}q\Z[q]\,E_q(\ul{y'})$ by \eqref{eq:LE} and $y\prec_{\mathrm{N}}m^2$, we obtain \eqref{eq:sqE}. Hence $L_q(\ul{m})^2=L_q(\ul{m^2})+L_q(\ul{X_{1,0}X_{1,2}X_{1,4}})$ by Theorem~\ref{thm:canonical}.

\smallskip
The other cases of Table~\ref{tab:imag} are computed in a similar manner, with the help of a computer in some cases. They may also be calculated by the GAP codes in Appendix~\ref{app:gap}.\footnote{For (1), we replace the type, the reduced expression and $\underline{\textbf{\textit{e}}}$ in Code~\ref{lst:gapR} by those of each case, and compute the coefficients of all the elements $F^{\mathrm{up}}(f)$ in Step 5 instead of that of $F^{\mathrm{up}}(2\underline{\textbf{\textit{e}}}')$.}
\end{proof}

\begin{rem}\label{rem:imag}
For the imaginary vectors in the first row of type $\mathsf{G}_2$ and in the rows of types $\mathsf{B}_3$ and $\mathsf{C}_3$ of Table~\ref{tab:imag}, the expansions of their squares given by Leclerc become the expansions in Proposition~\ref{prop:imag} (1). For every row of Table~\ref{tab:imag}, the polynomials $P_{m,m'}(q)$ belong to $q\Z_{\ge0}[q]$, and so do the polynomials $P_{y,m'}(q)$ for $y=m^2$ and for the monomials $y$ in the fourth column. Hence the fact that $L_q(\ul{m})$ is not real does not imply that $P_{m,m'}(q)$ has a negative coefficient. Note that the polynomials in \eqref{eq:dualKL} also belong to $q\Z_{\ge0}[q]$ for every Dynkin quiver $Q$ and for the weights of the examples of non-positive structure constants of the canonical basis of $U_q^-(\gfold)$ of types $\mathsf{B}_4$, $\mathsf{C}_3$ and $\mathsf{G}_2$ in \cite{Tsu10}. The same holds for the weight $6\al_1+3\al_2$ of the example of a non-positive structure constant of the dual canonical basis of type $\mathsf{G}_2$ in \cite{Tsu12}.%
\end{rem}

\section{More examples in other types}\label{sec:other}

\looseness=-1 For each of the types $\mathsf{B}_3$, $\mathsf{B}_4$, $\mathsf{C}_2$, $\mathsf{C}_3$, $\mathsf{F}_4$ and $\mathsf{G}_2$, a pair of dominant monomials $m'\prec_{\mathrm{N}}m$ such that $P_{m,m'}(q)$ has a negative coefficient is given in Table~\ref{tab:other}, together with the number $N+1$ of dominant monomials $y$ with $m'\preccurlyeq_{\mathrm{N}}y\preccurlyeq_{\mathrm{N}}m$. These pairs were found by extensive computer calculations. For each type, the pair has the smallest number $N+1$ among the pairs known to~us.

\begin{theorem}\label{thm:all}
Let $\gfold$ be of non-simply-laced type.
\begin{enumerate}[label=\textup{(\arabic*)}]
\item There exist $m,m'\in\mc{M}_+$ with $m'\prec_{\mathrm{N}}m$ such that $P_{m,m'}(q)$ has a negative coefficient, and the structure constants of the canonical basis of $\Kq(\gfold)$ do not all belong to $\Z_{\ge0}[q^{\pm1/2}]$.
\item If $\gfold$ is of type $\mathsf{B}_n$ $(n\ge5)$, $\mathsf{C}_n$ $(n\ge4)$ or $\mathsf{F}_4$, then there exist a Dynkin quiver $Q$ and $m,m'\in\mc{M}^Q_+$ as in \textup{(1)}. In particular, some polynomial $P_{m(\underline{\textbf{\textit{e}}}),m(\underline{\textbf{\textit{e}}}')}(q)$ in \eqref{eq:dualKL} has a negative coefficient, and the structure constants of the dual canonical basis of the unipotent quantum coordinate algebra of type $\gfold$ do not all belong to $\Z_{\ge0}[q^{\pm1/2}]$.
\end{enumerate}
\end{theorem}
\begin{proof}
(1) For type $\mathsf{G}_2$, such a pair is given in Table~\ref{tab:other}. The Dynkin diagram of type $\mathsf{C}_2$ is that of type $\mathsf{B}_n$ $(n\ge2)$ on the nodes $n,n-1$, that of type $\mathsf{C}_n$ $(n\ge2)$ on the nodes $n-1,n$, and that of type $\mathsf{F}_4$ on the nodes $3,2$ with the same symmetrizers, where the nodes $1,2$ of type $\mathsf{C}_2$ correspond to the given nodes in this order. Hence, by Corollary~\ref{cor:freezing}, we obtain from the pair of type $\mathsf{C}_2$ in Table~\ref{tab:other} a pair of each of these types with the same polynomial. The assertion on the structure constants follows from the argument in the proof of Corollary~\ref{cor:str}.

(2) For type $\mathsf{C}_n$ with $n\ge4$, the assertion follows from Theorem~\ref{thm:Cn}, and the monomials $m$ and $m'$ of type $\mathsf{F}_4$ in Table~\ref{tab:other} belong to $\mc{M}^Q_+$ for $\xi=(8,9,8,7)$. Suppose that $\gfold$ is of type $\mathsf{B}_n$ with $n\ge5$. The Dynkin diagram of type $\mathsf{B}_3$ is that of $\gfold$ on the nodes $n-2,n-1,n$ with the same symmetrizers. By Corollary~\ref{cor:freezing}, we obtain from the pair of type $\mathsf{B}_3$ in Table~\ref{tab:other} a pair $(m,m')$ of $\gfold$ with the same polynomial, where
\[
 m=X_{n-2,4+\epsilon}X_{n-2,6+\epsilon}X_{n-1,1+\epsilon}X_{n-1,5+\epsilon}X_{n-1,9+\epsilon}
\]
and $\epsilon\in\{0,1\}$ with $\epsilon\equiv n-1\pmod2$. Since $\mathsf{h}=2n\ge10$, we have $m\in\mc{M}^Q_+$ by \eqref{eq:window} for a Dynkin quiver $Q$ with $\xi_{n-2}=8+\epsilon$ and $\xi_{n-1}=9+\epsilon$, and hence $m'\in\mc{M}^Q_+$ by \cite[Lemma~6.1]{JLO1}. The other assertions follow from \eqref{eq:dualKL} and the argument in the proof of Corollary~\ref{cor:str}.
\end{proof}

\begin{rem}\label{rem:KR}
We note that $P_{m,m'}(q)$ may have a negative coefficient even if $L_q(\ul{m})$ is a KR-polynomial, that is, $m=X_{i,p}X_{i,p+2}\cdots X_{i,s}$ for some $i\in I$ and $p\le s$, where $L_q(\ul{m})=F_q(\ul{m})$ \cite[Theorem 1.1]{Qin24} is real by Proposition~\ref{prop:clusterreal} below. For example, if $\gfold$ is of type $\mathsf{F}_4$, then we have $P_{m,m'}(q)=-q^{6}+2q^{8}+q^{10}$ for $m=X_{1,2}X_{1,4}X_{1,6}X_{1,8}X_{1,10}$ and $m'=X_{3,4}X_{3,6}X_{3,8}$ (see Code~\ref{lst:gapM} in Appendix~\ref{app:gap}).
On the other hand, let $\gfold$ be of type $\mathsf{B}_2\cong\mathsf{C}_2$, and let $Q$ be a Dynkin quiver of type $\mathsf{C}_2$. In this type, the canonical basis of $U_q^-(\gfold)$ was expressed explicitly in terms of the PBW bases by Xi \cite{Xi99}, who showed that all the coefficients belong to $\Z_{\ge0}[v^{-1}]$. There, the type is denoted by $\mathsf{B}_2$ and the generator $e_1$ corresponds to the short simple root, so that the numbering agrees with ours for type $\mathsf{C}_2$, where $(d_1,d_2)=(1,2)$, and the parameter $v$ corresponds to $q^{-1}$. Hence $P_{m(\underline{\textbf{\textit{e}}}),m(\underline{\textbf{\textit{e}}}')}(q)\in q\Z_{\ge0}[q]$ for all $m(\underline{\textbf{\textit{e}}}),m(\underline{\textbf{\textit{e}}}')\in\mc{M}^Q_+$ with $m(\underline{\textbf{\textit{e}}}')\prec_{\mathrm{N}}m(\underline{\textbf{\textit{e}}})$.
We have not found an example for which $P_{m,m'}(q)$ has a negative coefficient in heart subrings for types $\mathsf{B}_3$, $\mathsf{B}_4$, $\mathsf{C}_3$ and $\mathsf{G}_2$, although negative coefficients occur outside heart subrings (Table~\ref{tab:other}).
\end{rem}

\begin{table}[!htbp]
\centering\small\setlength{\tabcolsep}{5pt}
\begin{tabular*}{\textwidth}{@{\extracolsep{\fill}}llll@{}}
\toprule
type & $m$ & $m'$ & $N+1$\\
\midrule
$\mathsf{B}_{3}$ & $X_{2,1}X_{1,4}X_{2,5}X_{1,6}X_{2,9}$ & $X_{3,2}X_{3,4}X_{3,6}X_{3,8}$ & $12$\\ & \multicolumn{3}{l@{}}{$P_{m,m'}(q)=-q^{2} + 4q^{4} + 3q^{6} + 2q^{8} + q^{10}$}\\\addlinespace
$\mathsf{B}_{4}$ & $X_{3,0}X_{2,3}X_{3,4}X_{2,5}X_{3,8}$ & $X_{4,1}X_{1,2}X_{4,3}X_{1,4}X_{4,5}X_{1,6}X_{4,7}$ & $12$\\ & \multicolumn{3}{l@{}}{$P_{m,m'}(q)=-q^{2} + 4q^{4} + 3q^{6} + 2q^{8} + q^{10}$}\\\addlinespace
$\mathsf{C}_{2}$ & $X_{1,0}^{2}X_{2,3}^{2}X_{2,5}X_{2,7}^{2}X_{1,10}^{2}$ & $X_{1,0}X_{1,2}X_{1,4}X_{1,6}X_{1,8}X_{1,10}$ & $16$\\ & \multicolumn{3}{l@{}}{$P_{m,m'}(q)=-q + q^{3} + 3q^{5} + 5q^{7} + 7q^{9} + 5q^{11} + 3q^{13} + q^{15}$}\\\addlinespace
$\mathsf{C}_{3}$ & $X_{2,1}^{2}X_{3,4}X_{3,6}^{2}X_{2,9}^{2}$ & $X_{2,1}X_{2,3}X_{2,5}X_{2,7}X_{1,8}X_{2,9}$ & $10$\\ & \multicolumn{3}{l@{}}{$P_{m,m'}(q)=-q + q^{3} + 3q^{5} + 3q^{7} + 3q^{9} + q^{11}$}\\\addlinespace
$\mathsf{F}_{4}$ & $X_{2,3}X_{1,6}X_{2,9}$ & $X_{3,4}X_{3,6}X_{3,8}$ & $5$\\ & \multicolumn{3}{l@{}}{$P_{m,m'}(q)=-q^{2} + 2q^{4} + q^{6}$}\\\addlinespace
$\mathsf{G}_{2}$ & $X_{2,1}X_{2,5}^{2}X_{2,7}X_{1,10}^{3}$ & $X_{1,2}X_{1,4}X_{1,6}^{2}X_{1,8}X_{1,10}^{2}$ & $8$\\ & \multicolumn{3}{l@{}}{$P_{m,m'}(q)=-q + q^{3} + 3q^{5} + 5q^{7} + 5q^{9} + 5q^{11} + 5q^{13} + 3q^{15} + q^{17}$}\\\addlinespace
\bottomrule
\end{tabular*}
\caption{Pairs $m'\prec_{\mathrm{N}}m$ with a negative coefficient in $P_{m,m'}(q)$ in the other types, where $z_0=m,z_1,\dots,z_N=m'$ are the dominant monomials $y$ with $m'\preccurlyeq_{\mathrm{N}}y\preccurlyeq_{\mathrm{N}}m$ (Section~\ref{ssec:bases}).}\label{tab:other}
\end{table}

Except for the pair of type $\mathsf{F}_4$, the pairs of Table~\ref{tab:other} do not lie in heart subrings, since for each of them there is a node $i$ such that the spectral parameters of two variables $X_{i,p}$ of $m$ differ by at least the Coxeter number (see \eqref{eq:window}). The pair of type $\mathsf{F}_4$ lies in the heart subring $\mf{K}_{q,Q}$ for $\xi=(8,9,8,7)$. By Corollary~\ref{cor:freezing}, from a pair of a type whose Dynkin diagram is contained in that of a larger type with the same symmetrizers, we obtain a pair of the larger type with the same polynomial, and by Proposition~\ref{prop:heartlift}, it lies in a heart subring if the given pair does. For the pairs of types $\mathsf{B}_3$, $\mathsf{B}_4$, $\mathsf{C}_2$ and $\mathsf{C}_3$, the new pair lies in a heart subring for a suitable larger type by \eqref{eq:window}. These new pairs $(m,m')$ and the pair of type $\mathsf{F}_4$ are given in Table~\ref{tab:hearts} by the exponents $\underline{\textbf{\textit{e}}}$ and $\underline{\textbf{\textit{e}}}'$ with $m(\underline{\textbf{\textit{e}}})=m$ and $m(\underline{\textbf{\textit{e}}}')=m'$ for the Dynkin quiver $Q$ with the given height function, so that, by \eqref{eq:dualKL}, the polynomial for the same type in Table~\ref{tab:other} is the coefficient of $\wt{G}_{[Q]}(\underline{\textbf{\textit{e}}}')$ in the expansion of $\wt{F}^{\mathrm{up}}_{[Q]}(\underline{\textbf{\textit{e}}})$. An exponent is written as a product of positive roots, where a root $\sum_ia_i\al_i$ is written $[a_1a_2\cdots a_n]$. The pair of type $\mathsf{B}_4$ in Table~\ref{tab:other} is obtained from that of type $\mathsf{B}_3$ by Corollary~\ref{cor:freezing}, so that both give the same pair of type $\mathsf{B}_5$.
 Since the Dynkin diagram of type $\mathsf{G}_2$ is contained in no other Dynkin diagram, this technique does not apply to type $\mathsf{G}_2$, and we do not know a pair of type $\mathsf{G}_2$ in a heart subring with a negative coefficient.

\begin{table}[!htbp]
\centering\small\setlength{\tabcolsep}{4pt}
\begin{tabular*}{\textwidth}{@{\extracolsep{\fill}}llp{4.2cm}p{5.2cm}@{}}
\toprule
type & heart, $\xi$ & $\underline{\textbf{\textit{e}}}$ & $\underline{\textbf{\textit{e}}}'$\tabularnewline
\midrule
$\mathsf{B}_{3}$ & $\mathsf{B}_{5}$, $(6,7,8,9,10)$ & \raggedright $[00012]$ $[01122]$ $[01222]$ $[11222]$ $[11110]$ & \raggedright $[00011]$ $[01112]$ $[00111]$ $[11122]$ $[01111]$ $[00110]$ $[11111]$\tabularnewline
$\mathsf{B}_{4}$ & $\mathsf{B}_{5}$, $(6,7,8,9,10)$ & \raggedright $[00012]$ $[01122]$ $[01222]$ $[11222]$ $[11110]$ & \raggedright $[00011]$ $[01112]$ $[00111]$ $[11122]$ $[01111]$ $[00110]$ $[11111]$\tabularnewline
$\mathsf{C}_{2}$ & $\mathsf{C}_{6}$, $(6,7,8,9,10,11)$ & \raggedright $[000011]^{2}$ $[000221]^{2}$ $[002221]$ $[022221]^{2}$ $[111110]^{2}$ & \raggedright $[000011]$ $[000111]$ $[000121]$ $[001221]$ $[011221]$ $[012221]$ $[122221]$ $[011110]$ $[111110]$\tabularnewline
$\mathsf{C}_{3}$ & $\mathsf{C}_{5}$, $(6,7,8,9,10)$ & \raggedright $[00011]^{2}$ $[00221]^{2}$ $[02221]$ $[11110]^{2}$ & \raggedright $[00011]$ $[00111]$ $[00121]$ $[01221]$ $[00110]$ $[12221]$ $[11110]$\tabularnewline
$\mathsf{F}_{4}$ & $\mathsf{F}_{4}$, $(8,9,8,7)$ & \raggedright $[0100]$ $[0120]$ $[2342]$ & \raggedright $[0110]$ $[1221]$ $[1231]$\tabularnewline
\bottomrule
\end{tabular*}
\caption{The exponents of pairs in heart subrings with the polynomials of Table~\ref{tab:other}.}\label{tab:hearts}
\end{table}

For the pairs of Table~\ref{tab:hearts}, the polynomials $P_{m,m'}(q)$ have also been computed in $U_q^-(\gfold)$ for $\gfold$ of the types of the heart subrings with the GAP package QuaGroup (see Code~\ref{lst:gapH} in Appendix~\ref{app:gap}), and they coincide with those of Table~\ref{tab:other}.

\begin{rem}\label{rem:F4real}
A negative coefficient of $P_{m,m'}(q)$ may occur whether $L_q(\ul{m})$ is real or not, even in heart subrings. Recall that the element $L_q(\ul{m})$ for $m$ in \eqref{eq:main} is not real (Proposition~\ref{prop:nonreal}). On the other hand, besides the KR-polynomials in Remark~\ref{rem:KR}, the following pair shows that $P_{m,m'}(q)$ may have a negative coefficient even if $L_q(\ul{m})$ is real. Let $\gfold$ be of type $\mathsf{F}_4$, let $\xi=(8,9,8,7)$, and let
\begin{equation}\label{eq:F4pair}
 m=X_{2,1}X_{1,4}^{2}X_{1,6}^{2}X_{2,9},\qquad m'=X_{3,2}X_{3,4}X_{3,6}X_{3,8}X_{4,3}X_{4,7}.
\end{equation}
Then the pair $(m,m')$ lies in the heart subring $\mf{K}_{q,Q}$ for $\xi$. We will show that the element $L_q(\ul{m})$ is real (Proposition~\ref{prop:F4real}), and one can check that
\[
 P_{m,m'}(q)=-q^{4}+2q^{6}+4q^{10}+3q^{12}+2q^{14}+q^{16}
\]
by using Code~\ref{lst:gapM} in Appendix~\ref{app:gap}. In fact, the Dynkin diagram of type $\mathsf{B}_3$ is that of type $\mathsf{F}_4$ on the nodes $1,2,3$ with the same symmetrizers, and, by Corollary~\ref{cor:freezing}, we obtain this pair from the pair $(m,X_{3,2}X_{3,4}X_{3,6}X_{3,8})$ of type $\mathsf{B}_3$ with the same polynomial. Although the computation is simpler for the pair of type $\mathsf{B}_3$, this pair does not lie in any heart subring of type $\mathsf{B}_3$, since the spectral parameters $1$ and $9$ of the variables $X_{2,1}$ and $X_{2,9}$ differ by $8$, while the Coxeter number of type $\mathsf{B}_3$ is $6$.
\end{rem}

Now let $\gfold$ be arbitrary, let $\xi$ be a height function with $(i,\xi_i)\in\widetilde{\triangle}_0$, and let $\mf{K}_{q,\xi}(\gfold)$ be the subring of $\Kq(\gfold)$ in Section~\ref{sec:trunc}. By \cite[Theorem 8.9]{JLO1}, $\mf{K}_{q,\xi}(\gfold)$ has a quantum cluster algebra structure (see \cite{BZ05} and \cite[Section 7]{JLO1} for quantum cluster algebras) whose initial cluster variables are the KR-polynomials $F_q(\ul{m^{(i)}[p,\xi_i]})$ for $(i,p)\in\widetilde{\triangle}_0$ with $p\le\xi_i$, where we put $m^{(i)}[p,s]=X_{i,p}X_{i,p+2}\cdots X_{i,s}$ for $(i,p),(i,s)\in\widetilde{\triangle}_0$ with $p\le s$. It was conjectured in \cite[Conjecture 2]{JLO1} and proved in \cite[Theorem 1.1]{Qin24} that the KR-polynomials are the corresponding elements of the canonical basis of $\Kq(\gfold)$, that is, we have
\begin{equation}\label{eq:KRL}
 F_q(\ul{m^{(i)}[p,s]})=L_q(\ul{m^{(i)}[p,s]})
\end{equation}
for all $i$, $p$ and $s$ as above. The following fact is well known for the dual canonical basis of the unipotent quantum coordinate algebra of type $\gfold$, and it also holds for $\mf{K}_{q,\xi}(\gfold)$ by \cite{Qin24} as follows.

\begin{prop}[cf.~{\cite[Section 1.2]{Qin20} and \cite[Sections 5.1 and 5.3]{Qin24}}]\label{prop:clusterreal}
Let $L_q(\ul{m_1}),\dots,L_q(\ul{m_r})$ be quantum cluster variables of $\mf{K}_{q,\xi}(\gfold)$ which belong to the same quantum cluster, and let $m=m_1^{a_1}\cdots m_r^{a_r}$ for $a_1,\dots,a_r\in\Z_{\ge0}$. Then $L_q(\ul{m})$ is real, and we have
\begin{equation}\label{eq:clusterreal}
 L_q(\ul{m})=q^{a}\,L_q(\ul{m_1})^{a_1}*\cdots*L_q(\ul{m_r})^{a_r}
\end{equation}
for some $a\in\frac12\Z$. In particular, every quantum cluster monomial of $\mf{K}_{q,\xi}(\gfold)$ is real.
\end{prop}
\begin{proof}
By \cite{Qin24}, $\mf{K}_{q,\xi}(\gfold)$ is the union of an increasing sequence of quantum cluster algebras of finite rank, and the union of their common triangular bases \cite[Definition 2.17]{Qin24} is a basis of $\mf{K}_{q,\xi}(\gfold)$, called the common triangular basis of $\mf{K}_{q,\xi}(\gfold)$. By the proof of \cite[Theorem 1.1]{Qin24}, this basis is equal to $\{L_q(\ul{y})\}$. Since every quantum cluster monomial of $\mf{K}_{q,\xi}(\gfold)$ is a quantum cluster monomial of one of these quantum cluster algebras of finite rank (see the proof of \cite[Lemma 4.1]{Qin24}), it belongs to $\{L_q(\ul{y})\}$ by \cite[Definition 2.16 (3)]{Qin24}.

Since $L_q(\ul{m_1}),\dots,L_q(\ul{m_r})$ belong to the same quantum cluster, they $q$-commute, and the product in \eqref{eq:clusterreal} is a quantum cluster monomial up to a power of $q^{1/2}$ \cite[Definition 2.3]{Qin24}. Hence it is equal to $L_q(\ul{y})$ up to a power of $q^{1/2}$ for some dominant monomial $y$, and we have $y=m$ by comparing the maximal monomials, since $L_q(\ul{y'})$ is $y'$-pointed for every $y'\in\mc{M}_+$ by Proposition~\ref{prop:pointed}. Since $L_q(\ul{m_1}),\dots,L_q(\ul{m_r})$ $q$-commute, it follows from \eqref{eq:clusterreal} that $L_q(\ul{m})^k$ is equal to $L_q(\ul{m^k})$ up to a power of $q^{1/2}$ for $k\in\Z_{\ge1}$. Then we have $L_q(\ul{m})^k=L_q(\ul{m^k})$, since the coefficient of $\ul{m^k}$ in both elements is $1$.
\end{proof}

\begin{cor}\label{cor:notcluster}
Let $\xi$ be a height function with $(i,\xi_i)\in\widetilde{\triangle}_0$ for all $i\in I$, and let $m$ be a dominant monomial in the variables $X_{i,p}$ with $p\le\xi_i$. If $L_q(\ul{m})$ is not real, then it is not a quantum cluster monomial of $\mf{K}_{q,\xi}(\gfold)$. In particular, the non-real elements of Propositions~\ref{prop:nonreal} and \ref{prop:imag} are not quantum cluster monomials of $\mf{K}_{q,\xi}(\gfold)$ for any choice of $\xi$.
\end{cor}
\begin{proof}
Since every quantum cluster monomial of $\mf{K}_{q,\xi}(\gfold)$ is real by Proposition~\ref{prop:clusterreal}, the first assertion follows. If one of the non-real elements $L_q(\ul{y})$ of Propositions~\ref{prop:nonreal} and \ref{prop:imag} belongs to $\mf{K}_{q,\xi}(\gfold)$, then $y$ is a monomial in the variables $X_{i,p}$ with $p\le\xi_i$ by \cite[Proposition 6.2]{JLO1}. Hence the second assertion follows from the first one.
\end{proof}

The quantum cluster variables of $\mf{K}_{q,\xi}(\gfold)$ are determined by their maximal monomials, which are computed as follows. Every quantum cluster variable is bar-invariant, and it is of the form $L_q(\ul{y})$ as in the proof of Proposition~\ref{prop:clusterreal}. For a seed obtained from the initial seed by mutations, let $(b_{k,l})$ be its exchange matrix, and let $L_q(\ul{y_l})$ be its cluster variable at the vertex $l$. The cluster variable $L_q(\ul{y_k'})$ obtained by the mutation at a vertex $k$ satisfies
\begin{equation}\label{eq:exchange}
 L_q(\ul{y_k})*L_q(\ul{y_k'})=q^{a}\prod_{b_{k,l}>0}L_q(\ul{y_l})^{|b_{l,k}|}+q^{b}\prod_{b_{k,l}<0}L_q(\ul{y_l})^{|b_{l,k}|}
\end{equation}
for some $a,b\in\frac12\Z$, where the products are taken in a fixed order of the vertices. Here, we note that $b_{k,l}$ and $b_{l,k}$ have opposite signs. Since $L_q(\ul{y})$ is $y$-pointed for every $y\in\mc{M}_+$ by Proposition~\ref{prop:pointed}, $\ul{y_ky_k'}$ is the unique maximal monomial of the left-hand side of \eqref{eq:exchange}, and its coefficient is a power of $q^{1/2}$. Let
\[
 M_1=\prod_{b_{k,l}>0}y_l^{|b_{l,k}|}\qquad\text{and}\qquad M_2=\prod_{b_{k,l}<0}y_l^{|b_{l,k}|}
\]
be the maximal monomials of the two products on the right-hand side. If $M_1$ and $M_2$ were not comparable with respect to $\preccurlyeq_{\mathrm{N}}$, then the right-hand side would have two maximal monomials, and if $M_1=M_2$, then the coefficient of $\ul{M_1}$ in the right-hand side would be a sum of two powers of $q^{1/2}$. Therefore, one of them is larger than the other, and we have
\begin{equation}\label{eq:maxmon}
 y_k'=y_k^{-1}\,\max\{M_1,M_2\},
\end{equation}
where the maximum is taken with respect to $\preccurlyeq_{\mathrm{N}}$. For the initial seed and $l=(i,p)$, we have $y_l=m^{(i)}[p,\xi_i]$ by \eqref{eq:KRL}.

\begin{prop}\label{prop:F4real}
Let $\gfold$ be of type $\mathsf{F}_4$. The element $L_q(\ul{m})$ for $m=X_{2,1}X_{1,4}^{2}X_{1,6}^{2}X_{2,9}$ is real.
\end{prop}
\begin{proof}
Let $\xi=(8,9,8,7)$. Since $m$ is the product of $X_{1,4}X_{1,6}$ and $X_{2,1}X_{1,4}X_{1,6}X_{2,9}$, by Proposition~\ref{prop:clusterreal}, it suffices to show that $L_q(\ul{X_{1,4}X_{1,6}})$ and $L_q(\ul{X_{2,1}X_{1,4}X_{1,6}X_{2,9}})$ are quantum cluster variables of $\mf{K}_{q,\xi}(\gfold)$ which belong to the same quantum cluster. We start from the initial seed of $\mf{K}_{q,\xi}(\gfold)$, whose cluster variable at the vertex $(i,p)$ is the KR-polynomial $F_q(\ul{m^{(i)}[p,\xi_i]})=L_q(\ul{m^{(i)}[p,\xi_i]})$ (see \eqref{eq:KRL}). We restrict the initial seed to the vertices $(i,p)$ with $1\le p\le\xi_i$, and we freeze the vertex with the smallest $p$ in each row. Since there is no arrow between an exchangeable vertex of the restricted seed and a vertex outside it, the restricted seed is a good sub seed of the initial seed, so that the cluster variables obtained by mutations of the restricted seed are cluster variables of $\mf{K}_{q,\xi}(\gfold)$ (see \cite[Definition 2.21]{Qin24} and the paragraph after it). The valued quiver of the restricted seed is given by
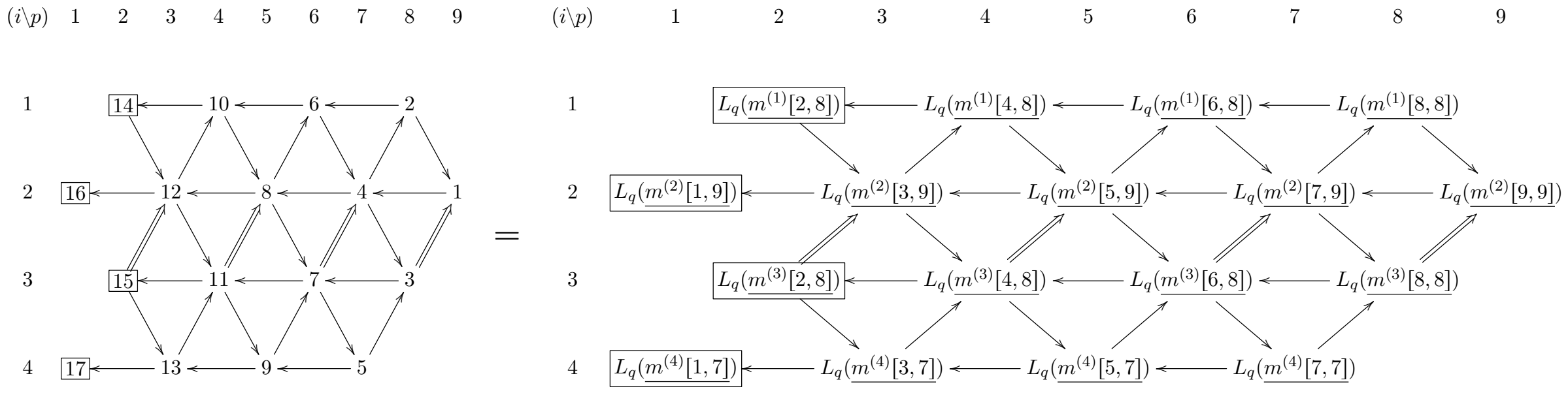
\[
 \raisebox{53pt}{\scalebox{0.55}{\xymatrix@!0@C=25pt@R=46pt{
(i\setminus p) & 1 & 2 & 3 & 4 & 5 & 6 & 7 & 8 & 9\\
1 &  & *+<4pt>[F]{14} \ar[dr] &  & 10 \ar[dr] \ar[ll] &  & 6 \ar[dr] \ar[ll] &  & 2 \ar[dr] \ar[ll] &\\
2 & *+<4pt>[F]{16} &  & 12 \ar[ur] \ar[dr] \ar[ll] &  & 8 \ar[ur] \ar[dr] \ar[ll] &  & 4 \ar[ur] \ar[dr] \ar[ll] &  & 1 \ar[ll]\\
3 &  & *+<4pt>[F]{15} \ar@{=>}[ur] \ar[dr] &  & 11 \ar@{=>}[ur] \ar[dr] \ar[ll] &  & 7 \ar@{=>}[ur] \ar[dr] \ar[ll] &  & 3 \ar@{=>}[ur] \ar[ll] &\\
4 & *+<4pt>[F]{17} &  & 13 \ar[ur] \ar[ll] &  & 9 \ar[ur] \ar[ll] &  & 5 \ar[ur] \ar[ll] &  &}}}
\ \mathrel{\raisebox{-12.65pt}{$=$}}\ 
 \raisebox{53pt}{\scalebox{0.55}{\xymatrix@!0@C=54pt@R=46pt{
(i\setminus p) & 1 & 2 & 3 & 4 & 5 & 6 & 7 & 8 & 9\\
1 &  & *+<4pt>[F]{L_q(\ul{m^{(1)}[2,8]})} \ar[dr] &  & L_q(\ul{m^{(1)}[4,8]}) \ar[dr] \ar[ll] &  & L_q(\ul{m^{(1)}[6,8]}) \ar[dr] \ar[ll] &  & L_q(\ul{m^{(1)}[8,8]}) \ar[dr] \ar[ll] &\\
2 & *+<4pt>[F]{L_q(\ul{m^{(2)}[1,9]})} &  & L_q(\ul{m^{(2)}[3,9]}) \ar[ur] \ar[dr] \ar[ll] &  & L_q(\ul{m^{(2)}[5,9]}) \ar[ur] \ar[dr] \ar[ll] &  & L_q(\ul{m^{(2)}[7,9]}) \ar[ur] \ar[dr] \ar[ll] &  & L_q(\ul{m^{(2)}[9,9]}) \ar[ll]\\
3 &  & *+<4pt>[F]{L_q(\ul{m^{(3)}[2,8]})} \ar@{=>}[ur] \ar[dr] &  & L_q(\ul{m^{(3)}[4,8]}) \ar@{=>}[ur] \ar[dr] \ar[ll] &  & L_q(\ul{m^{(3)}[6,8]}) \ar@{=>}[ur] \ar[dr] \ar[ll] &  & L_q(\ul{m^{(3)}[8,8]}) \ar@{=>}[ur] \ar[ll] &\\
4 & *+<4pt>[F]{L_q(\ul{m^{(4)}[1,7]})} &  & L_q(\ul{m^{(4)}[3,7]}) \ar[ur] \ar[ll] &  & L_q(\ul{m^{(4)}[5,7]}) \ar[ur] \ar[ll] &  & L_q(\ul{m^{(4)}[7,7]}) \ar[ur] \ar[ll] &  &}}}
\]
where the vertex $(i,p)$ is labeled by a number (resp.~its cluster variable) on the left-hand (resp.~right-hand) side and placed in the $i$-th row and in the column of $p$, the frozen vertices are boxed, and the arrows between frozen vertices are omitted. Here, $(b_{k,l})$ is the exchange matrix of the initial seed, whose entries are given by \cite[(2.14)]{JLO1}, and for vertices $k=(i,p)$ and $l=(j,s)$ with $b_{k,l}>0$, an arrow from $k$ to $l$ is drawn, namely a single (resp.~double) arrow if $b_{k,l}=1$ (resp.~$b_{k,l}=2$), and the value of the arrow is omitted, since $b_{l,k}=-d_ib_{k,l}/d_j$.
We claim that, after the mutations at the vertices
\begin{equation}\label{eq:mutseq}
 6,\ 2,\ 4,\ 1,\ 3,\ 4,\ 9,\ 7,\ 6,\ 10,\ 11,\ 8,\ 12
\end{equation}
in this order, the cluster variables at the vertices $1=(2,9)$ and $12=(2,3)$ are $L_q(\ul{X_{1,4}X_{1,6}})$ and $L_q(\ul{X_{2,1}X_{1,4}X_{1,6}X_{2,9}})$, respectively. The exchange matrices along these mutations are obtained by the usual matrix mutations, and the monomials $y_k'$ are computed by \eqref{eq:maxmon} as shown in Table~\ref{tab:mut}, where $M_1$ is the maximum at each mutation, since $M_1^{-1}M_2$ is a product of the monomials $B_{i,p}^{-1}$. This proves our claim.

\begin{table}[!htbp]
\centering\small
\begin{tabular}{@{}rlllll@{}}
\toprule
 & $k=(i,p)$ & $M_1$ & $M_2$ & $M_1^{-1}M_2$ & $y_k'$\\
\midrule
$1$ & $6=(1,6)$ & $y_{4}y_{10}$ & $y_{2}y_{8}$ & $B_{1,5}^{-1}$ & $X_{1,4}X_{2,7}X_{2,9}$\\
$2$ & $2=(1,8)$ & $y_{1}y_{10}$ & $y_{6}$ & $B_{1,7}^{-1}$ & $X_{1,4}X_{1,6}X_{2,9}$\\
$3$ & $4=(2,7)$ & $y_{3}^{2}y_{6}$ & $y_{1}y_{7}^{2}$ & $B_{2,6}^{-1}B_{1,5}^{-1}$ & $X_{1,4}X_{3,8}^{2}$\\
$4$ & $1=(2,9)$ & $y_{2}$ & $y_{4}$ & $B_{2,8}^{-1}B_{1,7}^{-1}$ & $X_{1,4}X_{1,6}$\\
$5$ & $3=(3,8)$ & $y_{4}$ & $y_{5}y_{7}$ & $B_{3,7}^{-1}B_{2,6}^{-1}B_{1,5}^{-1}$ & $X_{1,4}X_{3,8}$\\
$6$ & $4=(2,7)$ & $y_{2}y_{3}^{2}$ & $y_{1}y_{5}^{2}y_{6}$ & $B_{3,7}^{-2}B_{2,6}^{-1}B_{1,5}^{-1}$ & $X_{1,4}^{2}X_{1,6}X_{2,9}$\\
$7$ & $9=(4,5)$ & $y_{7}y_{13}$ & $y_{5}y_{11}$ & $B_{4,4}^{-1}$ & $X_{4,3}X_{3,6}X_{3,8}$\\
$8$ & $7=(3,6)$ & $y_{6}y_{9}$ & $y_{3}y_{8}$ & $B_{3,5}^{-1}B_{4,4}^{-1}$ & $X_{4,3}X_{1,4}X_{2,7}X_{2,9}$\\
$9$ & $6=(1,6)$ & $y_{7}^{2}$ & $y_{4}y_{8}$ & $B_{2,6}^{-1}B_{3,5}^{-2}B_{4,4}^{-2}$ & $X_{4,3}^{2}X_{1,4}X_{2,7}X_{2,9}$\\
$10$ & $10=(1,4)$ & $y_{2}y_{14}$ & $y_{12}$ & $B_{1,7}^{-1}B_{1,5}^{-1}B_{1,3}^{-1}$ & $X_{1,2}X_{1,4}X_{1,6}X_{2,9}$\\
$11$ & $11=(3,4)$ & $y_{8}y_{15}$ & $y_{9}y_{12}$ & $B_{3,3}^{-1}$ & $X_{3,2}X_{2,5}X_{2,7}X_{2,9}$\\
$12$ & $8=(2,5)$ & $y_{11}^{2}$ & $y_{6}y_{12}$ & $B_{2,4}^{-1}B_{3,3}^{-2}$ & $X_{3,2}^{2}X_{2,5}X_{2,7}X_{2,9}$\\
$13$ & $12=(2,3)$ & $y_{2}y_{16}$ & $y_{8}y_{10}$ & $B_{2,2}^{-1}$ & $X_{2,1}X_{1,4}X_{1,6}X_{2,9}$\\
\bottomrule
\end{tabular}
\caption{The mutations \eqref{eq:mutseq}, where $y_l$ is the monomial at the vertex $l$ before each mutation.}\label{tab:mut}
\end{table}

Since $\underline{\mathcal{N}}(X_{1,4}X_{1,6},X_{2,1}X_{1,4}X_{1,6}X_{2,9})=0$ by $\underline{\mathcal{N}}(1,4;2,1)=-\underline{\mathcal{N}}(1,6;2,9)$ and $\underline{\mathcal{N}}(1,6;2,1)=-\underline{\mathcal{N}}(1,4;2,9)$, we also have
\begin{equation}\label{eq:F4cluster}
 L_q(\ul{m})=L_q(\ul{X_{1,4}X_{1,6}})*L_q(\ul{X_{2,1}X_{1,4}X_{1,6}X_{2,9}})
\end{equation}
by \eqref{eq:mult} and \eqref{eq:clusterreal}.
\end{proof}

\begin{rem}\label{rem:F4positive}
Let $m$ be as in Proposition~\ref{prop:F4real}. The coefficients of the two factors of $L_q(\ul{m})$ in \eqref{eq:F4cluster} belong to $\Z_{\ge0}[q^{\pm1/2}]$. Hence the coefficients of $L_q(\ul{m})$ also belong to $\Z_{\ge0}[q^{\pm1/2}]$, which is compatible with \cite[Conjecture 3]{JLO1}, since $L_q(\ul{m})$ is real.
\end{rem}

\begin{rem}\label{rem:KLR}
From the viewpoint of \eqref{eq:picture}, the dual canonical basis of $\mc{A}_{\mathbb{A}}(\fn)$ can be compared with the basis of $\mc{K}_{\mathbb{A}}(R\text{-gmod})$ consisting of the classes of simple modules, where we consider the elements of both bases up to powers of $q^{1/2}$. It is known that these two bases coincide if $\gfold$ is of simply-laced type and the base field of $R$ is of characteristic $0$ (see \cite[Corollary 5.8]{Rou12} and \cite[Theorem 4.4]{VV11}, cf.~\cite{BKM14}). For $\gfold$ of non-simply-laced type, they do not coincide in general (see \cite{BKM14}). An example of type $\mathsf{G}_2$ is given in \cite{Tsu12}, and the two bases do not coincide for types $\mathsf{B}_4$ and $\mathsf{C}_3$ by the examples of non-positive structure constants of the canonical basis of $U_q^-(\gfold)$ in \cite{Tsu10}. We obtain other examples for types $\mathsf{B}_n$ $(n\ge5)$, $\mathsf{C}_n$ $(n\ge4)$ and $\mathsf{F}_4$ as follows. Let $Q$, $m$ and $m'$ be as in Theorem~\ref{thm:all} (2). By \eqref{eq:E} and \eqref{eq:picture}, $\Xi_Q(E_q(\ul{m}))$ is a power of $q^{1/2}$ times the class of a convolution product of cuspidal modules. Recall that every finite-dimensional graded $R$-module has a composition series, and that every simple $R$-module is isomorphic to a grading shift of a simple module whose class belongs to the above basis of $\mc{K}_{\mathbb{A}}(R\text{-gmod})$, where the multiplication by $q$ corresponds to the grading shift up by $1$ (see \cite{KL09,KL11}). Thus $\Xi_Q(E_q(\ul{m}))$ is a linear combination of the classes of simple modules with coefficients in $\Z_{\ge0}[q^{\pm1/2}]$. Hence, by \eqref{eq:KL} and the negative coefficient of $P_{m,m'}(q)$, at least one of the elements $L_q(\ul{y})$ with $y\preccurlyeq_{\mathrm{N}}m$ does not correspond to the class of a simple module under $\Xi_Q$. On the other hand, every quantum cluster monomial of $\mc{A}_{\mathbb{A}}(\fn)$ with respect to the quantum cluster algebra structure in \cite[Theorem 4.6]{JLO2} belongs to both bases by \cite[Theorem 9.5.2]{Qin20c} and \cite[Theorem 1.4]{Qin26}. Therefore, the two bases can differ only in elements which are not quantum cluster monomials.
\end{rem}

\appendix

\section{Computing Kazhdan--Lusztig polynomials in \texorpdfstring{$U_q^-(\gfold)$}{U\_q\textasciicircum-(g)} with QuaGroup}\label{app:gap}

\enlargethispage{0\baselineskip}%
In this appendix, we give codes for GAP4 with the package QuaGroup \cite{QuaGroup}, by which the polynomials $P_{m,m'}(q)$ for $m,m'\in\mc{M}^Q_+$ and the coefficient $a_{m'^2}(q)$ in Remark~\ref{rem:nonrealgap} are computed in $U_q^-(\gfold)$.

\subsection{Background}\label{ssec:gapback}
We first recall the properties of the dual canonical basis on which the computation is based. Let $\boldsymbol{i}_\circ$ be a reduced expression of the longest element in $[Q]$, let $\be_1<\dots<\be_N$ be the positive roots in the convex order given by $\boldsymbol{i}_\circ$, and let $F_{\be_1},\dots,F_{\be_N}$ be the root vectors of $U_q^-(\gfold)$ given by $\boldsymbol{i}_\circ$ (see \cite[Section~4.3]{Kim12} with $\epsilon=1$). For an exponent $f=(f_1,\dots,f_N)$ with entry $f_k$ at $\be_k$, let $F(f)=F_{\be_1}^{(f_1)}\cdots F_{\be_N}^{(f_N)}$ be the PBW monomial, where $F_{\be_k}^{(n)}$ is the $n$-th divided power of $F_{\be_k}$, and let $F^{\mathrm{up}}(f)=F(f)/(F(f),F(f))$ be the dual PBW monomial, where $(\,,\,)$ is Lusztig's bilinear form on $U_q^-(\gfold)$ \cite[1.2.5]{Lus93}, whose parameter $v$ corresponds to $q^{-1}$. Note that the PBW monomials are orthogonal with respect to $(\,,\,)$, and that $(F(f),F(f))$ is the product of $(F_{\be_k}^{(f_k)},F_{\be_k}^{(f_k)})=\prod_{s=1}^{f_k}(1-q^{s(\be_k,\be_k)})^{-1}$ for $1\le k\le N$ \cite[Lemma 1.4.4 and Proposition 38.2.3]{Lus93} (see also \cite[Proposition 4.22]{Kim12}). Hence the elements $F^{\mathrm{up}}(f)$ form the dual basis of the PBW basis with respect to $(\,,\,)$. Let $G^{\mathrm{up}}(f)$ be the element of the dual canonical basis corresponding to $F^{\mathrm{up}}(f)$. Here, the dual canonical basis in \cite{Kim12} is the dual basis of the canonical basis with respect to Kashiwara's bilinear form \cite[Proposition 3.4.4]{Kas91}, which is equal to $\prod_{i\in I}(1-q_i^2)^{n_i}(\,,\,)$ on the weight space of weight $-\sum_{i\in I}n_i\al_i$ \cite[Section 2.2]{Le04}. Since this scalar is multiplicative with respect to the weight, the properties of the dual canonical basis used below also hold for $(\,,\,)$. Since $\wt{F}^{\mathrm{up}}_{[Q]}(f)$ and $\wt{G}_{[Q]}(f)$ are the images of $F^{\mathrm{up}}(f)$ and $G^{\mathrm{up}}(f)$, respectively, under the $\Q(q)$-linear anti-involution of $U_q^-(\gfold)$ fixing the Chevalley generators, up to a power of $q^{1/2}$ depending only on the weight (see \cite[Lemma~3.5 and Corollary~4.20~(3)]{Kim12} and \cite[Remark~8.7]{HO19}), it follows from \eqref{eq:dualKL} that
\begin{equation}\label{eq:FupGup}
 F^{\mathrm{up}}(f)=G^{\mathrm{up}}(f)+\sum_{h}P_{f,h}(q)\,G^{\mathrm{up}}(h),\qquad P_{f,h}(q)=P_{m(f),m(h)}(q)\in q\Z[q],
\end{equation}
where $h$ runs over the exponents with $m(h)\prec_{\mathrm{N}}m(f)$, and we put $P_{f,h}(q)=0$ for the other exponents $h\neq f$.

Let $\sigma$ be the dual bar involution on $U_q^-(\gfold)$, that is, the $\Q$-linear involution which satisfies $\sigma(qx)=q^{-1}\sigma(x)$ for $x\in U_q^-(\gfold)$ and fixes the elements of the dual canonical basis. For homogeneous elements $x,y\in U_q^-(\gfold)$, we have $\sigma(xy)=q^{(\mathrm{wt}(x),\mathrm{wt}(y))}\sigma(y)\sigma(x)$ \cite[Proposition 3.6]{Kim12}, where $\mathrm{wt}(x)$ is the weight of $x$. For $n\in\Z_{\ge1}$, the element $F_{\be_k}^{(n)}/(F_{\be_k}^{(n)},F_{\be_k}^{(n)})$ belongs to the dual canonical basis \cite[Proposition 4.26]{Kim12}, so that it is fixed by $\sigma$. Since $F^{\mathrm{up}}(f)$ is the ordered product of these elements with $n=f_k$ for $1\le k\le N$, we have
\begin{equation}\label{eq:sigmaPBW}
 \sigma(F^{\mathrm{up}}(f))=\frac{q^{\sum_{j<k}f_jf_k(\be_j,\be_k)}}{(F(f),F(f))}\,F_{\be_N}^{(f_N)}\cdots F_{\be_1}^{(f_1)}.
\end{equation}

Let $<^{\mathrm{b}}_{\boldsymbol{i}_\circ}$ be the bi-lexicographical partial order on the exponents introduced in \cite[Section~3]{McN15}, that is, for exponents $h$ and $f$ of the same weight, we have $h<^{\mathrm{b}}_{\boldsymbol{i}_\circ}f$ if $h_j<f_j$ and $h_k<f_k$, where $j$ (resp.~$k$) is the smallest (resp.~largest) index at which $h$ and $f$ differ. By \cite[(4.8) and (4.11)]{BKM14}, we have
\[
 \sigma(F^{\mathrm{up}}(f))=F^{\mathrm{up}}(f)+\sum_{h<^{\mathrm{b}}_{\boldsymbol{i}_\circ}f}r_{f,h}(q)\,F^{\mathrm{up}}(h)
\]
for some $r_{f,h}(q)\in\Z[q^{\pm1}]$, and we have $P_{f,g}(q)=0$ unless $g<^{\mathrm{b}}_{\boldsymbol{i}_\circ}f$ in \eqref{eq:FupGup}. We apply $\sigma$ to \eqref{eq:FupGup}, expand the elements $F^{\mathrm{up}}(h)$ in $\sigma(F^{\mathrm{up}}(f))$ by \eqref{eq:FupGup}, and compare the coefficients of $G^{\mathrm{up}}(g)$ for $g<^{\mathrm{b}}_{\boldsymbol{i}_\circ}f$. Since the coefficient of $G^{\mathrm{up}}(g)$ in $F^{\mathrm{up}}(h)$ is $1$ for $h=g$ and $P_{h,g}(q)$ for $h\neq g$, we have
\begin{equation}\label{eq:sigmaP}
 P_{f,g}(q)-P_{f,g}(q^{-1})=-r_{f,g}(q)-\sum_{g<^{\mathrm{b}}_{\boldsymbol{i}_\circ}h<^{\mathrm{b}}_{\boldsymbol{i}_\circ}f}r_{f,h}(q)\,P_{h,g}(q).
\end{equation}
Since $P_{f,g}(q)\in q\Z[q]$, it is the part in $q\Z[q]$ of the right-hand side. Hence, for a fixed exponent $g$, the polynomials $P_{f,g}(q)$ are computed inductively from the coefficients $r_{f,h}(q)$ with $g\le^{\mathrm{b}}_{\boldsymbol{i}_\circ}h$.

The coefficients $r_{f,h}(q)$ are obtained from \eqref{eq:sigmaPBW} by expanding the product $F_{\be_N}^{(f_N)}\cdots F_{\be_1}^{(f_1)}$ in the PBW basis with the multiplication of QuaGroup, where the factors are multiplied one by one from left to right. By \eqref{eq:sigmaP}, only the coefficients $r_{f,h}(q)$ with $g\le^{\mathrm{b}}_{\boldsymbol{i}_\circ}h$ are necessary. For $j<k$, the product $F_{\be_k}F_{\be_j}$ is a linear combination of $F_{\be_j}F_{\be_k}$ and the PBW monomials $F(u)$ of the same weight with $u_l=0$ unless $j<l<k$ \cite[Proposition 5.5.2]{LS91}, where $u$ is smaller than the exponent of $F_{\be_j}F_{\be_k}$ with respect to $<^{\mathrm{b}}_{\boldsymbol{i}_\circ}$. Moreover, the order $<^{\mathrm{b}}_{\boldsymbol{i}_\circ}$ is preserved when the same exponent is added to both sides. Hence, if $F(v)$ is a PBW monomial which occurs in the product of the first factors and $v'$ is the exponent of the remaining factors, then $F(v)$ contributes only to the PBW monomials $F(h)$ with $h\le^{\mathrm{b}}_{\boldsymbol{i}_\circ}v+v'$. Therefore, if $g\le^{\mathrm{b}}_{\boldsymbol{i}_\circ}v+v'$ does not hold, then we may discard $F(v)$ without changing the coefficients $r_{f,h}(q)$ with $g\le^{\mathrm{b}}_{\boldsymbol{i}_\circ}h$.

\subsection{Codes}\label{ssec:gapcodes}
In the codes below, the reduced expression $\boldsymbol{i}_\circ$ is obtained by reading the vertices $(i,p)$ of $\Gamma^Q_0$ in decreasing order of $p$, and in increasing order of $i$ for the same $p$, so that $\phi_Q(i,p)=(\be_k,0)$ for the $k$-th vertex $(i,p)$ \cite[Proposition 3.12]{KO23}.

\enlargethispage{0\baselineskip}%
The coefficient in Corollary~\ref{cor:dual} for $n=4$ is $P_{\underline{\textbf{\textit{e}}},\underline{\textbf{\textit{e}}}'}(q)$, and the polynomial $P_{k,l}$ of Table~\ref{tab:rec} is $P_{f,g}(q)$ for the exponents $f$ and $g$ with $m(f)=z_k$ and $m(g)=z_l$, where $z_0,\dots,z_6$ are the monomials of Table~\ref{tab:interval}. They are computed by the following code.

\lstdefinelanguage{GAP}{
  morekeywords={function,local,end,for,in,do,od,if,then,elif,else,fi,while,repeat,until,return,not,and,or,true,false,fail},
  morekeywords=[2]{LoadPackage,RootSystem,SetLongestWeylWord,PositiveRootsInConvexOrder,QuantizedUEA,GeneratorsOfAlgebra,BarAutomorphism,BilinearFormMatNF,GaussianFactorial,ExtRepOfObj,Image,Value,CoefficientsOfLaurentPolynomial,One,List,Length,Position,PositionSorted,Sort,Concatenation,IsZero,Add,Sum,Product,Filtered,ForAll,ForAny,Error,Print,QUIT},
  sensitive=true,
  morecomment=[l]{\#},
  morestring=[b]"
}
\lstset{language=GAP,basicstyle=\ttfamily\footnotesize,keywordstyle=\color{blue}\bfseries,keywordstyle={[2]\color{teal}},commentstyle=\color{gray}\itshape,stringstyle=\color{red!60!black},columns=fullflexible,keepspaces=true,showstringspaces=false,breaklines=true,backgroundcolor=\color{gray!8},frame=single,framerule=0.4pt,rulecolor=\color{gray!60},numbers=none,lineskip=0.1pt,xleftmargin=4pt,framexleftmargin=2pt,xrightmargin=4pt,aboveskip=8pt,belowskip=4pt,captionpos=b,escapeinside={(*@}{@*)}}
\renewcommand{\lstlistingname}{Code}
\begin{lstlisting}[caption={GAP code for Corollary~\ref{cor:dual} with $n=4$ and the polynomials $P_{k,l}$ of Table~\ref{tab:rec}.},label=lst:gap]
LoadPackage("quagroup");;

# data of the type and the reduced expression i0
R := fail;; beta := fail;; N := fail;; Fbeta := fail;; ip := fail;; d := fail;;
SetUp := function(type, n, i0)
  local R0, N0;
  R0 := RootSystem(type, n);  N0 := Length(PositiveRoots(R0));
  if Length(i0) <> N0 or LengthOfWeylWord(WeylGroup(R0), i0) <> N0 then
    Error("i0 is not a reduced expression of the longest element");
  fi;
  R := R0;  N := N0;  SetLongestWeylWord(R, i0);  beta := PositiveRootsInConvexOrder(R);
  Fbeta := GeneratorsOfAlgebra(QuantizedUEA(R)){[1 .. N]};
  ip := function(j, k) return beta[j] * BilinearFormMatNF(R) * beta[k]; end;
  d := List([1 .. N], k -> ip(k, k) / 2);
end;;

# the exponent given by pairs [beta, e_beta]
ExponentFromRoots := function(L)
  if not ForAll(L, x -> x[1] in beta and IsPosInt(x[2])) then
    Error("a pair does not consist of a positive root and a positive integer");
  fi;
  return List(beta, b -> Sum(Filtered(L, x -> x[1] = b), x -> x[2]));
end;;

# the pairs [h, c] with x = sum of c F(h)
ExponentOfMonomial := m -> List([1 .. N], k ->
    Sum(Filtered([1, 3 .. Length(m) - 1], j -> m[j] = k), j -> m[j + 1]));;
PBWTerms := function(x)
  local ext;
  ext := ExtRepOfObj(x);
  return List([1, 3 .. Length(ext) - 1], j -> [ExponentOfMonomial(ext[j]), ext[j + 1]]);
end;;

# (F(f),F(f))
PBWNorm := f -> Product([1 .. N], k -> Product([1 .. f[k]], s -> 1 / (1 - _q^(2*s*d[k]))));;

# the part of c(q) in qZ[q]
PositivePart := function(c)
  local l;
  if Value(c, _q^-1) <> -c then Error("c(q^-1) is not equal to -c(q)"); fi;
  l := CoefficientsOfLaurentPolynomial(c);
  return Sum(Filtered([1 .. Length(l[1])], k -> l[2] + k - 1 > 0),
             k -> l[1][k] * _q^(l[2] + k - 1), 0 * _q);
end;;

# g = h, or g < h for the bi-lexicographical partial order
BiLexLeq := function(g, h) return g <= h and Reversed(g) <= Reversed(h); end;;

# Step 1: the pairs [h, r_{f,h}], by (*@{\color{gray}\itshape\eqref{eq:sigmaPBW}}@*)
SigmaTerms := function(f, g)
  local a, x, rest, k, s, ext, keep;
  a := Sum([1 .. N], k -> Sum([1 .. k - 1], j -> f[j] * f[k] * ip(j, k)));
  x := Fbeta[1]^0;  rest := ShallowCopy(f);
  for k in [N, N - 1 .. 1] do
    for s in [1 .. f[k]] do
      x := x * Fbeta[k];  rest[k] := rest[k] - 1;
      ext := ExtRepOfObj(x);
      keep := Filtered([1, 3 .. Length(ext) - 1],
                       j -> BiLexLeq(g, ExponentOfMonomial(ext[j]) + rest));
      x := ObjByExtRep(FamilyObj(x), Concatenation(List(keep, j -> ext{[j, j + 1]})));
    od;
  od;
  x := x / Product([1 .. N], k -> GaussianFactorial(f[k], _q^d[k]));
  return List(PBWTerms(x), t -> [t[1], _q^a * t[2] * PBWNorm(t[1]) / PBWNorm(f)]);
end;;

# Step 2: the exponents obtained from f and the coefficients r_{f,h}
SigmaImages := function(f, g)
  local fs, r, i, j, t, terms;
  fs := [ShallowCopy(f)];  r := [];  i := 0;
  while i < Length(fs) do
    i := i + 1;  r[i] := [];  terms := SigmaTerms(fs[i], g);
    if BiLexLeq(g, fs[i]) and not [fs[i], _q^0] in terms then
      Error("the coefficient of F^up(f) is not 1");
    fi;
    for t in terms do
      j := Position(fs, t[1]);
      if j = fail then Add(fs, t[1]);  j := Length(fs); fi;
      if j <> i then Add(r[i], [j, t[2]]); fi;
    od;
  od;
  return [fs, r, ShallowCopy(g)];
end;;

# Step 3: the polynomials P_{f,g}, by (*@{\color{gray}\itshape\eqref{eq:sigmaP}}@*)
KLPolynomials := function(S, g)
  local fs, r, P, ready, i;
  if not BiLexLeq(S[3], g) then Error("Step 2 has to be repeated for this g"); fi;
  fs := S[1];  r := S[2];
  P := List(fs, x -> fail);
  if g in fs then P[Position(fs, g)] := _q^0; fi;
  while fail in P do
    ready := Filtered([1 .. Length(fs)],
               i -> P[i] = fail and ForAll(r[i], p -> P[p[1]] <> fail));
    if ready = [] then Error("the system is not triangular"); fi;
    for i in ready do
      P[i] := PositivePart(-Sum(r[i], p -> p[2] * P[p[1]], 0 * _q));
    od;
  od;
  return P;
end;;

# Corollary (*@{\color{gray}\itshape\ref*{cor:dual}}@*)
SetUp("C", 4, [2,4,1,3,2,4,1,3,2,4,1,3,2,4,1,3]);
e      := ExponentFromRoots([ [[0,0,1,0],2], [[0,1,1,1],2], [[2,2,2,1],1] ]);;
eprime := ExponentFromRoots([ [[0,0,1,0],1], [[1,1,2,1],1],
                              [[1,2,2,1],1], [[0,1,1,1],1] ]);;
S := SigmaImages(e, eprime);;
Print("P_{e,e'} = ", KLPolynomials(S, eprime)[1], "\n");

# Table (*@{\color{gray}\itshape\ref*{tab:rec}}@*)
fz := List([
  [ [[0,0,1,0],2], [[2,2,2,1],1], [[0,1,1,1],2] ],
  [ [[0,0,1,0],1], [[1,1,1,0],1], [[1,1,2,1],1], [[0,1,1,1],2] ],
  [ [[0,0,1,0],2], [[1,2,2,1],1], [[1,1,1,1],1], [[0,1,1,1],1] ],
  [ [[0,0,1,0],1], [[1,1,1,0],1], [[0,1,2,1],1], [[1,1,1,1],1], [[0,1,1,1],1] ],
  [ [[0,0,1,0],1], [[0,1,1,0],1], [[1,1,2,1],1], [[1,1,1,1],1], [[0,1,1,1],1] ],
  [ [[0,0,1,0],1], [[1,1,1,0],1], [[0,0,1,1],1], [[1,2,2,1],1], [[0,1,1,1],1] ],
  [ [[0,0,1,0],1], [[1,1,2,1],1], [[1,2,2,1],1], [[0,1,1,1],1] ]
], ExponentFromRoots);;
for k in [4, 5, 3, 1, 2, 0] do for l in [k + 1 .. 6] do
  Print("P_{", k, ",", l, "} = ", KLPolynomials(S, fz[l+1])[Position(S[1], fz[k+1])], "\n");
od; od;
\end{lstlisting}

The polynomials $P_{m,m'}(q)$ for the pairs of Table~\ref{tab:hearts} are computed by the following code.

\begin{lstlisting}[caption={GAP code for the pairs of Table~\ref{tab:hearts}.},label=lst:gapH]
w5 := [5,4,3,5,2,4,1,3,5,2,4,1,3,5,2,4,1,3,5,2,4,1,3,2,1];;
w6 := [6,5,4,6,3,5,2,4,6,1,3,5,2,4,6,1,3,5,2,4,6,1,3,5,2,4,6,1,3,5,2,4,1,3,2,1];;
# type, rank, i0, e and e'
cases := [
  [ "B", 5, w5,
    [ [[0,0,0,1,2],1], [[0,1,1,2,2],1], [[0,1,2,2,2],1], [[1,1,2,2,2],1], [[1,1,1,1,0],1] ],
    [ [[0,0,0,1,1],1], [[0,1,1,1,2],1], [[0,0,1,1,1],1], [[1,1,1,2,2],1], [[0,1,1,1,1],1],
      [[0,0,1,1,0],1], [[1,1,1,1,1],1] ] ],
  [ "C", 6, w6,
    [ [[0,0,0,0,1,1],2], [[0,0,0,2,2,1],2], [[0,0,2,2,2,1],1], [[0,2,2,2,2,1],2],
      [[1,1,1,1,1,0],2] ],
    [ [[0,0,0,0,1,1],1], [[0,0,0,1,1,1],1], [[0,0,0,1,2,1],1], [[0,0,1,2,2,1],1],
      [[0,1,1,2,2,1],1], [[0,1,2,2,2,1],1], [[1,2,2,2,2,1],1], [[0,1,1,1,1,0],1],
      [[1,1,1,1,1,0],1] ] ],
  [ "C", 5, w5,
    [ [[0,0,0,1,1],2], [[0,0,2,2,1],2], [[0,2,2,2,1],1], [[1,1,1,1,0],2] ],
    [ [[0,0,0,1,1],1], [[0,0,1,1,1],1], [[0,0,1,2,1],1], [[0,1,2,2,1],1], [[0,0,1,1,0],1],
      [[1,2,2,2,1],1], [[1,1,1,1,0],1] ] ],
  [ "F", 4, [2,1,3,2,4,1,3,2,4,1,3,2,4,1,3,2,4,1,3,2,4,1,3,4],
    [ [[0,1,0,0],1], [[0,1,2,0],1], [[2,3,4,2],1] ],
    [ [[0,1,1,0],1], [[1,2,2,1],1], [[1,2,3,1],1] ] ] ];;
for x in cases do
  SetUp(x[1], x[2], x[3]);
  e := ExponentFromRoots(x[4]);  eprime := ExponentFromRoots(x[5]);
  S := SigmaImages(e, eprime);
  Print(x[1], x[2], ": P_{m,m'}(q) = ", KLPolynomials(S, eprime)[1], "\n");
od;
\end{lstlisting}

The polynomials $P_{m,m'}(q)$ for the pairs of type $\mathsf{F}_4$ in Remark~\ref{rem:KR} and \eqref{eq:F4pair} are computed by the following code, where the exponents $f$ and $g$ with $m(f)=m$ and $m(g)=m'$ are obtained from the monomials $m$ and $m'$.

\begin{lstlisting}[caption={GAP code for the pairs of type $\mathsf{F}_4$ in Remark~\ref{rem:KR} and \eqref{eq:F4pair}.},label=lst:gapM]
# m and m' are lists of [i, p, u] for the factors X_{i,p}^u
PolynomialFromMonomials := function(type, xi, m, mprime)
  local n, C, h, V, exponent, f, g;
  n := Length(xi);  C := CartanMatrix(RootSystem(type, n));
  if ForAny([1 .. n], i -> ForAny([1 .. n],
              j -> i <> j and C[i][j] <> 0 and AbsInt(xi[i] - xi[j]) <> 1)) then
    Error("xi is not a height function");
  fi;
  h := 2 * Length(PositiveRoots(RootSystem(type, n))) / n;    # Coxeter number
  V := Concatenation(List(Reversed([Minimum(xi) - h .. Maximum(xi)]), p ->
         Filtered(List([1 .. n], i -> [i, p]),
                  v -> p in [xi[v[1]], xi[v[1]] - 2 .. xi[v[1]] - h + 2])));
  if not ForAll(Concatenation(m, mprime), y -> y{[1, 2]} in V and IsPosInt(y[3])) then
    Error("m or m' does not belong to M^Q_+");
  fi;
  SetUp(type, n, List(V, v -> v[1]));
  exponent := x -> List(V, v -> Sum(Filtered(x, y -> y{[1, 2]} = v), y -> y[3]));
  f := exponent(m);  g := exponent(mprime);
  return KLPolynomials(SigmaImages(f, g), g)[1];
end;;

# Remark (*@{\color{gray}\itshape\ref*{rem:KR}}@*)
Print("P_{m,m'}(q) = ", PolynomialFromMonomials("F", [10,11,10,9],
        [ [1,2,1], [1,4,1], [1,6,1], [1,8,1], [1,10,1] ],
        [ [3,4,1], [3,6,1], [3,8,1] ]), "\n");

# the pair (*@{\color{gray}\itshape\eqref{eq:F4pair}}@*)
Print("P_{m,m'}(q) = ", PolynomialFromMonomials("F", [8,9,8,7],
        [ [2,1,1], [1,4,2], [1,6,2], [2,9,1] ],
        [ [3,2,1], [3,4,1], [3,6,1], [3,8,1], [4,3,1], [4,7,1] ]), "\n");
\end{lstlisting}

The coefficient $a_{m'^2}(q)$ in Remark~\ref{rem:nonrealgap} can also be computed in $U_q^-(\gfold)$ as follows. Let $\underline{\textbf{\textit{e}}}$ and $\underline{\textbf{\textit{e}}}'$ be as in Corollary~\ref{cor:dual} with $n=4$, and write $G^{\mathrm{up}}(\underline{\textbf{\textit{e}}})=\sum_fc_f(q)\,F^{\mathrm{up}}(f)$ with $c_{\underline{\textbf{\textit{e}}}}(q)=1$. Since $\sigma$ fixes $G^{\mathrm{up}}(\underline{\textbf{\textit{e}}})$, for $f\neq\underline{\textbf{\textit{e}}}$, we have
\begin{equation}\label{eq:sigmac}
 c_f(q)-c_f(q^{-1})=\sum_{f<^{\mathrm{b}}_{\boldsymbol{i}_\circ}h}c_h(q^{-1})\,r_{h,f}(q),
\end{equation}
where $c_f(q)\in q\Z[q]$ by \eqref{eq:FupGup}. Hence $c_f(q)$ is the part in $q\Z[q]$ of the right-hand side. Since the PBW monomials are orthogonal, the dual PBW monomials are scalar multiples of the PBW monomials, so that $G^{\mathrm{up}}(\underline{\textbf{\textit{e}}})^2$ is computed by multiplying the PBW monomials. More precisely, we have
\[
 G^{\mathrm{up}}(\underline{\textbf{\textit{e}}})^2=\sum_{f,h}\frac{c_f(q)\,c_h(q)}{(F(f),F(f))\,(F(h),F(h))}\,F(f)F(h),
\]
\looseness=-1 where the products $F(f)F(h)$ are expanded in the PBW basis with the multiplication of QuaGroup, and then in the dual PBW basis by $F(g)=(F(g),F(g))\,F^{\mathrm{up}}(g)$. By Theorem~\ref{thm:JLO2}, $a_{m'^2}(q)$ is the coefficient of $\wt{F}^{\mathrm{up}}_{[Q]}(2\underline{\textbf{\textit{e}}}')$ in the expansion of $\wt{G}_{[Q]}(\underline{\textbf{\textit{e}}})^2$, where the coefficient of $\wt{F}^{\mathrm{up}}_{[Q]}(2\underline{\textbf{\textit{e}}})$ is $1$. Since $2\underline{\textbf{\textit{e}}}$ and $2\underline{\textbf{\textit{e}}}'$ have the same weight, $a_{m'^2}(q)$ is equal to the coefficient of $F^{\mathrm{up}}(2\underline{\textbf{\textit{e}}}')$ in $G^{\mathrm{up}}(\underline{\textbf{\textit{e}}})^2$ divided by that of $F^{\mathrm{up}}(2\underline{\textbf{\textit{e}}})$.

\begin{lstlisting}[caption={GAP code for the coefficient $a_{m'^2}(q)$ in Remark~\ref{rem:nonrealgap}.},label=lst:gapR]
SetUp("C", 4, [2,4,1,3,2,4,1,3,2,4,1,3,2,4,1,3]);
e      := ExponentFromRoots([ [[0,0,1,0],2], [[0,1,1,1],2], [[2,2,2,1],1] ]);;
eprime := ExponentFromRoots([ [[0,0,1,0],1], [[1,1,2,1],1],
                              [[1,2,2,1],1], [[0,1,1,1],1] ]);;

# Step 4: the coefficients c_f of G^up(e), by (*@{\color{gray}\itshape\eqref{eq:sigmac}}@*)
# we take g = 0 in Step 2, so that no term is discarded
S := SigmaImages(e, 0 * e);;  fs := S[1];;  r := S[2];;
c := List(fs, x -> fail);;  c[1] := _q^0;;
while fail in c do
  ready := Filtered([1 .. Length(fs)], i -> c[i] = fail and
             ForAll([1 .. Length(fs)], j -> c[j] <> fail or ForAll(r[j], p -> p[1] <> i)));
  if ready = [] then Error("the system is not triangular"); fi;
  for i in ready do
    c[i] := PositivePart(Sum(Filtered([1 .. Length(fs)], j -> c[j] <> fail),
              j -> Sum(Filtered(r[j], p -> p[1] = i),
                       p -> Value(c[j], _q^-1) * p[2], 0 * _q), 0 * _q));
  od;
od;

# Step 5: the coefficients of F^up(2e) and F^up(2e') in the square of G^up(e)
F := List(fs, f -> Product([1 .. N], k -> Fbeta[k]^f[k] / GaussianFactorial(f[k], _q^d[k])));;
x2e := 0 * _q;;  x2ep := 0 * _q;;
for i in [1 .. Length(fs)] do
  for j in [1 .. Length(fs)] do
    w := c[i] * c[j] / (PBWNorm(fs[i]) * PBWNorm(fs[j]));
    for t in PBWTerms(F[i] * F[j]) do
      if t[1] = 2 * e then x2e := x2e + w * t[2] * PBWNorm(t[1]); fi;
      if t[1] = 2 * eprime then x2ep := x2ep + w * t[2] * PBWNorm(t[1]); fi;
    od;
  od;
od;
if CoefficientsOfLaurentPolynomial(x2e)[1] <> [1] then Error("x2e is not a power of q"); fi;
Print("a_{m'^2}(q) = ", x2ep / x2e, "\n");
\end{lstlisting}

\section{Formulas for the fundamental polynomials of type \texorpdfstring{$\mathsf{C}_4$}{C4}}\label{app:graphs}

In this appendix, we give the formulas and the graphs of the fundamental polynomials $F_q(\ul{X_{i,p_i}})$ in Section~\ref{ssec:fund}, and we keep the notations there. The terms are given in Tables~\ref{tab:F1}--\ref{tab:F4}.

The graphs are shown in Figures~\ref{fig:graph1}--\ref{fig:graph4}. As in \cite[Section 5.3]{FR99}, the vertices of the graph of $F_q(\ul{X_{i,p_i}})$ are labeled by the monomials of $F_q(\ul{X_{i,p_i}})$, where the vertex $v$ denotes the monomial $m_{i,v}$. There is an arrow from $u$ to $v$ with the label $j,p$ if $m_{i,v}=m_{i,u}B_{j,p}^{-1}$ and both $\ul{m_{i,u}}$ and $\ul{m_{i,v}}$ are monomials of $F_{j,q}(\ul{m_{i,w}})$ for some $w$ such that $m_{i,w}$ is $j$-dominant. For example, the arrows from $1$ to $3$ and from $1$ to $2$ in Figure~\ref{fig:graph2} correspond to $F_{1,q}(\ul{m_{2,1}})=\ul{m_{2,1}}+\ul{m_{2,3}}$ and $F_{3,q}(\ul{m_{2,1}})=\ul{m_{2,1}}+\ul{m_{2,2}}$, respectively. By the definition of the arrows, $m_{i,v}X_{i,p_i}^{-1}$ is the product of $B_{j,p}^{-1}$ over the labels $j,p$ of the arrows in any path from $0$ to $v$. We use this to find the tuples in Table~\ref{tab:tuples}.

\begingroup\setlength{\intextsep}{6pt plus 1fil}\renewcommand{\arraystretch}{1.2}\setlength{\belowcaptionskip}{0pt}\captionsetup[table]{skip=11pt}\captionsetup[figure]{skip=11pt}\raggedbottom %
\vspace{6pt}\begin{table}[H]
\footnotesize\setlength{\tabcolsep}{2pt}
\begin{tabular*}{\textwidth}{@{\extracolsep{\fill}}rlrlrlrl@{}}
\toprule
$v$ & $s(m_{1,v})(q)\,m_{1,v}$ & $v$ & $s(m_{1,v})(q)\,m_{1,v}$ & $v$ & $s(m_{1,v})(q)\,m_{1,v}$ & $v$ & $s(m_{1,v})(q)\,m_{1,v}$\\
\midrule
$0$ & $1_{0}$ & $2$ & $3_{2}\,2_{3}^{-1}$ & $4$ & $3_{4}\,4_{5}^{-1}$ & $6$ & $1_{6}\,2_{7}^{-1}$\\
$1$ & $2_{1}\,1_{2}^{-1}$ & $3$ & $4_{3}\,3_{4}^{-1}$ & $5$ & $2_{5}\,3_{6}^{-1}$ & $7$ & $1_{8}^{-1}$\\
\bottomrule
\end{tabular*}
\caption{The $8$ terms of $F_q(\ul{X_{1,0}})$.}\label{tab:F1}
\end{table}

\vspace{6pt}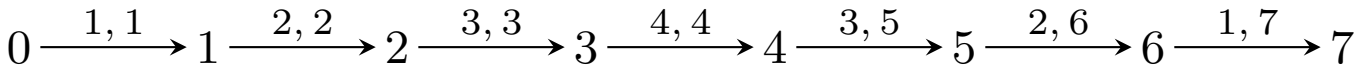
\begin{figure}[H]
\centering
\begin{tikzpicture}[>=stealth, every node/.style={inner sep=1.5pt, font=\footnotesize}]
\node (v0) at (0.00,0.00) {$0$};
\node (v1) at (1.25,0.00) {$1$};
\node (v2) at (2.50,0.00) {$2$};
\node (v3) at (3.75,0.00) {$3$};
\node (v4) at (5.00,0.00) {$4$};
\node (v5) at (6.25,0.00) {$5$};
\node (v6) at (7.50,0.00) {$6$};
\node (v7) at (8.75,0.00) {$7$};
\draw[->] (v0) -- node[above, inner sep=1pt, font=\tiny, sloped] {$1,1$} (v1);
\draw[->] (v1) -- node[above, inner sep=1pt, font=\tiny, sloped] {$2,2$} (v2);
\draw[->] (v2) -- node[above, inner sep=1pt, font=\tiny, sloped] {$3,3$} (v3);
\draw[->] (v3) -- node[above, inner sep=1pt, font=\tiny, sloped] {$4,4$} (v4);
\draw[->] (v4) -- node[above, inner sep=1pt, font=\tiny, sloped] {$3,5$} (v5);
\draw[->] (v5) -- node[above, inner sep=1pt, font=\tiny, sloped] {$2,6$} (v6);
\draw[->] (v6) -- node[above, inner sep=1pt, font=\tiny, sloped] {$1,7$} (v7);
\end{tikzpicture}
\captionsetup{margin=0pt}
\caption{The graph of $F_q(\ul{X_{1,0}})$, where the vertex $v$ denotes the monomial $m_{1,v}$ in Table~\ref{tab:F1}.}\label{fig:graph1}
\end{figure}

\captionsetup[table]{skip=9pt}\captionsetup[figure]{skip=9pt}\renewcommand{\arraystretch}{1.12}%
\vspace{6pt}\begin{table}[H]
\footnotesize\setlength{\tabcolsep}{2pt}
\begin{tabular*}{\textwidth}{@{\extracolsep{\fill}}rlrlrlrl@{}}
\toprule
$v$ & $s(m_{2,v})(q)\,m_{2,v}$ & $v$ & $s(m_{2,v})(q)\,m_{2,v}$ & $v$ & $s(m_{2,v})(q)\,m_{2,v}$ & $v$ & $s(m_{2,v})(q)\,m_{2,v}$\\
\midrule
$0$ & $2_{1}$ & $7$ & $2_{3}\,3_{4}\,1_{4}^{-1}\,4_{5}^{-1}$ & $14$ & $(q^{-1} + q)\,3_{4}\,3_{6}^{-1}$ & $21$ & $1_{6}\,3_{6}\,2_{7}^{-1}\,4_{7}^{-1}$\\
$1$ & $1_{2}\,3_{2}\,2_{3}^{-1}$ & $8$ & $4_{3}\,2_{5}^{-1}$ & $15$ & $2_{3}\,1_{4}^{-1}\,1_{8}^{-1}$ & $22$ & $4_{5}\,3_{6}^{-1}\,1_{8}^{-1}$\\
$2$ & $1_{2}\,4_{3}\,3_{4}^{-1}$ & $9$ & $1_{2}\,1_{6}\,2_{7}^{-1}$ & $16$ & $3_{4}\,1_{6}\,2_{5}^{-1}\,2_{7}^{-1}$ & $23$ & $1_{6}\,3_{8}^{-1}$\\
$3$ & $3_{2}\,1_{4}^{-1}$ & $10$ & $2_{3}\,2_{5}\,1_{4}^{-1}\,3_{6}^{-1}$ & $17$ & $2_{5}\,4_{5}\,3_{6}^{-2}$ & $24$ & $3_{6}\,4_{7}^{-1}\,1_{8}^{-1}$\\
$4$ & $1_{2}\,3_{4}\,4_{5}^{-1}$ & $11$ & $3_{4}^{2}\,2_{5}^{-1}\,4_{5}^{-1}$ & $18$ & $4_{5}\,1_{6}\,3_{6}^{-1}\,2_{7}^{-1}$ & $25$ & $2_{7}\,1_{8}^{-1}\,3_{8}^{-1}$\\
$5$ & $2_{3}\,4_{3}\,1_{4}^{-1}\,3_{4}^{-1}$ & $12$ & $1_{2}\,1_{8}^{-1}$ & $19$ & $3_{4}\,2_{5}^{-1}\,1_{8}^{-1}$ & $26$ & $2_{9}^{-1}$\\
$6$ & $1_{2}\,2_{5}\,3_{6}^{-1}$ & $13$ & $2_{3}\,1_{6}\,1_{4}^{-1}\,2_{7}^{-1}$ & $20$ & $2_{5}\,4_{7}^{-1}$ &  & \\
\bottomrule
\end{tabular*}
\caption{The $27$ terms of $F_q(\ul{X_{2,1}})$.}\label{tab:F2}
\end{table}

\begin{figure}[H]
\centering
\begin{tikzpicture}[yscale=1.2, >=stealth, every node/.style={inner sep=1.5pt, font=\footnotesize}]
\node (v0) at (0.00,0.00) {$0$};
\node (v1) at (1.25,0.00) {$1$};
\node (v2) at (2.50,0.68) {$2$};
\node (v3) at (2.50,-0.68) {$3$};
\node (v4) at (3.75,0.68) {$4$};
\node (v5) at (3.75,-0.68) {$5$};
\node (v6) at (5.00,1.35) {$6$};
\node (v7) at (5.00,0.00) {$7$};
\node (v8) at (5.00,-1.35) {$8$};
\node (v9) at (6.25,1.35) {$9$};
\node (v10) at (6.25,0.00) {$10$};
\node (v11) at (6.25,-1.35) {$11$};
\node (v12) at (7.50,1.35) {$12$};
\node (v13) at (7.50,0.00) {$13$};
\node (v14) at (7.50,-1.35) {$14$};
\node (v15) at (8.75,1.35) {$15$};
\node (v16) at (8.75,0.00) {$16$};
\node (v17) at (8.75,-1.35) {$17$};
\node (v18) at (10.00,0.00) {$18$};
\node (v19) at (10.00,1.35) {$19$};
\node (v20) at (10.00,-1.35) {$20$};
\node (v21) at (11.25,-0.68) {$21$};
\node (v22) at (11.25,0.68) {$22$};
\node (v23) at (12.50,-0.68) {$23$};
\node (v24) at (12.50,0.68) {$24$};
\node (v25) at (13.75,0.00) {$25$};
\node (v26) at (15.00,0.00) {$26$};
\draw[->] (v0) -- node[above, inner sep=1pt, font=\tiny, sloped] {$2,2$} (v1);
\draw[->] (v1) -- node[above, inner sep=1pt, font=\tiny, sloped] {$3,3$} (v2);
\draw[->] (v1) -- node[above, inner sep=1pt, font=\tiny, sloped] {$1,3$} (v3);
\draw[->] (v2) -- node[above, inner sep=1pt, font=\tiny, sloped] {$4,4$} (v4);
\draw[->] (v2) -- node[above, inner sep=1pt, font=\tiny, sloped] {$1,3$} (v5);
\draw[->] (v3) -- node[above, inner sep=1pt, font=\tiny, sloped] {$3,3$} (v5);
\draw[->] (v4) -- node[above, inner sep=1pt, font=\tiny, sloped] {$3,5$} (v6);
\draw[->] (v4) -- node[above, inner sep=1pt, font=\tiny, sloped] {$1,3$} (v7);
\draw[->] (v5) -- node[above, inner sep=1pt, font=\tiny, sloped] {$4,4$} (v7);
\draw[->] (v5) -- node[above, inner sep=1pt, font=\tiny, sloped] {$2,4$} (v8);
\draw[->] (v6) -- node[above, inner sep=1pt, font=\tiny, sloped] {$2,6$} (v9);
\draw[->] (v6) -- node[above, inner sep=1pt, font=\tiny, sloped] {$1,3$} (v10);
\draw[->] (v7) -- node[above, inner sep=1pt, font=\tiny, sloped] {$3,5$} (v10);
\draw[->] (v7) -- node[above, inner sep=1pt, font=\tiny, sloped] {$2,4$} (v11);
\draw[->] (v8) -- node[above, inner sep=1pt, font=\tiny, sloped] {$4,4$} (v11);
\draw[->] (v9) -- node[above, inner sep=1pt, font=\tiny, sloped] {$1,7$} (v12);
\draw[->] (v9) -- node[above, inner sep=1pt, font=\tiny, sloped] {$1,3$} (v13);
\draw[->] (v10) -- node[above, inner sep=1pt, font=\tiny, sloped] {$2,6$} (v13);
\draw[->] (v11) -- node[above, inner sep=1pt, font=\tiny, sloped] {$3,5$} (v14);
\draw[->] (v12) -- node[above, inner sep=1pt, font=\tiny, sloped] {$1,3$} (v15);
\draw[->] (v13) -- node[above, inner sep=1pt, font=\tiny, sloped] {$1,7$} (v15);
\draw[->] (v13) -- node[above, inner sep=1pt, font=\tiny, sloped] {$2,4$} (v16);
\draw[->] (v14) -- node[above, inner sep=1pt, font=\tiny, sloped] {$3,5$} (v17);
\draw[->] (v15) -- node[above, inner sep=1pt, font=\tiny, sloped] {$2,4$} (v19);
\draw[->] (v16) -- node[above, inner sep=1pt, font=\tiny, sloped] {$3,5$} (v18);
\draw[->] (v16) -- node[above, inner sep=1pt, font=\tiny, sloped] {$1,7$} (v19);
\draw[->] (v17) -- node[above, inner sep=1pt, font=\tiny, sloped] {$2,6$} (v18);
\draw[->] (v17) -- node[above, inner sep=1pt, font=\tiny, sloped] {$4,6$} (v20);
\draw[->] (v18) -- node[above, inner sep=1pt, font=\tiny, sloped] {$4,6$} (v21);
\draw[->] (v18) -- node[above, inner sep=1pt, font=\tiny, sloped] {$1,7$} (v22);
\draw[->] (v19) -- node[above, inner sep=1pt, font=\tiny, sloped] {$3,5$} (v22);
\draw[->] (v20) -- node[above, inner sep=1pt, font=\tiny, sloped] {$2,6$} (v21);
\draw[->] (v21) -- node[above, inner sep=1pt, font=\tiny, sloped] {$3,7$} (v23);
\draw[->] (v21) -- node[above, inner sep=1pt, font=\tiny, sloped] {$1,7$} (v24);
\draw[->] (v22) -- node[above, inner sep=1pt, font=\tiny, sloped] {$4,6$} (v24);
\draw[->] (v23) -- node[above, inner sep=1pt, font=\tiny, sloped] {$1,7$} (v25);
\draw[->] (v24) -- node[above, inner sep=1pt, font=\tiny, sloped] {$3,7$} (v25);
\draw[->] (v25) -- node[above, inner sep=1pt, font=\tiny, sloped] {$2,8$} (v26);
\end{tikzpicture}
\captionsetup{margin=0pt}
\caption{The graph of $F_q(\ul{X_{2,1}})$, where the vertex $v$ denotes the monomial $m_{2,v}$ in Table~\ref{tab:F2}.}\label{fig:graph2}
\end{figure}
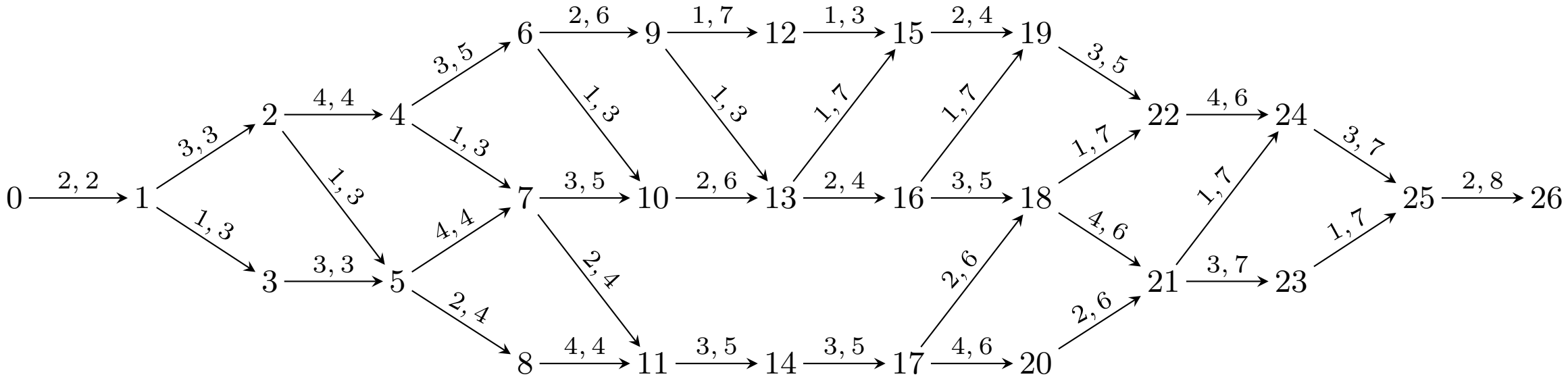

\captionsetup[figure]{skip=8pt}\vspace{3pt}\renewcommand{\arraystretch}{1.12}\begin{table}[H]
\footnotesize\setlength{\tabcolsep}{2pt}
\begin{tabular*}{\textwidth}{@{\extracolsep{\fill}}rlrlrlrl@{}}
\toprule
$v$ & $s(m_{3,v})(q)\,m_{3,v}$ & $v$ & $s(m_{3,v})(q)\,m_{3,v}$ & $v$ & $s(m_{3,v})(q)\,m_{3,v}$ & $v$ & $s(m_{3,v})(q)\,m_{3,v}$\\
\midrule
$0$ & $3_{0}$ & $12$ & $(q^{-1} + q)\,3_{2}\,2_{3}\,1_{4}^{-1}\,3_{4}^{-1}$ & $24$ & $1_{2}\,1_{4}\,3_{6}^{-1}$ & $36$ & $(q^{-1} + q)\,1_{4}\,3_{4}\,2_{5}^{-1}\,3_{6}^{-1}$\\
$1$ & $2_{1}\,4_{1}\,3_{2}^{-1}$ & $13$ & $2_{1}\,1_{6}^{-1}$ & $25$ & $1_{2}\,3_{4}\,4_{5}^{-1}\,1_{6}^{-1}$ & $37$ & $3_{4}^{2}\,2_{5}^{-1}\,4_{5}^{-1}\,1_{6}^{-1}$\\
$2$ & $4_{1}\,1_{2}\,2_{3}^{-1}$ & $14$ & $1_{2}\,4_{3}\,1_{4}\,3_{4}^{-1}\,2_{5}^{-1}$ & $26$ & $2_{3}\,4_{3}\,1_{4}^{-1}\,3_{4}^{-1}\,1_{6}^{-1}$ & $38$ & $2_{3}\,1_{4}^{-1}\,2_{7}^{-1}$\\
$3$ & $2_{1}\,3_{2}\,4_{3}^{-1}$ & $15$ & $1_{2}\,3_{2}\,2_{3}^{-1}\,1_{6}^{-1}$ & $27$ & $4_{3}\,1_{4}\,2_{5}^{-2}$ & $39$ & $1_{4}\,4_{5}\,3_{6}^{-2}$\\
$4$ & $1_{2}\,3_{2}^{2}\,2_{3}^{-1}\,4_{3}^{-1}$ & $16$ & $1_{2}\,2_{3}\,4_{5}^{-1}$ & $28$ & $(q^{-1} + q)\,2_{3}\,3_{4}\,2_{5}^{-1}\,4_{5}^{-1}$ & $40$ & $(q^{-1} + q)\,3_{4}\,1_{6}^{-1}\,3_{6}^{-1}$\\
$5$ & $4_{1}\,1_{4}^{-1}$ & $17$ & $2_{3}^{2}\,4_{3}\,1_{4}^{-1}\,3_{4}^{-2}$ & $29$ & $1_{2}\,2_{5}\,1_{6}^{-1}\,3_{6}^{-1}$ & $41$ & $1_{4}\,4_{7}^{-1}$\\
$6$ & $2_{1}\,2_{3}\,3_{4}^{-1}$ & $18$ & $(q^{-1} + q)\,3_{2}\,2_{5}^{-1}$ & $30$ & $2_{3}\,3_{4}\,1_{4}^{-1}\,4_{5}^{-1}\,1_{6}^{-1}$ & $42$ & $2_{5}\,4_{5}\,1_{6}^{-1}\,3_{6}^{-2}$\\
$7$ & $(q^{-1} + q)\,1_{2}\,3_{2}\,3_{4}^{-1}$ & $19$ & $1_{2}\,1_{4}\,3_{4}\,2_{5}^{-1}\,4_{5}^{-1}$ & $31$ & $1_{4}\,3_{4}^{2}\,2_{5}^{-2}\,4_{5}^{-1}$ & $43$ & $3_{4}\,2_{5}^{-1}\,2_{7}^{-1}$\\
$8$ & $3_{2}^{2}\,4_{3}^{-1}\,1_{4}^{-1}$ & $20$ & $1_{2}\,4_{3}\,3_{4}^{-1}\,1_{6}^{-1}$ & $32$ & $4_{3}\,2_{5}^{-1}\,1_{6}^{-1}$ & $44$ & $2_{5}\,1_{6}^{-1}\,4_{7}^{-1}$\\
$9$ & $2_{1}\,1_{4}\,2_{5}^{-1}$ & $21$ & $3_{2}\,1_{4}^{-1}\,1_{6}^{-1}$ & $33$ & $(q^{-1} + q)\,2_{3}\,3_{6}^{-1}$ & $45$ & $4_{5}\,3_{6}^{-1}\,2_{7}^{-1}$\\
$10$ & $1_{2}\,3_{2}\,1_{4}\,2_{3}^{-1}\,2_{5}^{-1}$ & $22$ & $2_{3}^{2}\,1_{4}^{-1}\,4_{5}^{-1}$ & $34$ & $1_{2}\,2_{7}^{-1}$ & $46$ & $3_{6}\,2_{7}^{-1}\,4_{7}^{-1}$\\
$11$ & $1_{2}\,2_{3}\,4_{3}\,3_{4}^{-2}$ & $23$ & $(q^{-1} + q)\,2_{3}\,4_{3}\,3_{4}^{-1}\,2_{5}^{-1}$ & $35$ & $2_{3}\,2_{5}\,1_{4}^{-1}\,1_{6}^{-1}\,3_{6}^{-1}$ & $47$ & $3_{8}^{-1}$\\
\bottomrule
\end{tabular*}
\caption{The $48$ terms of $F_q(\ul{X_{3,0}})$.}\label{tab:F3}
\end{table}

\setlength{\intextsep}{6pt}\vspace{0pt}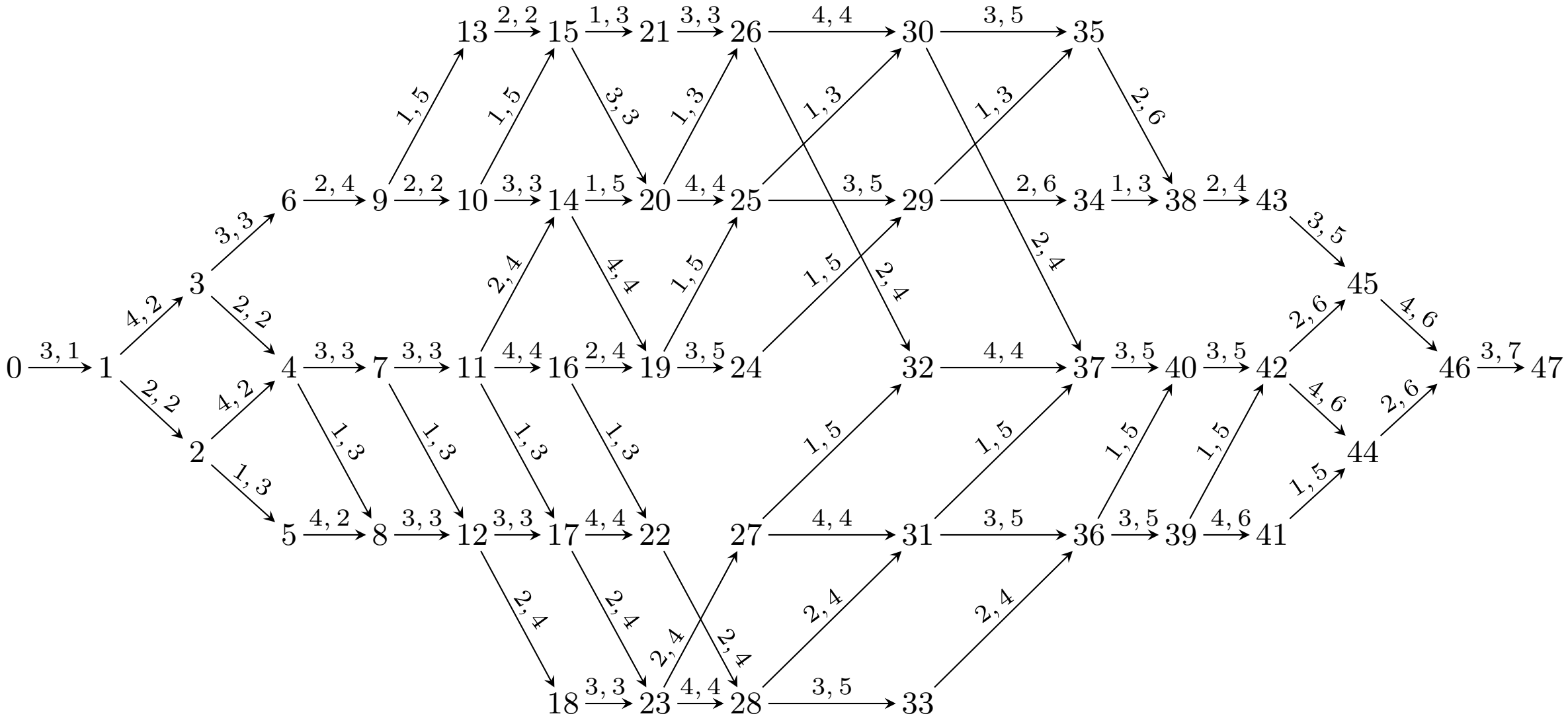
\begin{figure}[H]
\centering
\begin{tikzpicture}[yscale=1.36, >=stealth, every node/.style={inner sep=1.5pt, font=\footnotesize}]
\node (v0) at (0.00,0.00) {$0$};
\node (v1) at (0.92,0.00) {$1$};
\node (v2) at (1.83,-0.62) {$2$};
\node (v3) at (1.83,0.62) {$3$};
\node (v4) at (2.75,0.00) {$4$};
\node (v5) at (2.75,-1.23) {$5$};
\node (v6) at (2.75,1.23) {$6$};
\node (v7) at (3.66,0.00) {$7$};
\node (v8) at (3.66,-1.23) {$8$};
\node (v9) at (3.66,1.23) {$9$};
\node (v10) at (4.58,1.23) {$10$};
\node (v11) at (4.58,0.00) {$11$};
\node (v12) at (4.58,-1.23) {$12$};
\node (v13) at (4.58,2.47) {$13$};
\node (v14) at (5.49,1.23) {$14$};
\node (v15) at (5.49,2.47) {$15$};
\node (v16) at (5.49,0.00) {$16$};
\node (v17) at (5.49,-1.23) {$17$};
\node (v18) at (5.49,-2.47) {$18$};
\node (v19) at (6.41,0.00) {$19$};
\node (v20) at (6.41,1.23) {$20$};
\node (v21) at (6.41,2.47) {$21$};
\node (v22) at (6.41,-1.23) {$22$};
\node (v23) at (6.41,-2.47) {$23$};
\node (v24) at (7.32,0.00) {$24$};
\node (v25) at (7.32,1.23) {$25$};
\node (v26) at (7.32,2.47) {$26$};
\node (v27) at (7.32,-1.23) {$27$};
\node (v28) at (7.32,-2.47) {$28$};
\node (v29) at (9.04,1.23) {$29$};
\node (v30) at (9.04,2.47) {$30$};
\node (v31) at (9.04,-1.23) {$31$};
\node (v32) at (9.04,0.00) {$32$};
\node (v33) at (9.04,-2.47) {$33$};
\node (v34) at (10.75,1.23) {$34$};
\node (v35) at (10.75,2.47) {$35$};
\node (v36) at (10.75,-1.23) {$36$};
\node (v37) at (10.75,0.00) {$37$};
\node (v38) at (11.67,1.23) {$38$};
\node (v39) at (11.67,-1.23) {$39$};
\node (v40) at (11.67,0.00) {$40$};
\node (v41) at (12.58,-1.23) {$41$};
\node (v42) at (12.58,0.00) {$42$};
\node (v43) at (12.58,1.23) {$43$};
\node (v44) at (13.49,-0.62) {$44$};
\node (v45) at (13.49,0.62) {$45$};
\node (v46) at (14.41,0.00) {$46$};
\node (v47) at (15.33,0.00) {$47$};
\draw[->] (v0) -- node[above, inner sep=1pt, font=\tiny, sloped] {$3,1$} (v1);
\draw[->] (v1) -- node[above, inner sep=1pt, font=\tiny, sloped] {$2,2$} (v2);
\draw[->] (v1) -- node[above, inner sep=1pt, font=\tiny, sloped] {$4,2$} (v3);
\draw[->] (v2) -- node[above, inner sep=1pt, font=\tiny, sloped] {$4,2$} (v4);
\draw[->] (v2) -- node[above, inner sep=1pt, font=\tiny, sloped] {$1,3$} (v5);
\draw[->] (v3) -- node[above, inner sep=1pt, font=\tiny, sloped] {$2,2$} (v4);
\draw[->] (v3) -- node[above, inner sep=1pt, font=\tiny, sloped] {$3,3$} (v6);
\draw[->] (v4) -- node[above, inner sep=1pt, font=\tiny, sloped] {$3,3$} (v7);
\draw[->] (v4) -- node[above, inner sep=1pt, font=\tiny, sloped] {$1,3$} (v8);
\draw[->] (v5) -- node[above, pos=0.42, inner sep=1pt, font=\tiny, sloped] {$4,2$} (v8);
\draw[->] (v6) -- node[above, inner sep=1pt, font=\tiny, sloped] {$2,4$} (v9);
\draw[->] (v7) -- node[above, inner sep=1pt, font=\tiny, sloped] {$3,3$} (v11);
\draw[->] (v7) -- node[above, inner sep=1pt, font=\tiny, sloped] {$1,3$} (v12);
\draw[->] (v8) -- node[above, inner sep=1pt, font=\tiny, sloped] {$3,3$} (v12);
\draw[->] (v9) -- node[above, pos=0.52, inner sep=1pt, font=\tiny, sloped] {$2,2$} (v10);
\draw[->] (v9) -- node[above, inner sep=1pt, font=\tiny, sloped] {$1,5$} (v13);
\draw[->] (v10) -- node[above, pos=0.60, inner sep=1pt, font=\tiny, sloped] {$3,3$} (v14);
\draw[->] (v10) -- node[above, inner sep=1pt, font=\tiny, sloped] {$1,5$} (v15);
\draw[->] (v11) -- node[above, inner sep=1pt, font=\tiny, sloped] {$2,4$} (v14);
\draw[->] (v11) -- node[above, pos=0.60, inner sep=1pt, font=\tiny, sloped] {$4,4$} (v16);
\draw[->] (v11) -- node[above, inner sep=1pt, font=\tiny, sloped] {$1,3$} (v17);
\draw[->] (v12) -- node[above, pos=0.40, inner sep=1pt, font=\tiny, sloped] {$3,3$} (v17);
\draw[->] (v12) -- node[above, inner sep=1pt, font=\tiny, sloped] {$2,4$} (v18);
\draw[->] (v13) -- node[above, inner sep=1pt, font=\tiny, sloped] {$2,2$} (v15);
\draw[->] (v14) -- node[above, inner sep=1pt, font=\tiny, sloped] {$4,4$} (v19);
\draw[->] (v14) -- node[above, pos=0.42, inner sep=1pt, font=\tiny, sloped] {$1,5$} (v20);
\draw[->] (v15) -- node[above, inner sep=1pt, font=\tiny, sloped] {$3,3$} (v20);
\draw[->] (v15) -- node[above, inner sep=1pt, font=\tiny, sloped] {$1,3$} (v21);
\draw[->] (v16) -- node[above, pos=0.42, inner sep=1pt, font=\tiny, sloped] {$2,4$} (v19);
\draw[->] (v16) -- node[above, inner sep=1pt, font=\tiny, sloped] {$1,3$} (v22);
\draw[->] (v17) -- node[above, pos=0.42, inner sep=1pt, font=\tiny, sloped] {$4,4$} (v22);
\draw[->] (v17) -- node[above, inner sep=1pt, font=\tiny, sloped] {$2,4$} (v23);
\draw[->] (v18) -- node[above, pos=0.42, inner sep=1pt, font=\tiny, sloped] {$3,3$} (v23);
\draw[->] (v19) -- node[above, pos=0.60, inner sep=1pt, font=\tiny, sloped] {$3,5$} (v24);
\draw[->] (v19) -- node[above, inner sep=1pt, font=\tiny, sloped] {$1,5$} (v25);
\draw[->] (v20) -- node[above, pos=0.60, inner sep=1pt, font=\tiny, sloped] {$4,4$} (v25);
\draw[->] (v20) -- node[above, inner sep=1pt, font=\tiny, sloped] {$1,3$} (v26);
\draw[->] (v21) -- node[above, inner sep=1pt, font=\tiny, sloped] {$3,3$} (v26);
\draw[->] (v22) -- node[above, pos=0.78, inner sep=1pt, font=\tiny, sloped] {$2,4$} (v28);
\draw[->] (v23) -- node[above, pos=0.22, inner sep=1pt, font=\tiny, sloped] {$2,4$} (v27);
\draw[->] (v23) -- node[above, inner sep=1pt, font=\tiny, sloped] {$4,4$} (v28);
\draw[->] (v24) -- node[above, inner sep=1pt, font=\tiny, sloped] {$1,5$} (v29);
\draw[->] (v25) -- node[above, pos=0.74, inner sep=1pt, font=\tiny, sloped] {$3,5$} (v29);
\draw[->] (v25) -- node[above, inner sep=1pt, font=\tiny, sloped] {$1,3$} (v30);
\draw[->] (v26) -- node[above, inner sep=1pt, font=\tiny, sloped] {$4,4$} (v30);
\draw[->] (v26) -- node[above, pos=0.80, inner sep=1pt, font=\tiny, sloped] {$2,4$} (v32);
\draw[->] (v27) -- node[above, inner sep=1pt, font=\tiny, sloped] {$4,4$} (v31);
\draw[->] (v27) -- node[above, inner sep=1pt, font=\tiny, sloped] {$1,5$} (v32);
\draw[->] (v28) -- node[above, inner sep=1pt, font=\tiny, sloped] {$2,4$} (v31);
\draw[->] (v28) -- node[above, inner sep=1pt, font=\tiny, sloped] {$3,5$} (v33);
\draw[->] (v29) -- node[above, pos=0.76, inner sep=1pt, font=\tiny, sloped] {$2,6$} (v34);
\draw[->] (v29) -- node[above, inner sep=1pt, font=\tiny, sloped] {$1,3$} (v35);
\draw[->] (v30) -- node[above, inner sep=1pt, font=\tiny, sloped] {$3,5$} (v35);
\draw[->] (v30) -- node[above, pos=0.70, inner sep=1pt, font=\tiny, sloped] {$2,4$} (v37);
\draw[->] (v31) -- node[above, inner sep=1pt, font=\tiny, sloped] {$3,5$} (v36);
\draw[->] (v31) -- node[above, inner sep=1pt, font=\tiny, sloped] {$1,5$} (v37);
\draw[->] (v32) -- node[above, inner sep=1pt, font=\tiny, sloped] {$4,4$} (v37);
\draw[->] (v33) -- node[above, inner sep=1pt, font=\tiny, sloped] {$2,4$} (v36);
\draw[->] (v34) -- node[above, pos=0.42, inner sep=1pt, font=\tiny, sloped] {$1,3$} (v38);
\draw[->] (v35) -- node[above, inner sep=1pt, font=\tiny, sloped] {$2,6$} (v38);
\draw[->] (v36) -- node[above, pos=0.58, inner sep=1pt, font=\tiny, sloped] {$3,5$} (v39);
\draw[->] (v36) -- node[above, inner sep=1pt, font=\tiny, sloped] {$1,5$} (v40);
\draw[->] (v37) -- node[above, inner sep=1pt, font=\tiny, sloped] {$3,5$} (v40);
\draw[->] (v38) -- node[above, inner sep=1pt, font=\tiny, sloped] {$2,4$} (v43);
\draw[->] (v39) -- node[above, pos=0.60, inner sep=1pt, font=\tiny, sloped] {$4,6$} (v41);
\draw[->] (v39) -- node[above, inner sep=1pt, font=\tiny, sloped] {$1,5$} (v42);
\draw[->] (v40) -- node[above, inner sep=1pt, font=\tiny, sloped] {$3,5$} (v42);
\draw[->] (v41) -- node[above, inner sep=1pt, font=\tiny, sloped] {$1,5$} (v44);
\draw[->] (v42) -- node[above, inner sep=1pt, font=\tiny, sloped] {$4,6$} (v44);
\draw[->] (v42) -- node[above, inner sep=1pt, font=\tiny, sloped] {$2,6$} (v45);
\draw[->] (v43) -- node[above, inner sep=1pt, font=\tiny, sloped] {$3,5$} (v45);
\draw[->] (v44) -- node[above, inner sep=1pt, font=\tiny, sloped] {$2,6$} (v46);
\draw[->] (v45) -- node[above, inner sep=1pt, font=\tiny, sloped] {$4,6$} (v46);
\draw[->] (v46) -- node[above, inner sep=1pt, font=\tiny, sloped] {$3,7$} (v47);
\end{tikzpicture}
\captionsetup{margin=0pt}
\caption{The graph of $F_q(\ul{X_{3,0}})$, where the vertex $v$ denotes the monomial $m_{3,v}$ in Table~\ref{tab:F3}.}\label{fig:graph3}
\end{figure}

\captionsetup[table]{skip=8pt}\captionsetup[figure]{skip=8pt}\renewcommand{\arraystretch}{1.01}\vspace{6pt}\begin{table}[H]
\footnotesize\setlength{\tabcolsep}{2pt}
\begin{tabular*}{\textwidth}{@{\extracolsep{\fill}}rlrlrl@{}}
\toprule
$v$ & $s(m_{4,v})(q)\,m_{4,v}$ & $v$ & $s(m_{4,v})(q)\,m_{4,v}$ & $v$ & $s(m_{4,v})(q)\,m_{4,v}$\\
\midrule
$0$ & $4_{1}$ & $14$ & $(q^{-1} + q)\,2_{3}\,3_{4}\,4_{5}^{-1}\,1_{6}^{-1}$ & $28$ & $(q^{-1} + q)\,1_{4}\,4_{5}\,3_{6}^{-1}\,2_{7}^{-1}$\\
$1$ & $3_{2}^{2}\,4_{3}^{-1}$ & $15$ & $(q^{-1} + q)\,1_{4}\,3_{4}^{2}\,2_{5}^{-1}\,4_{5}^{-1}\,1_{6}^{-1}$ & $29$ & $2_{5}^{2}\,4_{5}\,1_{6}^{-2}\,3_{6}^{-2}$\\
$2$ & $(q^{-1} + q)\,3_{2}\,2_{3}\,3_{4}^{-1}$ & $16$ & $(q^{-1} + q)\,1_{4}^{2}\,3_{4}\,2_{5}^{-1}\,3_{6}^{-1}$ & $30$ & $(q^{-1} + q)\,3_{4}\,1_{6}^{-1}\,2_{7}^{-1}$\\
$3$ & $(q^{-1} + q)\,3_{2}\,1_{4}\,2_{5}^{-1}$ & $17$ & $4_{3}\,1_{6}^{-2}$ & $31$ & $(q^{-1} + q)\,1_{4}\,3_{6}\,2_{7}^{-1}\,4_{7}^{-1}$\\
$4$ & $2_{3}^{2}\,4_{3}\,3_{4}^{-2}$ & $18$ & $(q^{-1} + q)\,2_{3}\,2_{5}\,1_{6}^{-1}\,3_{6}^{-1}$ & $32$ & $2_{5}^{2}\,1_{6}^{-2}\,4_{7}^{-1}$\\
$5$ & $(q^{-1} + q)\,2_{3}\,4_{3}\,1_{4}\,3_{4}^{-1}\,2_{5}^{-1}$ & $19$ & $(q^{-2} + 2 + q^{2})\,1_{4}\,3_{4}\,1_{6}^{-1}\,3_{6}^{-1}$ & $33$ & $(q^{-1} + q)\,2_{5}\,4_{5}\,1_{6}^{-1}\,3_{6}^{-1}\,2_{7}^{-1}$\\
$6$ & $(q^{-1} + q)\,3_{2}\,1_{6}^{-1}$ & $20$ & $1_{4}^{2}\,4_{5}\,3_{6}^{-2}$ & $34$ & $(q^{-1} + q)\,1_{4}\,3_{8}^{-1}$\\
$7$ & $2_{3}^{2}\,4_{5}^{-1}$ & $21$ & $3_{4}^{2}\,4_{5}^{-1}\,1_{6}^{-2}$ & $35$ & $(q^{-1} + q)\,2_{5}\,3_{6}\,1_{6}^{-1}\,2_{7}^{-1}\,4_{7}^{-1}$\\
$8$ & $(q^{-1} + q)\,2_{3}\,1_{4}\,3_{4}\,2_{5}^{-1}\,4_{5}^{-1}$ & $22$ & $(q^{-1} + q)\,2_{3}\,2_{7}^{-1}$ & $36$ & $4_{5}\,2_{7}^{-2}$\\
$9$ & $4_{3}\,1_{4}^{2}\,2_{5}^{-2}$ & $23$ & $(q^{-1} + q)\,1_{4}\,2_{5}\,4_{5}\,1_{6}^{-1}\,3_{6}^{-2}$ & $37$ & $(q^{-1} + q)\,2_{5}\,1_{6}^{-1}\,3_{8}^{-1}$\\
$10$ & $(q^{-1} + q)\,2_{3}\,4_{3}\,3_{4}^{-1}\,1_{6}^{-1}$ & $24$ & $(q^{-1} + q)\,1_{4}\,3_{4}\,2_{5}^{-1}\,2_{7}^{-1}$ & $38$ & $3_{6}^{2}\,2_{7}^{-2}\,4_{7}^{-1}$\\
$11$ & $(q^{-1} + q)\,4_{3}\,1_{4}\,2_{5}^{-1}\,1_{6}^{-1}$ & $25$ & $1_{4}^{2}\,4_{7}^{-1}$ & $39$ & $(q^{-1} + q)\,3_{6}\,2_{7}^{-1}\,3_{8}^{-1}$\\
$12$ & $(q^{-1} + q)\,2_{3}\,1_{4}\,3_{6}^{-1}$ & $26$ & $(q^{-1} + q)\,3_{4}\,2_{5}\,1_{6}^{-2}\,3_{6}^{-1}$ & $40$ & $4_{7}\,3_{8}^{-2}$\\
$13$ & $1_{4}^{2}\,3_{4}^{2}\,2_{5}^{-2}\,4_{5}^{-1}$ & $27$ & $(q^{-1} + q)\,1_{4}\,2_{5}\,1_{6}^{-1}\,4_{7}^{-1}$ & $41$ & $4_{9}^{-1}$\\
\bottomrule
\end{tabular*}
\caption{The $42$ terms of $F_q(\ul{X_{4,1}})$.}\label{tab:F4}
\end{table}

\begin{figure}[H]
\centering
\begin{tikzpicture}[yscale=1.0, >=stealth, every node/.style={inner sep=1.5pt, font=\footnotesize}]
\node (v0) at (0.00,1.30) {$0$};
\node (v1) at (0.95,1.30) {$1$};
\node (v2) at (1.91,1.30) {$2$};
\node (v3) at (2.86,1.95) {$3$};
\node (v4) at (2.86,0.65) {$4$};
\node (v5) at (3.82,1.30) {$5$};
\node (v6) at (3.82,2.60) {$6$};
\node (v7) at (3.82,0.00) {$7$};
\node (v8) at (4.77,0.00) {$8$};
\node (v9) at (4.77,1.30) {$9$};
\node (v10) at (4.77,2.60) {$10$};
\node (v11) at (5.73,2.60) {$11$};
\node (v12) at (5.73,-1.30) {$12$};
\node (v13) at (5.73,0.00) {$13$};
\node (v14) at (5.73,1.30) {$14$};
\node (v15) at (6.68,1.30) {$15$};
\node (v16) at (6.68,-1.30) {$16$};
\node (v17) at (6.68,2.60) {$17$};
\node (v18) at (6.68,0.00) {$18$};
\node (v19) at (7.64,0.00) {$19$};
\node (v20) at (7.64,-2.60) {$20$};
\node (v21) at (7.64,1.30) {$21$};
\node (v22) at (7.64,-1.30) {$22$};
\node (v23) at (8.59,-1.30) {$23$};
\node (v24) at (8.59,0.00) {$24$};
\node (v25) at (8.59,-2.60) {$25$};
\node (v26) at (8.59,1.30) {$26$};
\node (v27) at (9.55,-2.60) {$27$};
\node (v28) at (9.55,-1.30) {$28$};
\node (v29) at (9.55,0.00) {$29$};
\node (v30) at (9.55,1.30) {$30$};
\node (v31) at (10.50,-2.60) {$31$};
\node (v32) at (10.50,-1.30) {$32$};
\node (v33) at (10.50,0.00) {$33$};
\node (v34) at (11.46,-2.60) {$34$};
\node (v35) at (11.46,-1.30) {$35$};
\node (v36) at (11.46,0.00) {$36$};
\node (v37) at (12.41,-1.95) {$37$};
\node (v38) at (12.41,-0.65) {$38$};
\node (v39) at (13.37,-1.30) {$39$};
\node (v40) at (14.32,-1.30) {$40$};
\node (v41) at (15.28,-1.30) {$41$};
\draw[->] (v0) -- node[above, inner sep=1pt, font=\tiny, sloped] {$4,2$} (v1);
\draw[->] (v1) -- node[above, inner sep=1pt, font=\tiny, sloped] {$3,3$} (v2);
\draw[->] (v2) -- node[above, inner sep=1pt, font=\tiny, sloped] {$2,4$} (v3);
\draw[->] (v2) -- node[above, inner sep=1pt, font=\tiny, sloped] {$3,3$} (v4);
\draw[->] (v3) -- node[above, inner sep=1pt, font=\tiny, sloped] {$3,3$} (v5);
\draw[->] (v3) -- node[above, inner sep=1pt, font=\tiny, sloped] {$1,5$} (v6);
\draw[->] (v4) -- node[above, inner sep=1pt, font=\tiny, sloped] {$2,4$} (v5);
\draw[->] (v4) -- node[above, inner sep=1pt, font=\tiny, sloped] {$4,4$} (v7);
\draw[->] (v5) -- node[above, inner sep=1pt, font=\tiny, sloped] {$4,4$} (v8);
\draw[->] (v5) -- node[above, pos=0.54, inner sep=1pt, font=\tiny, sloped] {$2,4$} (v9);
\draw[->] (v5) -- node[above, inner sep=1pt, font=\tiny, sloped] {$1,5$} (v10);
\draw[->] (v6) -- node[above, inner sep=1pt, font=\tiny, sloped] {$3,3$} (v10);
\draw[->] (v7) -- node[above, pos=0.46, inner sep=1pt, font=\tiny, sloped] {$2,4$} (v8);
\draw[->] (v8) -- node[above, inner sep=1pt, font=\tiny, sloped] {$3,5$} (v12);
\draw[->] (v8) -- node[above, pos=0.54, inner sep=1pt, font=\tiny, sloped] {$2,4$} (v13);
\draw[->] (v8) -- node[above, pos=0.24, inner sep=1pt, font=\tiny, sloped] {$1,5$} (v14);
\draw[->] (v9) -- node[above, pos=0.24, inner sep=1pt, font=\tiny, sloped] {$1,5$} (v11);
\draw[->] (v9) -- node[above, pos=0.20, inner sep=1pt, font=\tiny, sloped] {$4,4$} (v13);
\draw[->] (v10) -- node[above, inner sep=1pt, font=\tiny, sloped] {$2,4$} (v11);
\draw[->] (v10) -- node[above, pos=0.76, inner sep=1pt, font=\tiny, sloped] {$4,4$} (v14);
\draw[->] (v11) -- node[above, inner sep=1pt, font=\tiny, sloped] {$4,4$} (v15);
\draw[->] (v11) -- node[above, inner sep=1pt, font=\tiny, sloped] {$1,5$} (v17);
\draw[->] (v12) -- node[above, inner sep=1pt, font=\tiny, sloped] {$2,4$} (v16);
\draw[->] (v12) -- node[above, pos=0.24, inner sep=1pt, font=\tiny, sloped] {$1,5$} (v18);
\draw[->] (v13) -- node[above, pos=0.24, inner sep=1pt, font=\tiny, sloped] {$1,5$} (v15);
\draw[->] (v13) -- node[above, pos=0.24, inner sep=1pt, font=\tiny, sloped] {$3,5$} (v16);
\draw[->] (v14) -- node[above, pos=0.46, inner sep=1pt, font=\tiny, sloped] {$2,4$} (v15);
\draw[->] (v14) -- node[above, pos=0.76, inner sep=1pt, font=\tiny, sloped] {$3,5$} (v18);
\draw[->] (v15) -- node[above, inner sep=1pt, font=\tiny, sloped] {$3,5$} (v19);
\draw[->] (v15) -- node[above, pos=0.46, inner sep=1pt, font=\tiny, sloped] {$1,5$} (v21);
\draw[->] (v16) -- node[above, pos=0.24, inner sep=1pt, font=\tiny, sloped] {$1,5$} (v19);
\draw[->] (v16) -- node[above, inner sep=1pt, font=\tiny, sloped] {$3,5$} (v20);
\draw[->] (v17) -- node[above, inner sep=1pt, font=\tiny, sloped] {$4,4$} (v21);
\draw[->] (v18) -- node[above, pos=0.24, inner sep=1pt, font=\tiny, sloped] {$2,6$} (v22);
\draw[->] (v19) -- node[above, pos=0.24, inner sep=1pt, font=\tiny, sloped] {$3,5$} (v23);
\draw[->] (v19) -- node[above, inner sep=1pt, font=\tiny, sloped] {$1,5$} (v26);
\draw[->] (v20) -- node[above, inner sep=1pt, font=\tiny, sloped] {$1,5$} (v23);
\draw[->] (v20) -- node[above, pos=0.54, inner sep=1pt, font=\tiny, sloped] {$4,6$} (v25);
\draw[->] (v21) -- node[above, inner sep=1pt, font=\tiny, sloped] {$3,5$} (v26);
\draw[->] (v22) -- node[above, pos=0.24, inner sep=1pt, font=\tiny, sloped] {$2,4$} (v24);
\draw[->] (v23) -- node[above, inner sep=1pt, font=\tiny, sloped] {$4,6$} (v27);
\draw[->] (v23) -- node[above, inner sep=1pt, font=\tiny, sloped] {$2,6$} (v28);
\draw[->] (v23) -- node[above, pos=0.24, inner sep=1pt, font=\tiny, sloped] {$1,5$} (v29);
\draw[->] (v24) -- node[above, pos=0.24, inner sep=1pt, font=\tiny, sloped] {$3,5$} (v28);
\draw[->] (v24) -- node[above, pos=0.24, inner sep=1pt, font=\tiny, sloped] {$1,5$} (v30);
\draw[->] (v25) -- node[above, pos=0.46, inner sep=1pt, font=\tiny, sloped] {$1,5$} (v27);
\draw[->] (v26) -- node[above, pos=0.76, inner sep=1pt, font=\tiny, sloped] {$3,5$} (v29);
\draw[->] (v26) -- node[above, inner sep=1pt, font=\tiny, sloped] {$2,6$} (v30);
\draw[->] (v27) -- node[above, inner sep=1pt, font=\tiny, sloped] {$2,6$} (v31);
\draw[->] (v27) -- node[above, pos=0.24, inner sep=1pt, font=\tiny, sloped] {$1,5$} (v32);
\draw[->] (v28) -- node[above, pos=0.76, inner sep=1pt, font=\tiny, sloped] {$4,6$} (v31);
\draw[->] (v28) -- node[above, pos=0.24, inner sep=1pt, font=\tiny, sloped] {$1,5$} (v33);
\draw[->] (v29) -- node[above, pos=0.76, inner sep=1pt, font=\tiny, sloped] {$4,6$} (v32);
\draw[->] (v29) -- node[above, pos=0.46, inner sep=1pt, font=\tiny, sloped] {$2,6$} (v33);
\draw[->] (v30) -- node[above, inner sep=1pt, font=\tiny, sloped] {$3,5$} (v33);
\draw[->] (v31) -- node[above, pos=0.54, inner sep=1pt, font=\tiny, sloped] {$3,7$} (v34);
\draw[->] (v31) -- node[above, inner sep=1pt, font=\tiny, sloped] {$1,5$} (v35);
\draw[->] (v32) -- node[above, pos=0.46, inner sep=1pt, font=\tiny, sloped] {$2,6$} (v35);
\draw[->] (v33) -- node[above, inner sep=1pt, font=\tiny, sloped] {$4,6$} (v35);
\draw[->] (v33) -- node[above, inner sep=1pt, font=\tiny, sloped] {$2,6$} (v36);
\draw[->] (v34) -- node[above, inner sep=1pt, font=\tiny, sloped] {$1,5$} (v37);
\draw[->] (v35) -- node[above, inner sep=1pt, font=\tiny, sloped] {$3,7$} (v37);
\draw[->] (v35) -- node[above, inner sep=1pt, font=\tiny, sloped] {$2,6$} (v38);
\draw[->] (v36) -- node[above, inner sep=1pt, font=\tiny, sloped] {$4,6$} (v38);
\draw[->] (v37) -- node[above, inner sep=1pt, font=\tiny, sloped] {$2,6$} (v39);
\draw[->] (v38) -- node[above, inner sep=1pt, font=\tiny, sloped] {$3,7$} (v39);
\draw[->] (v39) -- node[above, inner sep=1pt, font=\tiny, sloped] {$3,7$} (v40);
\draw[->] (v40) -- node[above, inner sep=1pt, font=\tiny, sloped] {$4,8$} (v41);
\end{tikzpicture}
\captionsetup{margin=0pt}
\caption{The graph of $F_q(\ul{X_{4,1}})$, where the vertex $v$ denotes the monomial $m_{4,v}$ in Table~\ref{tab:F4}.}\label{fig:graph4}
\end{figure}
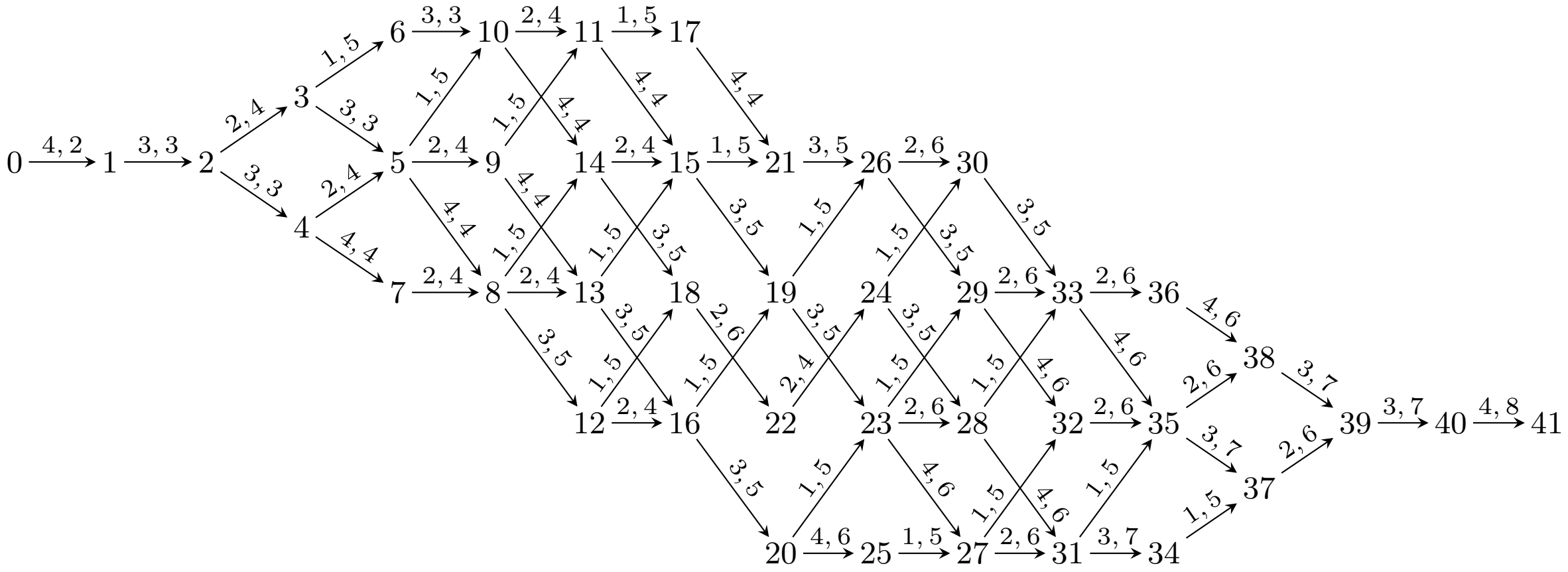
\par\endgroup
\subsection*{Data Availability}
Data sharing is not applicable to this article as no datasets were generated or analyzed during the current study.

\addtocontents{toc}{\protect\setcounter{tocdepth}{0}}\setcounter{tocdepth}{0}
\section*{Declarations}
\subsection*{Conflict of Interest}
The author states that there is no conflict of interest.

\addtocontents{toc}{\protect\setcounter{tocdepth}{1}}\setcounter{tocdepth}{1}

\end{document}